\RequirePackage{luatex85}

\documentclass[a4paper,reqno,10.5pt, oneside]{amsart}

\usepackage{amssymb}
\usepackage{amstext}
\usepackage{amsmath}
\usepackage{amscd}
\usepackage{amsthm}
\usepackage{amsfonts}
\usepackage{enumerate}
\usepackage{graphicx}
\usepackage{latexsym}
\usepackage{mathrsfs}
\usepackage{mathtools}
\usepackage{here}

\usepackage{tikz}
\usepackage{tikz-cd}
\usetikzlibrary{arrows}
\usetikzlibrary{calc,patterns}
\usetikzlibrary{decorations.markings}
\usetikzlibrary{patterns,decorations.pathreplacing}

\usepackage{hyperref}

\usepackage{setspace}
\renewcommand{\arraystretch}{1.1}

\newtheorem{theorem}{Theorem}[section]

\newtheorem{corollary}[theorem]{Corollary}

\newtheorem{proposition}[theorem]{Proposition}

\theoremstyle{definition}
\newtheorem{definition}[theorem]{Definition}
\newtheorem{prop/def}[theorem]{Proposition/Definition}

\newtheorem{example}[theorem]{Example}

\newtheorem{setting}[theorem]{Setting}

\newtheorem{remark}[theorem]{Remark}

\makeatletter
  
  \@addtoreset{equation}{section}
\makeatother

\newcommand{\rmb}{\mathrm{b}}
\newcommand{\rmc}{\mathrm{c}}

\newcommand{\rmD}{\mathrm{D}}

\newcommand{\rmH}{\mathrm{H}}

\newcommand{\rmZ}{\mathrm{Z}}

\newcommand{\calA}{\mathcal{A}}

\newcommand{\calC}{\mathcal{C}}
\newcommand{\calD}{\mathcal{D}}

\newcommand{\calJ}{\mathcal{J}}

\newcommand{\calL}{\mathcal{L}}
\newcommand{\calM}{\mathcal{M}}

\newcommand{\calO}{\mathcal{O}}
\newcommand{\calP}{\mathcal{P}}

\newcommand{\calX}{\mathcal{X}}
\newcommand{\calY}{\mathcal{Y}}

\newcommand{\fkS}{\mathfrak{S}}

\newcommand{\ZZ}{\mathbb{Z}}

\newcommand{\RR}{\mathbb{R}}
\newcommand{\CC}{\mathbb{C}}
\newcommand{\PP}{\mathbb{P}}

\newcommand{\LL}{\mathbb{L}}

\newcommand{\UU}{\mathbb{U}}
\newcommand{\TT}{\mathbb{T}}

\newcommand{\dd}{\underline{d}}

\newcommand{\sfD}{\mathsf{D}}

\newcommand{\sfh}{\mathsf{h}}
\newcommand{\sfo}{\mathsf{o}}

\newcommand{\sfP}{\mathsf{P}}

\newcommand{\bfa}{\mathbf{a}}

\newcommand{\bfp}{\mathbf{p}}

\newcommand{\Spec}{\operatorname{Spec}}

\newcommand{\Ext}{\operatorname{Ext}}

\newcommand{\Hom}{\operatorname{Hom}}

\newcommand{\GL}{\operatorname{GL}}

\newcommand{\Sym}{\operatorname{Sym}}
\newcommand{\Pic}{\operatorname{Pic}}
\newcommand{\Cl}{\operatorname{Cl}}

\newcommand{\End}{\operatorname{End}}

\newcommand{\mc}{\mathsf{mod}}

\newcommand{\coh}{\mathsf{coh}}

\newcommand{\sgn}{\operatorname{sgn}}

\newcommand{\hd}{\mathsf{hd}}
\newcommand{\tl}{\mathsf{tl}}
\newcommand{\barone}{\underline{1}}
\newcommand{\Zig}{\mathsf{Zig}}
\newcommand{\Zag}{\mathsf{Zag}}

\newcommand{\perm}{\omega}
\newcommand{\pth}{\mathsf{p}}
\newcommand{\om}{\omega}
\newcommand{\Del}{\Delta}
\newcommand{\Cyl}{\mathcal{C}_{p,q}}
\newcommand{\Rpq}{R_{p,q}}
\newcommand{\pr}{\mathsf{pr}}
\newcommand{\pt}{\mathsf{pt}}

\begin{document}

\title[NCCRs of toric compound Du Val singularities arising from triangulations of annuli]
{Non-commutative crepant resolutions of toric compound \\ Du Val singularities arising from triangulations of annuli}
\author[Y. Nakajima]{Yusuke Nakajima} 

\address[Y. Nakajima]{Department of Mathematics, Kyoto Sangyo University, Motoyama, Kamigamo, Kita-Ku, Kyoto, 603-8555, Japan}
\email{ynakaji@cc.kyoto-su.ac.jp}


\maketitle

\begin{abstract} 
We construct non-commutative crepant resolutions of the toric compound Du Val singularities $R_{p,q}=\mathbb{C}[x,y,z,v]/(xy-z^pv^q)$, 
for positive integers $p$ and $q$, from triangulations of a marked annulus with $p$ inner and $q$ outer marked points. 
Triangulations of the marked annulus consisting of arcs joining the two boundary components parametrize 
tilting bundles on the Geigle--Lenzing weighted projective line $\mathcal{X}(p,q)$. 
We show that each such bundle pulls back to a tilting bundle on the total space of 
a certain rank-two vector bundle on $\mathcal{X}(p,q)$ whose determinant is isomorphic to the canonical bundle of $\mathcal{X}(p,q)$, 
and that the endomorphism algebra of the pullback is a non-commutative crepant resolution of $R_{p,q}$. 
We also show that a sign sequence determined from 
a triangulation of the marked annulus identifies this algebra with the Jacobian algebra of a consistent dimer model. 
Under this identification, flips in triangulations are compatible with mutations of tilting bundles, consistent dimer models, and maximal modifying modules. 
Finally, we consider the triangulations of the toric diagram that describe the projective crepant resolutions 
associated to the $0$-generated stability chamber and its opposite, 
and show that their sign sequences are, respectively, the reverse of the annulus sign sequence and the annulus sign sequence itself. 
\end{abstract}

\setcounter{tocdepth}{1}
\tableofcontents

\section{\bf Introduction} 
\label{sec_intro}

\subsection{Background}
\label{subsec_backgr}

The notion of non-commutative crepant resolutions (NCCRs) was introduced by Van den Bergh
as an algebraic substitute for crepant resolutions of singularities \cite{VdB_NCCR}. 
We first recall the definition of an NCCR. 

\begin{definition}[\cite{VdB_NCCR}]
\label{def_NCCR}
Let $R$ be a Gorenstein normal domain. An $R$-algebra $\Lambda$ is said to be a \emph{non-commutative crepant resolution} (NCCR) of $R$ 
if there exists a non-zero reflexive $R$-module $M$ such that $\Lambda\cong\End_R(M)$ 
and $\Lambda$ satisfies the following conditions: 
\begin{itemize}
\item the global dimension of $\Lambda$ is finite, 
\item $\Lambda$ is a maximal Cohen--Macaulay $R$-module. 
\end{itemize}
\end{definition}

An NCCR $\End_R(M)$ is called a \emph{splitting NCCR} if $M$ is a direct sum of reflexive $R$-modules of rank one (cf. \cite{IN_steady}), 
which is also called a \emph{toric NCCR} when $R$ is a toric ring (cf. \cite{Boc_toricNCCR} ). 
In the rest of this paper, when we consider an NCCR $\End_R(M)$, we assume that $M$ is \emph{basic}, that is, 
direct summands appearing in an indecomposable decomposition of $M$ are mutually non-isomorphic. 

\medskip

The significance of NCCRs is also reflected in their relation to derived categories of ``commutative" crepant resolutions. 
In several important cases, there exist derived equivalences between NCCRs and crepant resolutions. 
For example, three-dimensional Gorenstein quotient singularities admit both crepant resolutions and NCCRs, 
and they are derived equivalent \cite{BKR}. 
Also, the same result holds for three-dimensional Gorenstein toric singularities \cite{IU_special}. 
Such equivalences allow the geometric properties of singularities to be studied using algebraic methods, and vice versa.

\medskip 

In this paper, we focus on NCCRs of the toric compound Du Val (cDV) singularity $\Rpq$ of type $A_{p+q-1}$ which takes the form: 
\[
\Rpq\coloneqq \CC[x,y,z,v]/(xy-z^pv^q). 
\]
The existence of an NCCR of $\Rpq$ is known by several methods, e.g., \cite{Bro_dimer,HaNa_NCCR,IU_special,SpVdB_toricNCCR2,Tom_rankone, MS_NCCRalmost}. 
As shown in \cite[Example~8.5]{HaNa_NCCR} (see also Example~\ref{motivating_ex} below), an NCCR of this singularity $\Rpq$ can also be constructed from a tilting bundle on the Geigle--Lenzing weighted projective line $\calX(p,q)$, which is defined as follows.

Let $r\geq1$ be an integer, and $\bfp=(p_1,\ldots,p_r)$ be a sequence of positive integers, 
and $\lambda=(\lambda_1, \dots, \lambda_r)$ be a sequence of distinct points in $\PP^1$. 
We let $\lambda_i=[\lambda_{0,i} : \lambda_{1,i}]\in\PP^1$ $(i=1, \dots, r)$. 
We consider the ring
\[ S(\bfp,\lambda)\coloneqq \CC[T_0,T_1,X_1,\ldots,X_r]/(X_i^{p_i}-\lambda_{0,i}T_0-\lambda_{1,i}T_1 \mid i=1, \dots,r).\]
The ring $S=S(\bfp, \lambda)$ is graded by the abelian group
\[ \LL:=\frac{\ZZ\vec{x}_1\oplus\cdots\oplus \ZZ\vec{x}_r}{(\,p_1\vec{x}_1=\cdots=p_r\vec{x}_r\eqqcolon\vec{c}\,)} \]
by setting $\deg T_0=\deg T_1=\vec{c}$ and $\deg X_i=\vec{x}_i$. 
The group $\LL$ is an ordered group, by requiring that $\vec{x}\in\LL$ satisfies $\vec{x}\geq0$ if and only if $\vec{x}$ lies in 
the submonoid $\LL_+$ of $\LL$ generated by $(\vec{x}_i)_{i}$ and $\vec{c}$. 
An $\LL$-grading on $S$ amounts to saying that the scheme $\Spec S$ has an action of $G:=\Spec \CC[\LL]$. 
The \emph{Geigle--Lenzing (GL) weighted projective line} is the quotient stack 
\[ \calX=\calX(\bfp,\lambda)\coloneqq [(\Spec S\setminus \{S_+\})/G] \]
for the $G$-invariant maximal ideal $S_+=(T_0, T_1, X_1,\ldots,X_r)$. 
We define $\vec{\omega}\coloneqq(r-2)\vec{c}-\sum_{i=1}^r\vec{x}_i\in\LL$, which is called the \emph{dualizing element}, 
and let $\omega_\calX\coloneqq\calO_\calX(\vec{\omega})$. 
Note that GL weighted projective lines were generalized in \cite{HIMO} as \emph{Geigle--Lenzing  projective spaces}. 

\medskip

In this paper, we focus on the case $r=2$, in which we let $\bfp=(p,q)$. 
Then we have $S=S(p,q,\lambda)\cong \CC[X_1, X_2]$ which is graded by the abelian group 
\begin{equation}\label{eq_LL}
\LL=\frac{\ZZ\vec{x}_1\oplus\ZZ\vec{x}_2}{(p\vec{x}_1=q\vec{x}_2\eqqcolon\vec{c})}, 
\end{equation}
and the dualizing element is $\vec{\omega}=-\sum_{i=1}^r\vec{x}_i\in\LL$. 
We will denote the GL weighted projective line defined from these data by $\calX(p,q)$. 
As we will see in Theorem~\ref{GLtilting}, $\calX(p,q)$ admits a tilting bundle, which yields an NCCR of $\Rpq$ as follows. 

\begin{example}[{cf. \cite[Example~8.5]{HaNa_NCCR}}]\label{motivating_ex}
Let $\calX=\calX(p,q)$ be the Geigle--Lenzing weighted projective line. 
It was shown in \cite{GL} that $\calX$ has a tilting bundle with the form $T=\bigoplus_{0\leq\vec{x}\leq \vec{c}}\calO_\calX(\vec{x})$ (see also Theorem~\ref{GLtilting}). 
We consider the vector bundle $E=\calO_\calX(-\vec{x}_1)\oplus \calO_\calX(-\vec{x}_2)$ and its total space $\pi\colon \calY\coloneqq\Spec (\Sym E^\vee)\to \calX$. 
Note that $\bigwedge^2 E=\calO_\calX(-\vec{x}_1-\vec{x}_2)=\omega_\calX$. 
Then, we see that $\pi^\ast T$ is a tilting bundle on $\calY$ and $\End_{\calY}(\pi^\ast T)$ is an NCCR 
of the section ring $\bigoplus_{l\geq0}\Hom_\calX(\calO_\calX,\calO_\calX\otimes\Sym^lE^\vee)$ by \cite[Theorem~8.2]{HaNa_NCCR}. 
This section ring is isomorphic to the degree zero part of the $\LL$-graded ring $S[Y_1, Y_2]=\CC[X_1, X_2, Y_1, Y_2]$ 
with $\deg X_i=\vec{x}_i$ and $\deg Y_i=-\vec{x}_i$ $(i=1,2)$, and we see that 
\[
\CC[X_1, X_2, Y_1, Y_2]_0=
\CC[X_1^pY_2^q, X_2^qY_1^p, X_1Y_1, X_2Y_2]\cong \Rpq. 
\]
\end{example}

\subsection{Results}

As we saw in Example~\ref{motivating_ex}, applying the method of \cite{HaNa_NCCR} to the tilting bundle on the Geigle--Lenzing weighted projective line $\calX$ constructed in \cite{GL}, we obtain an NCCR of the toric cDV singularity $\Rpq$. 
However, this is not the only tilting bundle on $\calX$. 
Tilting bundles on $\calX$ were classified in \cite{CRZ_WPLpq} and, in particular, correspond to triangulations of a marked annulus. 
More precisely, let $p$ and $q$ be positive integers, and let $\calA_{p,q}$ be an annulus with $p$ marked points on its inner boundary 
and $q$ marked points on its outer boundary. 
There is a one-to-one correspondence between triangulations of $\calA_{p,q}$ consisting only of bridging arcs, namely arcs joining its two boundary components, and basic tilting bundles (up to isomorphism) on $\calX$ (see Theorem~\ref{thm_tilting_triang}). 
Our first result shows that an NCCR of the toric cDV singularity $\Rpq$ can be constructed from any such tilting bundle on $\calX$, 
just as in Example~\ref{motivating_ex}.

\begin{theorem}[{Theorem~\ref{thm_NCCR_anytilting} and Corollary~\ref{thm_NCCR_anytilting2}}]
\label{thm_tilting_intro}
Let $\calX$, $E$, and $\calY$ be the same as in Example~\ref{motivating_ex}. 
Let $T_\Delta$ be the tilting bundle on $\calX$ associated to a triangulation $\Delta$ of $\calA_{p,q}$ consisting only of bridging arcs 
(see Theorem~\ref{thm_tilting_triang}). 
Then, for any such triangulation $\Delta$, we see that $\pi^\ast T_\Del$ is a tilting bundle on $\calY$ 
and $\End_{\calY}(\pi^\ast T_\Del)$ is an NCCR of $\Rpq$. 
\end{theorem}

On the other hand, NCCRs of $\Rpq$ can also be constructed from consistent dimer models, 
which are bipartite graphs described on the real two-torus \cite{Bro_dimer,IU_special}. 
Thus, we are led to compare the NCCRs of $\Rpq$ constructed in Theorem~\ref{thm_tilting_intro} with those arising from consistent dimer models. Let $n=p+q$ and $(f_1, \dots, f_q, f_{q+1}, \dots, f_n)=(-1, \dots, -1, +1, \dots, +1)$. 
A consistent dimer model $\calD_\perm$ giving an NCCR of $\Rpq$ can be constructed using 
the sequence of signs $(f_{\perm(1)}, \dots, f_{\perm(n)})$ for a permutation $\perm\in \fkS_n$ (see Subsection~\ref{dimer_from_Sn}). 
In particular, the Jacobian algebra $\calP(Q_\perm, J_\perm)$ of $\calD_\perm$ 
is isomorphic to the endomorphism ring of $M_\perm$ and $\calP(Q_\perm, J_\perm)\cong \End_{\Rpq}(M_\perm)$ is an NCCR of $\Rpq$. 
Note that the module $M_\perm$ has the property called \emph{maximal modifying}, see \cite{IW_MM}. 
Also, a triangulation $\Delta$ of the annulus $\calA_{p,q}$ as in Theorem~\ref{thm_tilting_intro} determines a sign sequence $\sgn(\Delta)$ after some normalization. 
If we take a consistent dimer model $\calD_\perm$ constructed from a permutation $\perm\in \fkS_n$ such that $\sgn(\Delta)=(f_{\perm(1)}, \dots, f_{\perm(n)})$, then we have an isomorphism 
\[
\End_\calY(\pi^*T_\Delta)\cong \calP(Q_\perm, J_\perm)\cong \End_{\Rpq}(M_\perm), 
\]
see Proposition~\ref{prop_isom_perm_Delta}. 
Thus, the NCCR constructed in Theorem~\ref{thm_tilting_intro} can be realized by a consistent dimer model. 

Moreover, the construction of consistent dimer models and maximal modifying modules from triangulations of $\calA_{p,q}$ is compatible with mutation.
More precisely, a bridge flip transforms a triangulation of the annulus $\calA_{p,q}$ into another triangulation, 
and the associated tilting bundles are related by mutation (see Proposition~\ref{prop_mutation=flip}). 
On the other hand, mutations can also be defined for the consistent dimer model $\calD_\perm$ 
and the maximal modifying module $M_\perm$ constructed from a permutation $\perm$. 
These mutations correspond to the action of an adjacent transposition on $\perm\in\fkS_n$. 
If we choose a permutation $\perm$ whose associated sign sequence coincides with $\sgn(\Delta)$ for a triangulation $\Delta$ of $\calA_{p,q}$, 
then the mutation of the tilting bundle $T_\Delta$ on $\calX$ (equivalently, a bridge flip of $\Delta$) 
is compatible with the corresponding mutations of the consistent dimer model $\calD_\perm$ 
and the maximal modifying module $M_\perm$ (equivalently, the action of an adjacent transposition on $\perm\in\fkS_n$); see Proposition~\ref{prop_compati_MMmut}. 

Crepant resolutions of $\Spec \Rpq$ can also be constructed from dimer models. 
Consider representations of the quiver with relations $(Q_\perm, J_\perm)$ with dimension vector $(1, \dots, 1)$ associated with a consistent dimer model $\calD_\perm$. 
For a generic stability parameter $\theta\in\Theta(Q_\perm)_\RR$, one can construct a moduli space $\calM_\theta$ parametrizing representations satisfying 
the $\theta$-stability condition (see Definition~\ref{def_stability}). 
This moduli space gives a projective crepant resolution of $\Spec \Rpq$ (see Theorem~\ref{thm_crepant_dimer}). 
The space $\Theta(Q_\perm)_\RR$ of stability parameters admits a wall-and-chamber structure, 
and parameters in the same chamber yield isomorphic projective crepant resolutions. 
We therefore write $\calM_C$ for the moduli space associated with a parameter $\theta$ contained in a chamber $C$. 
On the other hand, since $\Spec \Rpq$ is a toric variety, these resolutions can also be described by subdivisions of the associated cone. 
In particular, the intersection of the cone defining $\Rpq$ with the hyperplane at height one is a trapezoid $\Pi=\Pi(p,q)$ with vertices $(0,0),(q,0),(p,1),(0,1)$ (see Subsection~\ref{subsec_cDV_toric}), and the subdivision of the cone induces a triangulation of $\Pi$. 
We denote by $\Pi_C$ the triangulation of $\Pi$ corresponding to the projective crepant resolution $\calM_C$. 
Since $\Pi$ is a trapezoid, we can associate a sign sequence $\sgn(\Pi_C)$ with this triangulation (see Subsection~\ref{subsec_crepant}). 
In particular, for the distinguished chamber $C^+$ which contains ``$0$-generated" stability parameters,  
the sign sequence $\sgn(\Pi_{C^+})$ coincides with the reverse of $\sgn(\Delta)$ (see Theorem~\ref{thm_compare_triang}).

\subsection{Notation and Conventions}
In this paper, we suppose that all modules are left modules. 
For a ring $A$, we denote by $\mc \, A$ the category of finitely generated left $A$-modules. 
For a variety (or stack) $X$, we denote by $\coh \, X$ the category of coherent sheaves on $X$.

\section{\bf Tilting theory for Geigle--Lenzing weighted projective lines} 
\label{sec_GLline}

\subsection{Tilting bundles on Geigle--Lenzing weighted projective lines}

In this subsection, we consider tilting bundles for the GL weighted projective line $\calX=\calX(p,q)$ defined in the previous section. 
We first note that $\calX$ can be considered as a toric Deligne--Mumford stack, and we have $\Pic(\calX)=\LL$ 
(see \cite[Section~8]{HaNa_NCCR}). 

\medskip

We note basic properties of vector bundles on $\calX$. 

\begin{proposition}[{cf. \cite{GL}}]
\label{prop_bundle_GL}
For the GL weighted projective line $\calX=\calX(p,q)$, we have the following. 
\begin{itemize}
\setlength{\parskip}{0pt} 
\setlength{\itemsep}{3pt}
\item[(1)] Any indecomposable vector bundle on $\calX$ is a line bundle.
\item[(2)] For $\vec{x}, \vec{y}\in \LL$, we have $\Hom_\calX(\calO_\calX(\vec{x}), \calO_\calX(\vec{y}))=S_{\vec{y}-\vec{x}}$. 
\end{itemize}
\end{proposition}

\begin{definition}
\label{def_tilting}
A coherent sheaf $T$ on $\calX$ is called a \emph{tilting sheaf} if $\Ext^1_\calX(T,T)=0$ and $T$ is a \emph{generator} of $\rmD^\rmb(\coh\, \calX)$ in the sense that an object $F$ in $\rmD^\rmb(\coh\, \calX)$ satisfying $\Hom^\bullet_\calX(T,F)=0$ is the zero object. 
A tilting sheaf $T$ is called a \emph{tilting bundle} if $T$ is a vector bundle on $\calX$. 
\end{definition}

In the rest of this paper, we assume that any tilting bundle $T$ is \emph{basic}, that is, direct summands appearing in 
an indecomposable decomposition of $T$ are mutually non-isomorphic. 

\begin{theorem}[{\cite[Proposition~4.1]{GL}}]
\label{GLtilting}
A vector bundle $T=\bigoplus_{0\le \vec{x}\le\vec{c}}\calO_\calX(\vec{x})$ on $\calX$ is a tilting bundle, which induces a triangle equivalence 
$\mathbf{R}\hspace{-1pt}\Hom(T, -)\colon \rmD^\rmb(\coh \, \calX)\simeq \rmD^\rmb(\mc \End_\calX(T)^{\rm op})$. 
\end{theorem}

Note that the endomorphism ring $\End_\calX(T)$ given in Theorem~\ref{GLtilting} is called the \emph{canonical algebra} \cite{Ringel_tame}. 

\medskip

A geometric interpretation of coherent sheaves on $\calX$ in terms of an annulus with marked points was given in \cite{CRZ_WPLpq}. 
As one of the applications, it was shown that basic tilting sheaves on $\calX$ can be characterized by triangulations of such an annulus (see \cite[Theorem~4.3]{CRZ_WPLpq}). 
In the following, we review some results in \cite{CRZ_WPLpq} and fix notation. 

\begin{figure}[H]
\begin{center}
\scalebox{0.7}{
\begin{tikzpicture}
\newcommand{\edgewidth}{0.03cm} 
\newcommand{\radwidtha}{0.8} 
\newcommand{\radwidthb}{2} 
\fill[line width=\edgewidth, lightgray!30](0,0)circle[radius=3];
    \draw[line width=\edgewidth, fill=white](0,0)circle[radius=\radwidthb];
    \draw[line width=\edgewidth, fill=lightgray!30] (0,0) circle[radius=\radwidtha];
\foreach \a/\r in {270/\radwidtha,210/\radwidtha, 330/\radwidtha, 
270/\radwidthb,220/\radwidthb, 320/\radwidthb} {
\node at (\a:\r) {\Large$\bullet$}; 
};
\node at (275:\radwidtha+0.5) {\scriptsize$\left(\frac{0}{p} \right)_+$}; 
\node at (330:\radwidtha+0.5) {\scriptsize$\left(\frac{1}{p} \right)_+$}; 
\node at (210:\radwidtha+0.5) {\scriptsize$\left(\frac{p-1}{p} \right)_+$}; 
\node at (272:\radwidthb+0.5) {\scriptsize$\left(\frac{0}{q} \right)_-$}; 
\node at (320:\radwidthb+0.5) {\scriptsize$\left(\frac{1}{q} \right)_-$}; 
\node at (220:\radwidthb+0.5) {\scriptsize$\left(\frac{q-1}{q} \right)_-$}; 
\end{tikzpicture}}
\end{center}
\caption{The annulus $\calA_{p,q}$ with marked points}
\label{fig_annulus}
\end{figure}
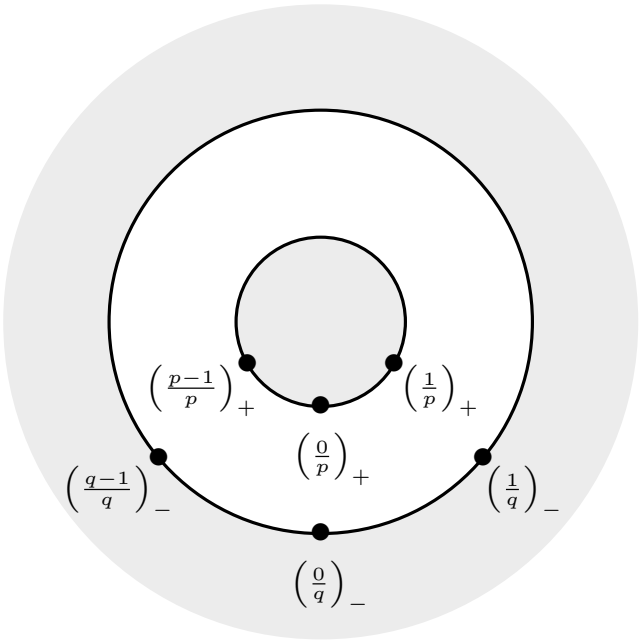

First, following \cite{BT_geometric,CRZ_WPLpq}, we introduce an annulus with some marked points and its universal cover. 
As before, let $p,q$ be positive integers. 
We denote an annulus that has $p$ marked points on the inner boundary and $q$ marked points on the outer boundary by $\calA_{p,q}$. 
For simplicity, we suppose that the marked points on the two boundaries of $\calA_{p,q}$ are arranged in equidistance. 
We label the marked points on the inner boundary with $\big(\frac{0}{p}\big)_+, \big(\frac{1}{p}\big)_+, \dots, \big(\frac{p-1}{p}\big)_+$, 
and those on the outer boundary with $\big(\frac{0}{q}\big)_-, \big(\frac{1}{q}\big)_-, \dots, \big(\frac{q-1}{q}\big)_-$ as shown in Figure~\ref{fig_annulus}. 

Let $\Cyl$ be a cylinder of height one with $p$ marked points on the upper boundary $\partial$ and 
$q$ marked points on the lower boundary $\partial^\prime$. 
The cylinder $\Cyl$ can be seen as a  rectangle with all sides of length one by identifying two vertical sides. 
We will identify the annulus $\calA_{p,q}$ with $\Cyl$ by considering $\partial$ (resp. $\partial^\prime$) as the inner (resp. outer) boundary of $\calA_{p,q}$. 
In this identification, the marked points $\big(\frac{0}{p}\big)_+, \big(\frac{1}{p}\big)_+, \dots, \big(\frac{p-1}{p}\big)_+$ on $\calA_{p,q}$ are respectively denoted by 
$\big(\frac{0}{p},1\big), \big(\frac{1}{p},1\big), \dots, \big(\frac{p-1}{p},1\big)$ on $\Cyl$. 
Also, the marked points $\big(\frac{0}{q}\big)_-, \big(\frac{1}{q}\big)_-, \dots, \big(\frac{q-1}{q}\big)_-$ on $\calA_{p,q}$ are respectively denoted by 
$\big(\frac{0}{q},0\big), \big(\frac{1}{q},0\big), \dots, \big(\frac{q-1}{q},0\big)$ on $\Cyl$. 

\begin{figure}[H]
\begin{center}
\scalebox{0.8}{
\begin{tikzpicture}
\newcommand{\edgewidth}{0.03cm} 

\draw[line width=\edgewidth] (0,0)--(7,0); \draw[line width=\edgewidth] (0,1.5)--(7,1.5); 
\draw[line width=\edgewidth, dashed] (0,0)--(0,1.5); \draw[line width=\edgewidth, dashed] (7,0)--(7,1.5); 
\draw[line width=\edgewidth, dotted] (3.2,-0.5)--(3.8,-0.5); \draw[line width=\edgewidth, dotted] (3.2,2)--(3.8,2); 

\foreach \a/\b in {0/0,2/0,5/0,7/0, 0/1.5,1.5/1.5,5.5/1.5,7/1.5} {
\node at (\a,\b) {\Large$\bullet$};};
\node at (-0.6,0) {$\partial^\prime$}; \node at (-0.6,1.5) {$\partial$}; 
\foreach \a/\n in {0/0, 2/1, 5/q-1,7/0}{\node at (\a,-0.5) {$\big(\frac{\n}{q},0\big)$};}; 
\foreach \a/\n in {0/0, 1.5/1, 5.5/p-1,7/0}{\node at (\a,2) {$\big(\frac{\n}{p},1\big)$};}; 

\end{tikzpicture}}
\end{center}
\caption{The cylinder $\Cyl$ (described as a rectangle)}
\label{fig_Cyl}
\end{figure}
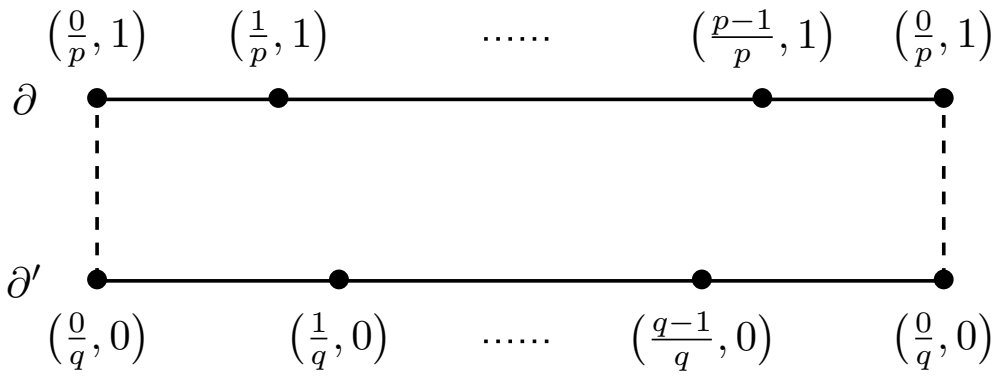

To observe these geometric objects, it will be convenient to use the universal cover $(\UU, \pr_{p,q})$ of $\Cyl$ (see Figure~\ref{fig_universal_cov}), 
where $\UU\coloneqq\{(x,y)\in\RR^2 \mid 0\le y\le1\}$ and $\pr_{p,q}$ is the covering map 
\[
\pr=\pr_{p,q} \colon \UU\to \Cyl \quad ((x,y)\mapsto (x-\lfloor x\rfloor, y)). 
\]
Identifying $\Cyl$ with $\calA_{p,q}$, we can also consider that $(\UU, \pr_{p,q})$ is the universal cover of $\calA_{p,q}$. 
We also use the notation $\partial, \partial^\prime$ for the boundaries of $\UU$. 
The universal cover $\UU$ has the marked points $\big(\frac{i}{p},1)$ on $\partial$ and $\big(\frac{j}{q},0)$ on $\partial^\prime$ for $i, j\in\ZZ$, 
in which $\pr(\big(\frac{i}{p},1))=\big(\frac{i^\prime}{p},1)$ for some $i^\prime=0,1, \dots, p-1$ with $i \equiv i^\prime\pmod p$ 
and $\pr(\big(\frac{j}{q},0))=\big(\frac{j^\prime}{q},0)$ for some $j^\prime=0,1, \dots, q-1$ with $j \equiv j^\prime\pmod q$.

\begin{figure}[H]
\begin{center}
\scalebox{0.8}{
\begin{tikzpicture}
\newcommand{\edgewidth}{0.03cm} 

\draw[line width=\edgewidth] (-1,0)--(15,0); \draw[line width=\edgewidth] (-1,1.5)--(15,1.5); 
\draw[line width=\edgewidth, dashed] (0,0)--(0,1.5); \draw[line width=\edgewidth, dashed] (7,0)--(7,1.5); \draw[line width=\edgewidth, dashed] (14,0)--(14,1.5); 
\draw[line width=\edgewidth, dotted] (3.2,-0.5)--(3.8,-0.5); \draw[line width=\edgewidth, dotted] (3.2,2)--(3.8,2); 
\draw[line width=\edgewidth, dotted] (10.2,-0.5)--(10.8,-0.5); \draw[line width=\edgewidth, dotted] (10.2,2)--(10.8,2); 
\draw[line width=\edgewidth, dotted] (-1,0.75)--(-0.5,0.75); \draw[line width=\edgewidth, dotted] (14.5,0.75)--(15,0.75); 

\foreach \a/\b in {0/0,2/0,5/0,7/0, 9/0,12/0,14/0, 0/1.5,1.5/1.5,5.5/1.5,7/1.5, 8.5/1.5, 12.5/1.5, 14/1.5} {
\node at (\a,\b) {\Large$\bullet$};};
\node at (-1.6,0) {$\partial^\prime$}; \node at (-1.6,1.5) {$\partial$}; 
\foreach \a/\n in {0/0, 2/1, 5/q-1,7/q, 9/q+1, 12/2q-1, 14/2q}{\node at (\a,-0.5) {$\big(\frac{\n}{q},0\big)$};}; 
\foreach \a/\n in {0/0, 1.5/1, 5.5/p-1,7/p, 8.5/p+1, 12.5/2p-1, 14/2p}{\node at (\a,2) {$\big(\frac{\n}{p},1\big)$};}; 

\end{tikzpicture}}
\end{center}
\caption{The universal cover $\UU$ of $\Cyl$ (and $\calA_{p,q}$)}
\label{fig_universal_cov}
\end{figure}

We then define arcs in the marked annulus $\calA_{p,q}$ and its universal cover $\UU$ (see \cite[Section~4]{BT_geometric}, \cite[Section~3]{CRZ_WPLpq} for more details).

\begin{definition}[{cf. \cite[Definitions~3.1 and 3.2]{CRZ_WPLpq}}]
A continuous function $c\colon [0,1]\to \UU$ with $c(t)\in \UU{\setminus}(\partial\cup\partial^\prime)$ for any $t\in (0,1)$ 
is said to be a \emph{curve} in $\UU$. 
An \emph{arc} in $\UU$ is a curve whose endpoints are marked points on $\UU$, 
and which does not intersect itself in the interior of $\UU$. 
The interior of the arc is disjoint from the boundary of $\UU$ and it does not cut out a monogon or digon. 
An arc $\alpha$ in $\UU$ is called a \emph{bridging arc} if one endpoint of $\alpha$ lies on the boundary $\partial$ and the other one lies on $\partial^\prime$. 
\end{definition}

In \cite{CRZ_WPLpq}, a bridging arc oriented from the boundary $\partial^\prime$ to $\partial$ is called a positive bridging arc. 
In this paper, however, we always assume that bridging arcs are equipped with this orientation and simply refer to them as bridging arcs. 
We denote a bridging arc starting from the marked point $\big(\frac{j}{q},0)$ on $\partial^\prime$ and ending at the marked point $\big(\frac{i}{p},1)$ on $\partial$ by $\big[\frac{j}{q},\frac{i}{p}\big]$. 

Similarly, we define bridging arcs in the marked annulus $\calA_{p,q}$. 

\begin{definition}
Let $\pr\colon \UU\to \calA_{p,q}$ be the universal cover of $\calA_{p,q}$ (or $\Cyl$). 
For a bridging arc $\alpha$ in $\UU$, we call $\pr(\alpha)$ a \emph{bridging curve} in $\calA_{p,q}$. 
Moreover, we call $\pr(\alpha)$ a \emph{bridging arc} in $\calA_{p,q}$ if it is an arc in $\calA_{p,q}$, 
that is, it does not intersect itself in the interior of $\calA_{p,q}$. 
\end{definition}

In the following, we consider curves and arcs up to homotopy. 
In particular, for a bridging curve $\pr(\alpha)$ in $\calA_{p,q}$, we can take a bridging arc in $\calA_{p,q}$ homotopic to $\pr(\alpha)$. 

\begin{theorem}[{\cite[Theorem~3.4]{CRZ_WPLpq}}]
\label{thm_char_linebdl}
The indecomposable vector bundles on $\calX$ (which are line bundles by Proposition~\ref{prop_bundle_GL}) are parametrized by the homotopy classes of bridging curves in $\calA_{p,q}$. 
The parametrization is given by assigning $\phi(\gamma)\coloneqq \calO_\calX(i\vec{x_1}-j\vec{x_2})$ to a bridging curve $\gamma=\pr(\big[\frac{j}{q},\frac{i}{p}\big])$. 
\end{theorem}

We then consider a triangulation of the marked annulus $\calA_{p,q}$. 
A \emph{triangulation} $\Delta$ of $\calA_{p,q}$ is a maximal collection of arcs that do not intersect in the interior of $\calA_{p,q}$, 
and the number of arcs comprising $\Delta$ is $p+q$ (see \cite[Section~2]{ABCJP}). 
We focus on triangulations of $\calA_{p,q}$ consisting of bridging arcs, 
and denote the set of bridging arcs in a triangulation $\Delta$ by $\Gamma_\Delta$. 

\begin{theorem}[{\cite[Theorems~3.4 and 4.3]{CRZ_WPLpq}}]
\label{thm_tilting_triang}
The tilting bundles on $\calX$ correspond bijectively to the triangulations of $\calA_{p,q}$ given by bridging arcs. 
Precisely, the tilting bundle corresponding to a triangulation $\Delta$ can be given as $T_\Delta\coloneqq\bigoplus_{\gamma\in\Gamma_\Delta}\phi(\gamma)$. 
\end{theorem}

\begin{remark}
By \cite[Theorems~3.4 and 4.3]{CRZ_WPLpq}, if we consider a triangulation involving \emph{peripheral arcs} (see \cite[Definition~3.2]{CRZ_WPLpq}), 
which are arcs in $\UU$ whose endpoints both lie on $\partial$ or both on $\partial^\prime$, we obtain a tilting sheaf on $\calX$, but it is not a vector bundle. 
Since our main interests in this paper are tilting bundles, in the rest of this paper, we assume that all triangulations of $\calA_{p,q}$ consist only of bridging arcs. 
\end{remark}

\begin{figure}[H]
\begin{center}
\begin{tikzpicture}
\newcommand{\edgewidth}{0.03cm} 
\newcommand{\radwidtha}{0.8} 
\newcommand{\radwidthb}{2} 

\node at (0,0)  {\scalebox{0.7}{
\begin{tikzpicture}
\fill[line width=\edgewidth, lightgray!30](0,0)circle[radius=2.8];
    \draw[line width=\edgewidth, fill=white](0,0)circle[radius=\radwidthb];
    \draw[line width=\edgewidth, fill=lightgray!30] (0,0) circle[radius=\radwidtha];
\foreach \a/\r/\n in {270/\radwidtha/p0,90/\radwidtha/p1, 270/\radwidthb/q0,30/\radwidthb/q1, 150/\radwidthb/q2} 
{\coordinate (N\n) at (\a:\r);}; 
\draw[line width=\edgewidth,red] (Np0)--(Nq0); 
\draw[line width=\edgewidth,red] (Np0)to[bend right=70](Nq1); 
\draw[line width=\edgewidth,red] (Np0).. controls (230:2.3) and (180:2) .. (Nq2);
\draw[line width=\edgewidth,red] (Np1)to[bend left=30](Nq1); 
\draw[line width=\edgewidth,red] (Np0).. controls (210:2.8) and (110:3.2) .. (Nq1);
\foreach \n in {p0,p1,q0,q1,q2}{\node at (N\n) {\Large$\bullet$};}; 
\end{tikzpicture}}};

\node at (6,0){
\scalebox{0.8}{
\begin{tikzpicture}
\draw[line width=\edgewidth] (0,0)--(6,0); \draw[line width=\edgewidth] (0,1.5)--(6,1.5); 
\foreach \a/\b/\n in {0/0/q0,2/0/q1,4/0/q2,6/0/q3, 0/1.5/p0,3/1.5/p1,6/1.5/p2} {\coordinate (N\n) at (\a,\b);}; 
 
\node at (-0.6,0) {$\partial^\prime$}; \node at (-0.6,1.5) {$\partial$}; 
\foreach \a/\n in {0/0, 2/1, 4/2, 6/0}{\node at (\a,-0.5) {$\big(\frac{\n}{3},0\big)$};}; 
\foreach \a/\n in {0/0, 3/1,6/0}{\node at (\a,2) {$\big(\frac{\n}{2},1\big)$};}; 

\foreach \n/\m in {p0/q0, p0/q1,p1/q1, p2/q1, p2/q2, p2/q3}{
\draw[line width=\edgewidth,red] (N\n)--(N\m);};
\foreach \n in {p0,p1,p2,q0,q1,q2,q3} {\node at (N\n) {\Large$\bullet$};}; 
\end{tikzpicture}}};

\end{tikzpicture}
\end{center}
\caption{An example of triangulations of the annulus $\calA_{2,3}$ (and the cylinder $\calC_{2,3}$)}
\label{fig_annulus_23}
\end{figure}
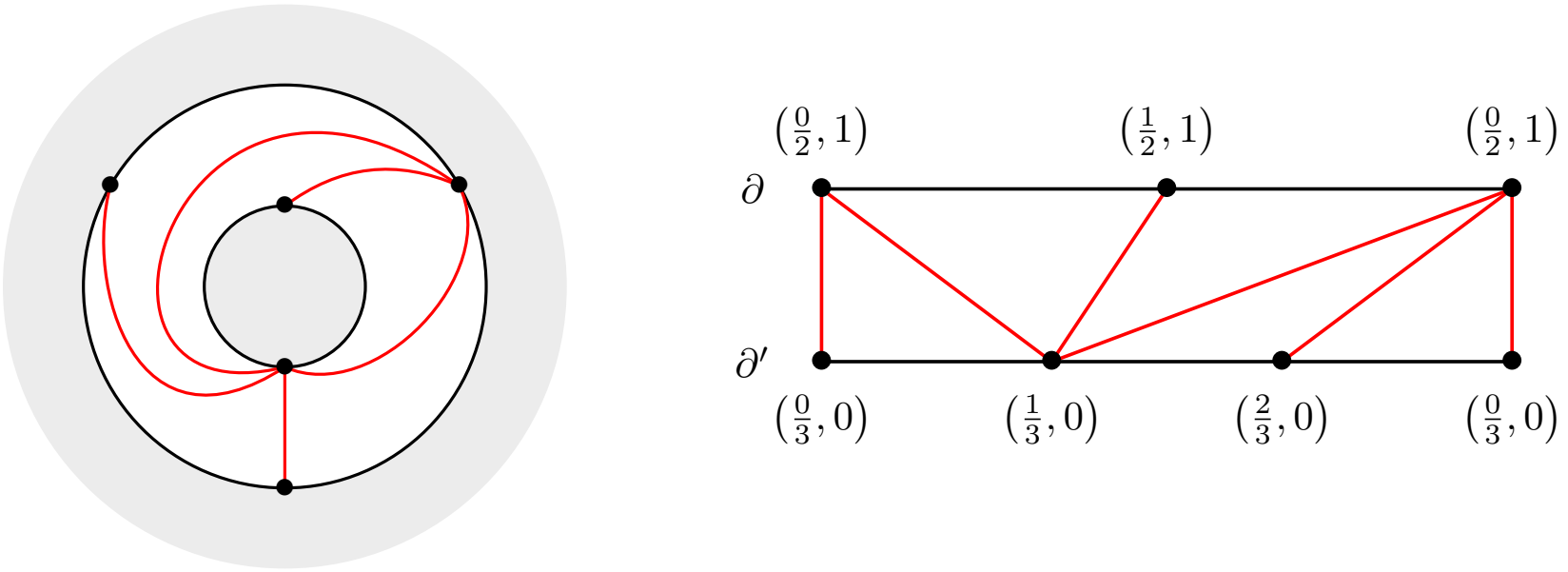

\begin{example}\label{ex_tilting_23a}
Let $(p,q)=(2,3)$, and consider a triangulation $\Delta$ of the annulus $\calA_{2,3}$ as shown on the left of Figure~\ref{fig_annulus_23}. 
In the universal cover $\UU$, this triangulation is depicted as on the right of Figure~\ref{fig_annulus_23}. 
For each bridging arc $\gamma$ appearing in this triangulation, we can associate a line bundle $\phi(\gamma)$ by Theorem~\ref{thm_char_linebdl}, 
and then we have 
\[
T_\Delta=\calO_\calX\oplus \calO_\calX(-\vec{x_2})\oplus\calO_\calX(\vec{x_1}-\vec{x_2})\oplus\calO_\calX(2\vec{x_1}-\vec{x_2})\oplus\calO_\calX(2\vec{x_1}-2\vec{x_2}). 
\]
By Theorem~\ref{thm_tilting_triang}, $T_\Delta$ is a tilting bundle on $\calX=\calX(2,3)$. 
\end{example}

\subsection{Mutations of tilting bundles}

As in Theorem~\ref{thm_tilting_triang}, tilting bundles on $\calX$ correspond to triangulations of $\calA_{p,q}$. 
In this subsection, we present the results \cite[Propositions~4.7, 5.3 and 5.9]{CRZ_WPLpq} which show that 
a ``flip" of a certain arc in a triangulation of $\calA_{p,q}$ induces a mutation of a tilting bundle on $\calX$. 

\medskip

We consider the tilting bundle $T_\Delta=\bigoplus_{\gamma\in\Gamma_\Delta}\phi(\gamma)$ on $\calX$ given by a triangulation $\Delta$ of $\calA_{p,q}$ (see Theorem~\ref{thm_tilting_triang}). 
For each bridging arc $\delta$ in $\Gamma_\Delta$, there are at most two tilting bundles containing the vector bundle 
$\bigoplus_{\gamma\in\Gamma_\Delta{\setminus}\{\delta\}}\phi(\gamma)$ as a direct summand by \cite[Corollary~4.5]{CRZ_WPLpq}. 
(Note that if we take tilting sheaves into account, then there are precisely two basic tilting sheaves satisfying this property.) 
If there exists a line bundle $L\not\cong \phi(\delta)$ such that $L\oplus \bigoplus_{\gamma\in\Gamma_\Delta{\setminus}\{\delta\}}\phi(\gamma)$ is also a tilting bundle on $\calX$, 
then we call this tilting bundle the \emph{(bundle) mutation} of $T_\Delta$ at $\delta$ and denote it by $\mu_\delta(T_\Delta)$. 

\medskip

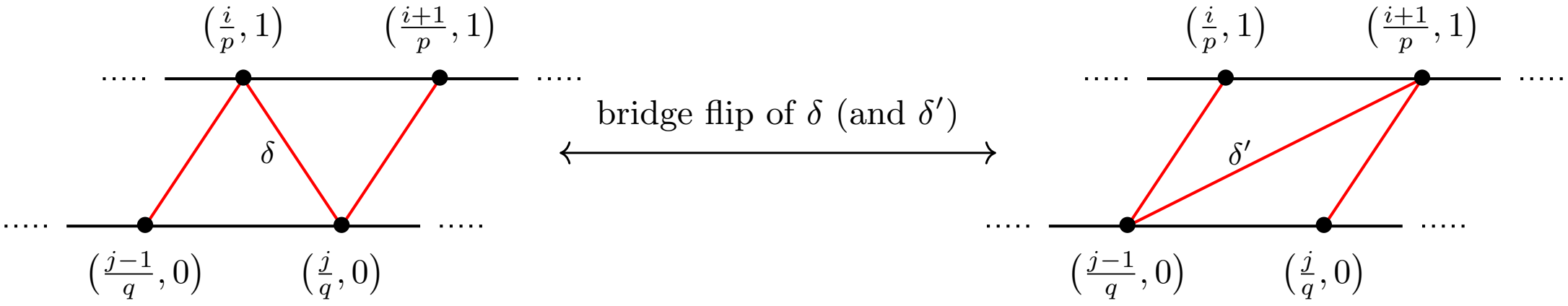
\begin{figure}[H]
\begin{center}
\begin{tikzpicture}
\newcommand{\edgewidth}{0.03cm} 
\newcommand{\radwidtha}{0.8} 
\newcommand{\radwidthb}{2} 

\node at (0,0){
\scalebox{0.9}{
\begin{tikzpicture}
\draw[line width=\edgewidth] (-0.8,0)--(2.8,0); \draw[line width=\edgewidth] (0.2,1.5)--(3.8,1.5); 
\draw[line width=\edgewidth, dotted] (-1,0)--(-1.5,0); \draw[line width=\edgewidth, dotted] (3,0)--(3.5,0); 
\draw[line width=\edgewidth, dotted] (0,1.5)--(-0.5,1.5); \draw[line width=\edgewidth, dotted] (4,1.5)--(4.5,1.5); 
\foreach \a/\b/\n in {0/0/q0,2/0/q1, 1/1.5/p0,3/1.5/p1} {\coordinate (N\n) at (\a,\b);}; 
 
\foreach \a/\n in {0/j-1, 2/j}{\node at (\a,-0.5) {$\big(\frac{\n}{q},0\big)$};}; 
\foreach \a/\n in {1/i, 3/i+1}{\node at (\a,2) {$\big(\frac{\n}{p},1\big)$};}; 

\foreach \n/\m in {p0/q0, p1/q1, p0/q1}{
\draw[line width=\edgewidth,red] (N\n)--(N\m);};
\foreach \n in {p0,p1,q0,q1} {\node at (N\n) {\Large$\bullet$};}; 
\node at (1.25,0.75) {\small $\delta$}; 
\end{tikzpicture}}};

\draw[line width=0.02cm,<->] (2.5,0)--(6.5,0); \node at (4.5,0.35) {\text{\small bridge flip of $\delta$ (and $\delta^\prime$)}}; 

\node at (9,0){
\scalebox{0.9}{
\begin{tikzpicture}
\draw[line width=\edgewidth] (-0.8,0)--(2.8,0); \draw[line width=\edgewidth] (0.2,1.5)--(3.8,1.5); 
\draw[line width=\edgewidth, dotted] (-1,0)--(-1.5,0); \draw[line width=\edgewidth, dotted] (3,0)--(3.5,0); 
\draw[line width=\edgewidth, dotted] (0,1.5)--(-0.5,1.5); \draw[line width=\edgewidth, dotted] (4,1.5)--(4.5,1.5); 
\foreach \a/\b/\n in {0/0/q0,2/0/q1, 1/1.5/p0,3/1.5/p1} {\coordinate (N\n) at (\a,\b);}; 
 
\foreach \a/\n in {0/j-1, 2/j}{\node at (\a,-0.5) {$\big(\frac{\n}{q},0\big)$};}; 
\foreach \a/\n in {1/i, 3/i+1}{\node at (\a,2) {$\big(\frac{\n}{p},1\big)$};}; 

\foreach \n/\m in {p0/q0, p1/q1, p1/q0}{
\draw[line width=\edgewidth,red] (N\n)--(N\m);};
\foreach \n in {p0,p1,q0,q1} {\node at (N\n) {\Large$\bullet$};}; 
\node at (1.15,0.75) {\small $\delta^\prime$}; 
\end{tikzpicture}}};

\end{tikzpicture}
\end{center}
\caption{A bridge flip in a triangulation of $\calA_{p,q}$}
\label{fig_flip}
\end{figure}

We then observe that mutations of tilting bundles can be induced by a geometric operation which we call a bridge flip. 
Let $\delta$ be a bridging arc appearing in a triangulation $\Delta$ of $\calA_{p,q}$. 
Suppose that $\delta$ is one diagonal of the quadrilateral formed by the two triangles in $\Delta$ containing $\delta$. 
The \emph{bridge flip} of $\delta$ in $\Delta$ is the operation that replaces the bridging arc $\delta$ by the other bridging arc $\delta^\prime$ of the same quadrilateral and keeps all other arcs unchanged  (see Figure~\ref{fig_flip}). 
A bridging arc $\delta$ is said to be \emph{bridge flippable} if we can apply the bridge flip to $\delta$. 
After applying the bridge flip of $\delta$, we obtain a new triangulation which we will denote by $\mu_\delta(\Delta)$. 

A bridge flip of a bridging arc $\delta$ is compatible with the mutation at $\delta$ as follows.

\begin{proposition}[{\cite[Propositions~4.7 and 5.3]{CRZ_WPLpq}}]
\label{prop_mutation=flip}
Let $\Delta$ be a triangulation of $\calA_{p,q}$. Let $\delta$ be a bridge flippable arc appearing in a triangulation $\Delta$ with the form as in Figure~\ref{fig_flip}. Then we have 
\[\mu_\delta(T_\Delta)=\phi(\delta^\prime)\oplus \bigoplus_{\gamma\in\Gamma_\Delta{\setminus}\{\delta\}}\phi(\gamma)
=T_{\mu_\delta(\Delta)}, 
\]
which is a tilting bundle on $\calX$. 
\end{proposition}

\medskip

\begin{figure}[H]
\begin{center}
\begin{tikzpicture}
\newcommand{\edgewidth}{0.03cm} 
\newcommand{\radwidtha}{0.8} 
\newcommand{\radwidthb}{2} 

\node at (0,0)  {\scalebox{0.7}{
\begin{tikzpicture}
\fill[line width=\edgewidth, lightgray!30](0,0)circle[radius=2.8];
    \draw[line width=\edgewidth, fill=white](0,0)circle[radius=\radwidthb];
    \draw[line width=\edgewidth, fill=lightgray!30] (0,0) circle[radius=\radwidtha];
\foreach \a/\r/\n in {270/\radwidtha/p0,90/\radwidtha/p1, 270/\radwidthb/q0,30/\radwidthb/q1, 150/\radwidthb/q2} 
{\coordinate (N\n) at (\a:\r);}; 
\draw[line width=\edgewidth,red] (Np0)--(Nq0); 
\draw[line width=\edgewidth,red] (Np0)to[bend right=70](Nq1); 
\draw[line width=\edgewidth,red] (Np0)to[bend left=70](Nq2); 
\draw[line width=\edgewidth,red] (Np1)to[bend left=30](Nq1); 
\draw[line width=\edgewidth,red] (Np1)to[bend right=30](Nq2); 
\foreach \n in {p0,p1,q0,q1,q2}{\node at (N\n) {\Large$\bullet$};}; 
\end{tikzpicture}}};

\node at (6,0){
\scalebox{0.8}{
\begin{tikzpicture}
\draw[line width=\edgewidth] (0,0)--(6,0); \draw[line width=\edgewidth] (0,1.5)--(6,1.5); 
\foreach \a/\b/\n in {0/0/q0,2/0/q1,4/0/q2,6/0/q3, 0/1.5/p0,3/1.5/p1,6/1.5/p2} {\coordinate (N\n) at (\a,\b);}; 
 
\node at (-0.6,0) {$\partial^\prime$}; \node at (-0.6,1.5) {$\partial$}; 
\foreach \a/\n in {0/0, 2/1, 4/2, 6/0}{\node at (\a,-0.5) {$\big(\frac{\n}{3},0\big)$};}; 
\foreach \a/\n in {0/0, 3/1,6/0}{\node at (\a,2) {$\big(\frac{\n}{2},1\big)$};}; 

\foreach \n/\m in {p0/q0, p0/q1,p1/q1, p1/q2, p2/q2, p2/q3}{
\draw[line width=\edgewidth,red] (N\n)--(N\m);};
\foreach \n in {p0,p1,p2,q0,q1,q2,q3} {\node at (N\n) {\Large$\bullet$};}; 
\end{tikzpicture}}};

\end{tikzpicture}
\end{center}
\caption{A bridge flip of $\delta=\pr(\big[\frac{1}{3},\frac{2}{2}\big])$ in the triangulation of $\calA_{p,q}$ given in Figure~\ref{fig_annulus_23}}
\label{fig_annulus_23_flip}
\end{figure}
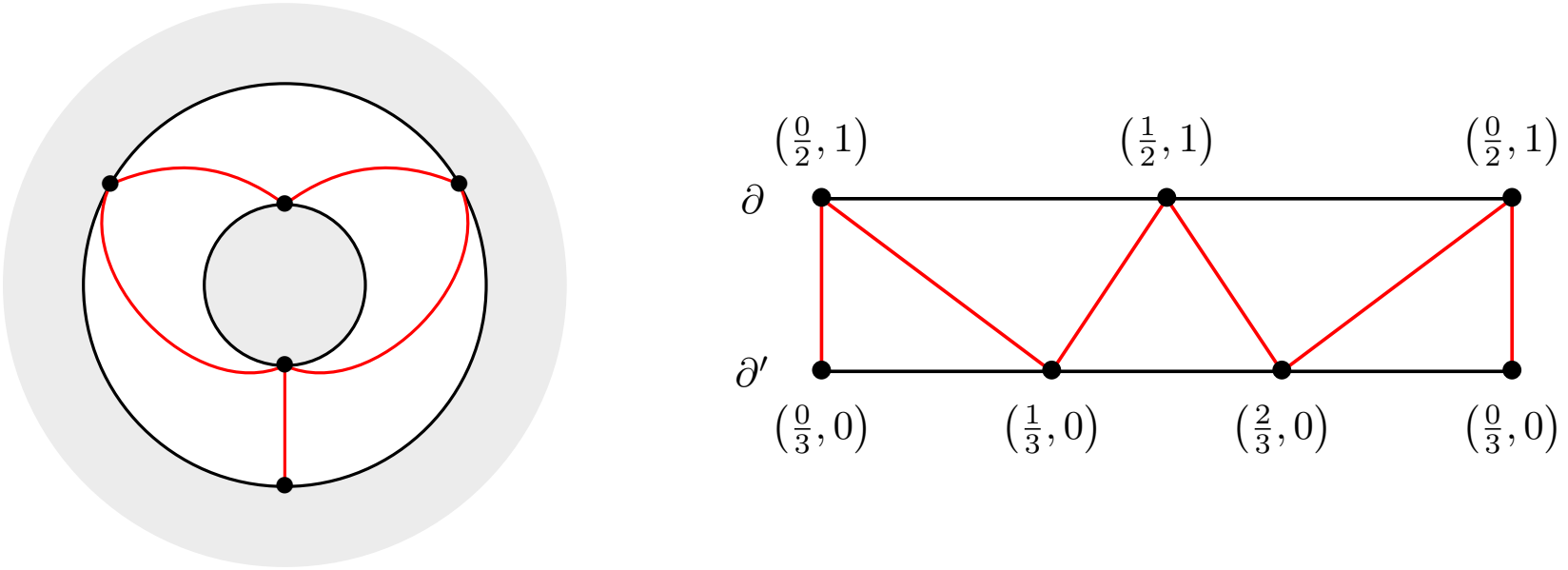

\begin{example}\label{ex_tilting_23b}
We consider the triangulation $\Delta$ of $\calA_{p,q}$ given in Figure~\ref{fig_annulus_23} 
and the associated tilting bundle $T_\Delta$ (see Example~\ref{ex_tilting_23a}). 
The arc $\delta=\pr(\big[\frac{1}{3},\frac{2}{2}\big])$ appearing in $\Delta$ is bridge flippable, 
and the bridge flip of $\delta$ yields a triangulation $\mu_\delta(\Delta)$ of $\calA_{p,q}$ as shown in Figure~\ref{fig_annulus_23_flip}. 
By Proposition~\ref{prop_mutation=flip}, the associated tilting bundle $T_{\mu_\delta(\Delta)}$ coincides with the mutation $\mu_\delta(T_\Delta)$ of $T_\Delta$ at $\delta$, taking the following form: 
\[
\mu_\delta(T_\Delta)=\calO_\calX\oplus \calO_\calX(-\vec{x_2})\oplus\calO_\calX(\vec{x_1}-\vec{x_2})\oplus\calO_\calX(\vec{x_1}-2\vec{x_2})\oplus\calO_\calX(2\vec{x_1}-2\vec{x_2})=T_{\mu_\delta(\Delta)}. 
\]
\end{example}

Moreover, all tilting bundles are related by mutations. 

\begin{proposition}[{\cite[Proposition~5.9]{CRZ_WPLpq}}]
\label{prop_tilting_connected}
The tilting bundles on $\calX$, which correspond bijectively to triangulations of $\calA_{p,q}$, can be transformed into each other via mutations. 
\end{proposition}

\section{\bf NCCRs for toric compound Du Val singularities}
\label{sec_NCCR_cDV}

In this section, we review some results concerning NCCRs of toric compound Du Val singularities following \cite{IW_cAn,Nag,Nak_cAn}. 

\subsection{Preliminaries on toric compound Du Val singularities}
\label{subsec_cDV_toric}

In this subsection, we consider the \emph{toric compound Du Val (cDV) singularity} with the form 
\[
\Rpq\coloneqq \CC[x,y,z,v]/(xy-z^pv^q), 
\]
for positive integers $p, q$, which is also called the \emph{toric compound $A_{p+q-1}$ singularity.} 

\begin{figure}[H]
\begin{center}
\begin{tikzpicture}
\newcommand{\edgewidth}{0.035cm} 
\newcommand{\noderad}{0.08} 

\node at (0,0)
{\scalebox{0.9}{
\begin{tikzpicture}
\foreach \n/\a/\b in {00/0/0,10/1/0,01/0/1, 11/1/1, 20/2/0, 30/3/0, 40/4/0, 50/5/0, 21/2/1, 31/3/1} {
\coordinate (V\n) at (\a,\b); 
};

\foreach \s/\t in {00/10,20/30,40/50,00/01,01/11,21/31,31/50} {
\draw [line width=\edgewidth] (V\s)--(V\t) ;}; 
\draw [line width=\edgewidth, dotted] (1.2,0)-- ++(0.6,0);  
\draw [line width=\edgewidth, dotted] (3.2,0)-- ++(0.6,0);  
\draw [line width=\edgewidth, dotted] (1.2,1)-- ++(0.6,0);  

\foreach \n in {00,10,01,11,20,30,40,50,21,31}{
\draw [fill=black] (V\n) circle [radius=\noderad] ; };

\node at (0,-0.5) {$(0,0)$}; \node at (5,-0.5) {$(q,0)$}; 
\node at (0,1.5) {$(0,1)$}; \node at (3,1.5) {$(p,1)$}; 
\end{tikzpicture}
}};

\end{tikzpicture}
\caption{The trapezoid $\Pi(p,q)$ giving rise to the toric cDV singularity $\Rpq$}
\label{fig_hypersurf_lattice}
\end{center}
\end{figure}
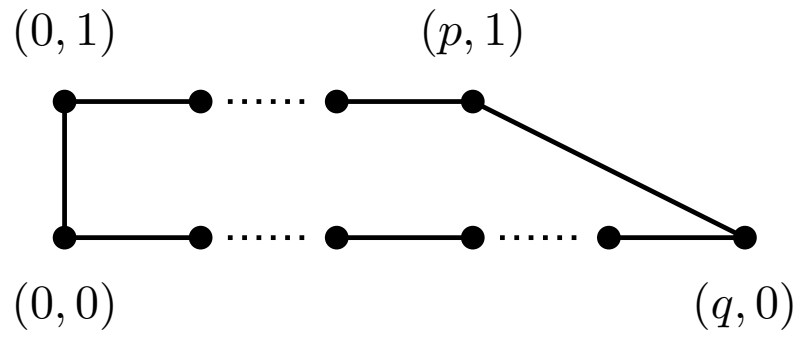

We first give the toric description of $\Rpq$ and its class group. 
Let $\Pi(p,q)$ be the trapezoid shown in Figure~\ref{fig_hypersurf_lattice}, and we fix the lower left vertex as the origin. 
We then consider the cone 
\begin{equation}\label{eq_cone_Rpq}
\sigma_{p,q}\coloneqq \mathrm{Cone}\{\Pi(p,q)\times \{1\}\}\subset \RR^3,
\end{equation}
which is the cone whose section on the hyperplane at height one is $\Pi(p,q)$, that is, 
$\displaystyle\sigma_{p,q}=\sum_{i=0}^3\RR_{\ge0}\,v_i$, 
where $v_0\coloneqq (0,1,1), \, v_1\coloneqq (p,1,1), \, v_2\coloneqq (q,0,1), \, v_3\coloneqq (0,0,1).$

Using the cone $\sigma_{p,q}$, we define the toric ring 
\[
R_{\sigma_{p,q}}\coloneqq\CC[\sigma_{p,q}^\vee\cap\ZZ^3]=\CC[x_1^{a_1}x_2^{a_2} x_3^{a_3}\mid (a_1,a_2,a_3)\in\sigma_{p,q}^\vee\cap\ZZ^3], 
\] 
where $\sigma_{p,q}^\vee$ is the dual cone of $\sigma_{p,q}$ (see e.g., \cite[Chapter~1]{CLS} for more details on toric rings and toric varieties). 
Let $D_i$ be the torus-invariant prime divisor corresponding to $v_i$ $(i=0,1,2, 3)$. 
Then, a Weil divisor on the affine toric variety $\Spec R_{\sigma_{p,q}}$ is linearly equivalent to 
a divisor with the form $a_0D_0+a_1D_1+a_2D_2+a_3D_3$ where $\bfa=(a_0,a_1,a_2,a_3)\in\ZZ^4$. 
Identifying $\bfa=(a_0, a_1,a_2,a_3)\in\ZZ^4$ with the Weil divisor $a_0D_0+a_1D_1+a_2D_2+a_3D_3$, 
we have an exact sequence 
\[
0\rightarrow \ZZ^3 \xrightarrow{\rho(-)} \ZZ^4\rightarrow\Cl(R_{\sigma_{p,q}})\rightarrow 0, 
\]
where $\rho(-)\coloneqq (\langle -, v_i\rangle)_{0\le i\le3}$ and $\langle -, -\rangle$ means the standard inner product (see e.g., \cite[Theorem~4.1.3]{CLS}). 
Thus, these divisors satisfy the relations: 
\[
pD_1+qD_2=0, \quad D_2+D_3=0, \quad D_0+D_1+D_2+D_3=0
\]
in the class group $\Cl(R_{\sigma_{p,q}})$. Thus, we can take $D_1, D_2$ as generators of $\Cl(R_{\sigma_{p,q}})$, 
and we have 
\begin{equation}
\label{eq_Cl_description}
\Cl(R_{\sigma_{p,q}})\cong\frac{\ZZ D_1\oplus \ZZ D_2}{( pD_1+qD_2 )}\cong \ZZ^2/\langle(p,q)\rangle. 
\end{equation}
Here, the element $(a, b)\in \Cl(R_{\sigma_{p,q}})$ corresponds to the divisor $a D_1+b D_2$. 
We denote the element of $\Cl(R_{\sigma_{p,q}})$ corresponding to a Weil divisor $D$ by $[D]\in\Cl(R_{\sigma_{p,q}})$. 
In particular, we have 
\[
[D_1]=-[D_0]=(1,0), \quad [D_2]=-[D_3]=(0,1), \quad p[D_1]+q[D_2]=0. 
\]

By \cite[Corollary~5.19]{BG_book}, the toric ring $R_{\sigma_{p,q}}$ can be described as the ring of invariants under the action of the group $G\coloneqq \Hom(\Cl(R_{\sigma_{p,q}}),\CC^\times)$ as follows. 
Precisely, let $A\coloneqq\CC[t_0,t_1,t_2,t_3]$. We define the action of $G$ on $A$ as $g\cdot t_i=g^{[D_i]}t_i$ for $g=(g_1,g_2)\in G$, that is, 
\[
g\cdot t_0=g_1^{-1}t_0, \quad g\cdot t_1=g_1t_1, \quad g\cdot t_2=g_2t_2, \quad g\cdot t_3=g_2^{-1}t_3. 
\]
Then, we have 
\[
R_{\sigma_{p,q}}\cong A^G=\CC[t_1^pt_2^q,\, t_0^pt_3^q, \, t_0t_1,\,  t_2t_3]. 
\]
By this description, we have $R_{\sigma_{p,q}}\cong\CC[x,y,z,v]/(xy-z^pv^q)=\Rpq$ via the morphism: 
\[
x\mapsto t_1^pt_2^q, \quad y\mapsto t_0^pt_3^q, \quad z\mapsto t_0t_1, \quad v\mapsto t_2t_3. 
\]
In the following, we denote by $T(a_0D_0+a_1D_1+a_2D_2+a_3D_3)$ the divisorial ideal of $\Rpq$ (a rank one reflexive $\Rpq$-module) 
corresponding to the Weil divisor $a_0D_0+a_1D_1+a_2D_2+a_3D_3$.

\subsection{Consistent dimer models giving rise to NCCRs of toric cDV singularities}
\label{dimer_from_Sn}

In this subsection, we consider a \emph{dimer model} described on the real two-torus $\TT\coloneqq\RR^2/\ZZ^2$, 
which is a finite bipartite graph drawn on $\TT$ inducing a polygonal cell decomposition of $\TT$. 
The most notable property of a dimer model in this paper is that it gives rise to a toric NCCR of a three-dimensional Gorenstein toric singularity under a certain assumption. 
Since a toric cDV singularity $\Rpq$ is Gorenstein in dimension three, 
toric NCCRs of $\Rpq$ can be constructed from ``consistent" dimer models \cite{Bro_dimer,IU_special}. 
In Appendix~\ref{appendix_dimer}, we review some concepts and properties of dimer models, and explain how an NCCR is obtained. 
Thus, we only give the basic terminology here.

\medskip

Let $\calD$ be a dimer model on $\TT$. 
We denote the set of nodes of a dimer model $\calD$ by $\calD_0$, which is divided into two subsets $\calD_0^+$ and $\calD_0^-$. 
We color the nodes in $\calD_0^+$ white, and those in $\calD_0^-$ black throughout this paper. 
We denote the set of edges of $\calD$ by $\calD_1$, in which each edge in $\calD_1$ 
connects a node in $\calD_0^+$ with a node in $\calD_0^-$. 
A \emph{face} of $\calD$ is a connected component of $\TT{\setminus}\calD_1$. We denote the set of faces by $\calD_2$. 
In this paper, we often impose the extra condition called the \emph{consistency condition} on a dimer model. 
There are several consistency conditions equivalent to each other (see e.g., \cite{Boc_consistent,IU_consistent} and references therein for details). 
For example, the dimer model given in Figure~\ref{ex_dimer1_basic} is consistent.

As the dual of a dimer model $\calD$, we define the quiver $Q_\calD$ embedded in $\TT$ as follows. 
We assign a vertex of $Q_\calD$ dual to each face in $\calD_2$ and an arrow dual to each edge in $\calD_1$.  
The orientation of each arrow is determined so that the white node is on the right of the arrow. 
Figure~\ref{ex_quiver1} is the quiver associated to the dimer model given in Figure~\ref{ex_dimer1_basic}. 

\newcommand{\basicdimerA}{
\foreach \n/\a/\b in {1/1.5/3, 2/3.5/3, 3/5.5/3, 4/7.5/3} {\coordinate (B\n) at (\a,\b);} 
\foreach \n/\a/\b in {1/0.5/1,2/2.5/1, 3/4.5/1, 4/6.5/1} {\coordinate (W\n) at (\a,\b);} 
\draw[line width=\edgewidth]  (0,0) rectangle (8,4);
\foreach \w/\b in {1/1,2/1,3/2,3/3,4/4} {\draw[line width=\edgewidth] (W\w)--(B\b); };
\foreach \w/\s/\t in {1/0/0,1/1/0,2/2/0,2/3/0,3/4/0,3/5/0,4/6/0,4/7/0} {\draw[line width=\edgewidth] (W\w)--(\s,\t); };
\foreach \b/\s/\t in {1/1/4,1/2/4,2/3/4,2/4/4,3/5/4,3/6/4,4/7/4,4/8/4} {\draw[line width=\edgewidth] (B\b)--(\s,\t); };
\foreach \x in {1,2,3,4} {\filldraw [fill=black, line width=\nodewidthb] (B\x) circle [radius=\noderad] ;}; 
\foreach \x in {1,2,3,4} {\filldraw [fill=white, line width=\nodewidthw] (W\x) circle [radius=\noderad] ;}; 
}

\begin{figure}[H]
\begin{center}
\scalebox{0.6}{
\begin{tikzpicture}
\newcommand{\noderad}{0.18cm} 
\newcommand{\edgewidth}{0.05cm} 
\newcommand{\nodewidthw}{0.05cm} 
\newcommand{\nodewidthb}{0.04cm} 

\node at (0,0){
\begin{tikzpicture}
\basicdimerA 
\node (V0) at (0.5,3) {\LARGE$0$}; \node (V1) at (1.5,1) {\LARGE$1$}; 
\node (V2) at (3,2) {\LARGE$2$}; \node (V3) at (4.5,3) {\LARGE$3$}; \node (V4) at (6,2) {\LARGE$4$}; \node at (7.5,1) {\LARGE$0$}; 
\end{tikzpicture}}; 
\end{tikzpicture}}
\end{center}
\caption{An example of a consistent dimer model, where the outer frame stands for a fundamental domain of $\TT$}
\label{ex_dimer1_basic}
\end{figure}
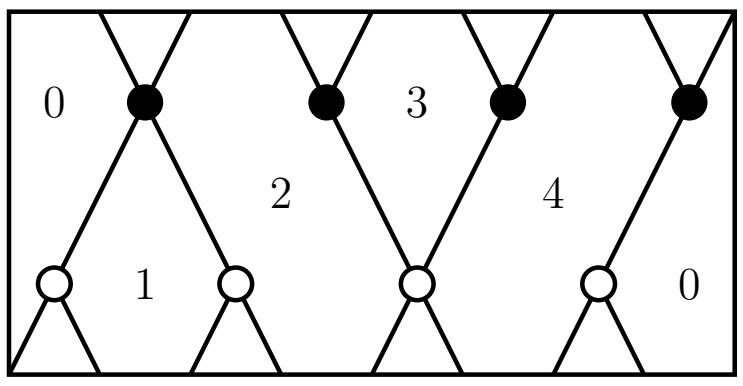

\begin{figure}[H]
\begin{center}
\scalebox{0.6}{
\begin{tikzpicture}[myarrow/.style={black, -latex}]
\newcommand{\noderad}{0.18cm} 
\newcommand{\edgewidth}{0.05cm} 
\newcommand{\nodewidthw}{0.05cm} 
\newcommand{\nodewidthb}{0.04cm} 
\newcommand{\arrowwidth}{0.06cm} 

\foreach \n/\a/\b in {1/1.5/3, 2/3.5/3, 3/5.5/3, 4/7.5/3} {\coordinate (B\n) at (\a,\b);} 
\foreach \n/\a/\b in {1/0.5/1,2/2.5/1, 3/4.5/1, 4/6.5/1} {\coordinate (W\n) at (\a,\b);} 
\draw[line width=\edgewidth]  (0,0) rectangle (8,4);
\foreach \w/\b in {1/1,2/1,3/2,3/3,4/4} {\draw[line width=\edgewidth] (W\w)--(B\b); };
\foreach \w/\s/\t in {1/0/0,1/1/0,2/2/0,2/3/0,3/4/0,3/5/0,4/6/0,4/7/0} {\draw[line width=\edgewidth] (W\w)--(\s,\t); };
\foreach \b/\s/\t in {1/1/4,1/2/4,2/3/4,2/4/4,3/5/4,3/6/4,4/7/4,4/8/4} {\draw[line width=\edgewidth] (B\b)--(\s,\t); };
\foreach \x in {1,2,3,4} {\filldraw [fill=black, line width=\nodewidthb] (B\x) circle [radius=\noderad] ;}; 
\foreach \x in {1,2,3,4} {\filldraw [fill=white, line width=\nodewidthw] (W\x) circle [radius=\noderad] ;}; 

\node[blue] (V0) at (0.5,3) {\LARGE$0$}; \node[blue] (V1) at (1.5,1) {\LARGE$1$}; 
\node[blue] (V2) at (3,2) {\LARGE$2$}; \node[blue] (V3) at (4.5,3) {\LARGE$3$}; \node[blue] (V4) at (6,2) {\LARGE$4$}; \node[blue] (V0+) at (7.5,1) {\LARGE$0$}; 

\foreach \s/\t in {V0/V1, V1/V2, V2/V3, V3/V4, V4/V0+} {
\draw[shorten >=0.0cm, shorten <=0.0cm, myarrow, blue, line width=\arrowwidth] (\s)--(\t); };
\draw[shorten >=0.0cm, shorten <=0.0cm, myarrow, blue, line width=\arrowwidth] (0,0)--(V0); 
\draw[shorten >=0.0cm, shorten <=0.0cm, myarrow, blue, line width=\arrowwidth] (V1)--(1,0); 
\draw[shorten >=0.0cm, shorten <=0.0cm, myarrow, blue, line width=\arrowwidth] (1,4)--(V0); 
\draw[shorten >=0.0cm, shorten <=0.0cm, myarrow, blue, line width=\arrowwidth] (V2)--(2,4); 
\draw[shorten >=0.0cm, shorten <=0.0cm, myarrow, blue, line width=\arrowwidth] (2,0)--(V1); 
\draw[shorten >=0.0cm, shorten <=0.0cm, myarrow, blue, line width=\arrowwidth] (V2)--(3,0); 
\draw[shorten >=0.0cm, shorten <=0.0cm, myarrow, blue, line width=\arrowwidth] (3,4)--(V2); 
\draw[shorten >=0.0cm, shorten <=0.0cm, myarrow, blue, line width=\arrowwidth] (4,0)--(V2); 
\draw[shorten >=0.0cm, shorten <=0.0cm, myarrow, blue, line width=\arrowwidth] (V3)--(4,4); 
\draw[shorten >=0.0cm, shorten <=0.0cm, myarrow, blue, line width=\arrowwidth] (5,4)--(V3); 
\draw[shorten >=0.0cm, shorten <=0.0cm, myarrow, blue, line width=\arrowwidth] (V4)--(5,0); 
\draw[shorten >=0.0cm, shorten <=0.0cm, myarrow, blue, line width=\arrowwidth] (V4)--(6,4); 
\draw[shorten >=0.0cm, shorten <=0.0cm, myarrow, blue, line width=\arrowwidth] (6,0)--(V4); 
\draw[shorten >=0.0cm, shorten <=0.0cm, myarrow, blue, line width=\arrowwidth] (7,4)--(V4); 
\draw[shorten >=0.0cm, shorten <=0.0cm, myarrow, blue, line width=\arrowwidth] (V0+)--(7,0); 
\draw[shorten >=0.0cm, shorten <=0.0cm, myarrow, blue, line width=\arrowwidth] (V0+)--(8,4); 
\end{tikzpicture}}
\end{center}
\caption{The quiver associated to the dimer model given in Figure~\ref{ex_dimer1_basic}}
\label{ex_quiver1}
\end{figure}
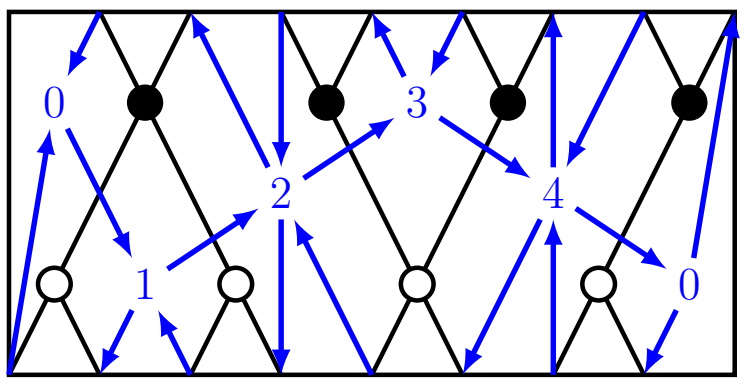

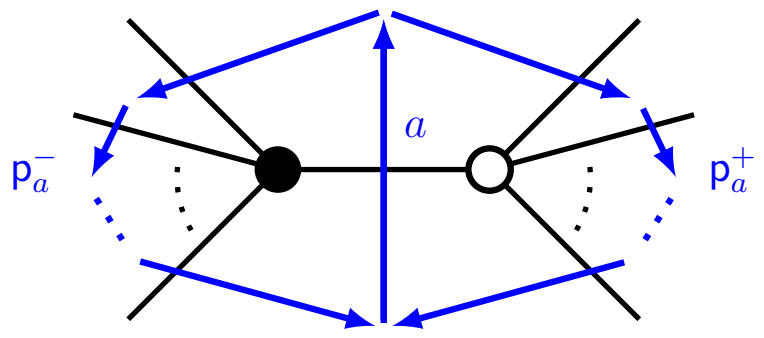
\begin{figure}[H]
\begin{center}
\scalebox{0.7}{
\begin{tikzpicture}[myarrow/.style={black, -latex}]
\newcommand{\noderad}{0.2cm} 
\newcommand{\edgewidth}{0.05cm} 
\newcommand{\arrowwidth}{0.06cm} 
\newcommand{\nodewidthw}{0.06cm} 
\newcommand{\nodewidthb}{0.04cm} 
\coordinate (B1) at (-1,0); \coordinate (W1) at (1,0); 
\foreach \r/\n in {45/a,15/b,-45/c} {\path (W1) ++(\r:2) coordinate (W1\n); }
\foreach \r/\n in {135/a,165/b,225/c} {\path (B1) ++(\r:2) coordinate (B1\n); }
\foreach \n in {a,b,c} {\draw[line width=\edgewidth] (W1)--(W1\n); \draw[line width=\edgewidth] (B1)--(B1\n); }
\draw[line width=\edgewidth] (B1)--(W1); 
\draw[line width=\edgewidth, loosely dotted] ([shift={(1,0)}]-35:1) arc(-30:10:1); 
\draw[line width=\edgewidth, loosely dotted] ([shift={(-1,0)}]215:1) arc(210:170:1); 
\filldraw [fill=black, line width=\nodewidthb] (B1) circle [radius=\noderad] ;
\filldraw [fill=white, line width=\nodewidthw] (W1) circle [radius=\noderad] ;
\foreach \n/\r/\m in {1/-90/1.5,2/90/1.5,3/15/2.5,4/-3/2.8,5/-20/2.5} {\coordinate (RH\n) at (\r:\m); }
\foreach \n/\r/\m in {1/-90/1.5,2/90/1.5,3/165/2.5,4/183/2.8,5/200/2.5} {\coordinate (LH\n) at (\r:\m); }
\foreach \s/\t in {1/2,2/3,3/4,5/1} {\draw[->, line width=\arrowwidth, shorten >=0.08cm, shorten <=0.08cm, myarrow, blue] (RH\s)--(RH\t); 
\draw[->, line width=\arrowwidth, shorten >=0.08cm, shorten <=0.05cm, myarrow, blue] (LH\s)--(LH\t); }
\draw[line width=\arrowwidth, shorten >=0.15cm, shorten <=0.15cm, blue, loosely dotted] (RH4)--(RH5); 
\draw[line width=\arrowwidth, shorten >=0.15cm, shorten <=0.15cm, blue, loosely dotted] (LH4)--(LH5); 
\node[blue] at (0.3,0.4) {\Large$a$}; \node[blue] at (3.3,0) {\Large$\pth_a^+$}; \node[blue] at (-3.3,0) {\Large$\pth_a^-$}; 
\end{tikzpicture}}
\end{center}
\caption{
An arrow $a\in Q_1$ and the paths $\pth_a^\pm$ from $\hd(a)$ to $\tl(a)$}
\label{fig_relation_quiver}
\end{figure}

Let $Q_\calD=(Q_0, Q_1)$ be the quiver associated to a dimer model $\calD$, where $Q_0$ is the set of vertices and $Q_1$ is the set of arrows. 
Let $\hd(a), \tl(a)\in Q_0$ be the head and tail of an arrow $a\in Q_1$. 
A \emph{path} of $Q_\calD$ is a finite sequence of arrows $\pth=a_1\cdots a_r$ with $\hd(a_i)=\tl(a_{i+1})$ for $i=1, \dots, r-1$. 
For a path $\pth=a_1\cdots a_r$, we define $\tl(\pth)=\tl(a_1), \hd(\pth)=\hd(a_r)$. 
We consider each vertex $v\in Q_0$ as a path of length zero, which is called the \emph{trivial path} at $v$.  
We impose relations in $Q_\calD$ defined as follows. 
For each arrow $a\in Q_1$, there exist two paths $\pth_a^+$ and $\pth_a^-$ with $\hd(\pth_a^\pm)=\tl(a)$, $\tl(\pth_a^\pm)=\hd(a)$ such that 
$\pth_a^+$ (resp. $\pth_a^-$) goes around the white (resp. black) node incident to the edge dual to $a$ clockwise (resp. counterclockwise), see Figure~\ref{fig_relation_quiver}. 
We denote the set of relations by $J_{\calD}\coloneqq \{\pth_a^+-\pth_a^- \mid a\in Q_1\}$ and 
the pair $(Q_\calD,J_{\calD})$ is said to be the \emph{quiver with relations} associated to $\calD$. 
Then, the \emph{path algebra with relations} associated to $(Q_\calD,J_{\calD})$ is defined as $\calP(Q_\calD,J_{\calD})\coloneqq\CC Q_\calD/\langle J_{\calD}\rangle$, 
where $\langle J_{\calD}\rangle$ is the two-sided ideal of $\CC Q_\calD$ generated by the relations in $J_{\calD}$. 
Remark that for a dimer model $\calD$, we can define a \emph{potential} (or \emph{superpotential}) $W_{Q_\calD}$ which is a $\CC$-linear combination of some cycles in $Q_\calD$. 
The relations in $J_{\calD}$ are derived as the partial derivatives of $W_{Q_\calD}$ (see e.g., \cite[Section~2.1]{Bro_dimer}, \cite[Subsection~2.1]{Nak_2rep} for more details). 
Thus, the algebra $\calP(Q_\calD,J_{\calD})$ is also called the \emph{Jacobian algebra} of a dimer model $\calD$. 
As we see in Appendix~\ref{appendix_dimer}, for a consistent dimer model $\calD$, 
the Jacobian algebra $\calP(Q_\calD, J_\calD)$ gives rise to an NCCR of a three-dimensional Gorenstein toric ring (see Theorem~\ref{thm_dimer_NCCR}).

\begin{figure}[H]
\begin{center}
\scalebox{0.7}{
\begin{tikzpicture}
\newcommand{\edgewidth}{0.035cm} 
\newcommand{\boundaryrad}{1cm} 
\node at (0,0) {
\begin{tikzpicture}
\foreach \n/\a/\d in {1/0/cos(60), 2/90/cos(30), 3/180/cos(60), 4/270/cos(30)} 
{\coordinate (S1\n) at (\a:{\d}); \path (S1\n) ++(0,{2*cos(30)}) coordinate (S2\n); \path (S2\n) ++(0,{2*cos(30)}) coordinate (S3\n);} 
\foreach \m in {1,2,3} {\draw[line width=\edgewidth] (S\m1)--(S\m2)--(S\m3)--(S\m4)--(S\m1);}

\node at (-1.2,{2*cos(30)}) {\Large$S$\,:}; 
\draw[line width=\edgewidth, dotted] (0,-1.1)--(0,-1.5); \draw[line width=\edgewidth, dotted] (0,{4*cos(30)+1.1})--(0,{4*cos(30)+1.5}); 
\end{tikzpicture}}; 

\node at (6,0) {
\begin{tikzpicture}
\foreach \n/\a in {1/0, 2/60, 3/120, 4/180, 5/240, 6/300} 
{\coordinate (H1\n) at (\a:\boundaryrad); \path (H1\n) ++(0,{2*cos(30)}) coordinate (H2\n); \path (H2\n) ++(0,{2*cos(30)}) coordinate (H3\n); } 
\foreach \m in {1,2,3} {\draw[line width=\edgewidth] (H\m1)--(H\m2)--(H\m3)--(H\m4)--(H\m5)--(H\m6)--(H\m1);}

\node at (-1.7,{2*cos(30)}) {\Large$H$\,:}; 
\draw[line width=\edgewidth, dotted] (0,-1.1)--(0,-1.5); \draw[line width=\edgewidth, dotted] (0,{4*cos(30)+1.1})--(0,{4*cos(30)+1.5}); 
\end{tikzpicture}}; 
\end{tikzpicture}}
\end{center}
\caption{An infinite number of rhombi and hexagons arranged in a line}
\label{fig_basictile_SH}
\end{figure}
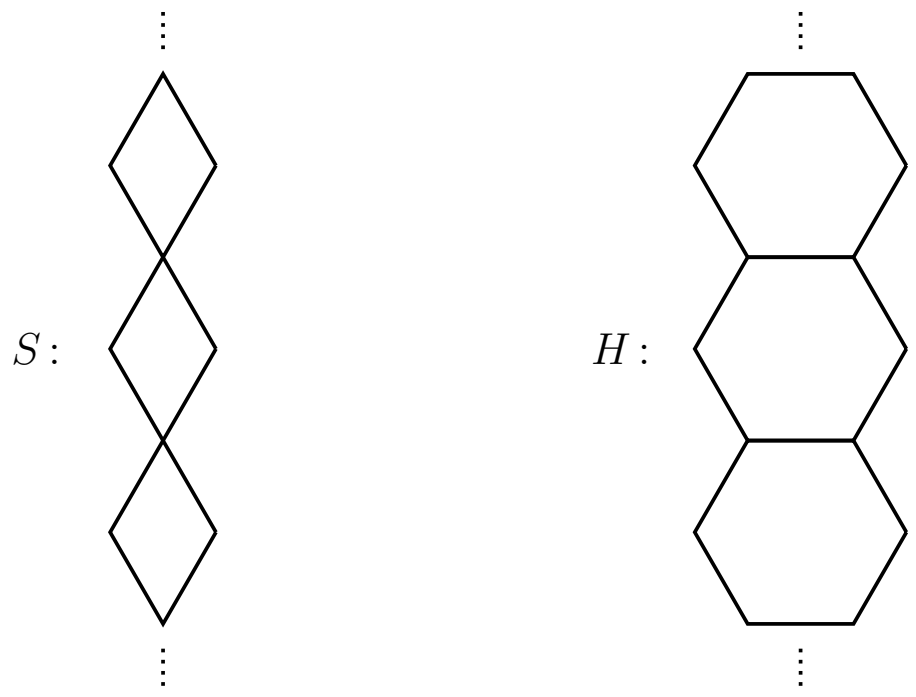

By \cite[Subsection~1.2]{Nag}, a consistent dimer model giving rise to a toric NCCR of $\Rpq$ 
takes the form of a tiling of the real two-torus $\TT$ by rhombi and hexagons. 
We here review the precise construction of this dimer model. 
First, we place an infinite number of rhombi (resp. hexagons) in a line (see Figure~\ref{fig_basictile_SH}). 
We assume that all sides of rhombi and hexagons have the same length, and denote the union of such rhombi (resp. hexagons) by $S$ (resp. $H$).

\begin{figure}[H]
\begin{center}
\scalebox{0.7}{
\begin{tikzpicture}
\newcommand{\edgewidth}{0.035cm} 
\newcommand{\boundaryrad}{1cm} 
\newcommand{\noderad}{0.1cm} 
\newcommand{\nodewidthw}{0.035cm} 
\newcommand{\nodewidthb}{0.025cm} 
\node at (0,0) {
\begin{tikzpicture}
\foreach \n/\a/\d in {1/0/cos(60), 2/90/cos(30), 3/180/cos(60), 4/270/cos(30)} 
{\coordinate (S1\n) at (\a:{\d}); \path (S1\n) ++(0,{2*cos(30)}) coordinate (S2\n); \path (S2\n) ++(0,{2*cos(30)}) coordinate (S3\n);} 
\foreach \m in {1,2,3} {\draw[line width=\edgewidth] (S\m1)--(S\m2)--(S\m3)--(S\m4)--(S\m1);}
\foreach \m/\n in {1/2,1/4, 2/2, 2/4, 3/2,3/4} {\filldraw [fill=white, line width=\nodewidthw] (S\m\n) circle [radius=\noderad] ;}; 
\foreach \m/\n in {1/1,1/3, 2/1, 2/3, 3/1,3/3} {\filldraw [fill=black, line width=\nodewidthb] (S\m\n) circle [radius=\noderad] ;}; 

\node at (-1.2,{2*cos(30)}) {\Large$S^+$\,:}; 
\draw[line width=\edgewidth, dotted] (0,-1.1)--(0,-1.5); \draw[line width=\edgewidth, dotted] (0,{4*cos(30)+1.1})--(0,{4*cos(30)+1.5}); 
\end{tikzpicture}}; 

\node at (5,0) {
\begin{tikzpicture}
\foreach \n/\a/\d in {1/0/cos(60), 2/90/cos(30), 3/180/cos(60), 4/270/cos(30)} 
{\coordinate (S1\n) at (\a:{\d}); \path (S1\n) ++(0,{2*cos(30)}) coordinate (S2\n); \path (S2\n) ++(0,{2*cos(30)}) coordinate (S3\n);} 
\foreach \m in {1,2,3} {\draw[line width=\edgewidth] (S\m1)--(S\m2)--(S\m3)--(S\m4)--(S\m1);}
\foreach \m/\n in {1/2,1/4, 2/2, 2/4, 3/2,3/4} {\filldraw [fill=black, line width=\nodewidthb] (S\m\n) circle [radius=\noderad] ;}; 
\foreach \m/\n in {1/1,1/3, 2/1, 2/3, 3/1,3/3} {\filldraw [fill=white, line width=\nodewidthw] (S\m\n) circle [radius=\noderad] ;}; 

\node at (-1.2,{2*cos(30)}) {\Large$S^-$\,:}; 
\draw[line width=\edgewidth, dotted] (0,-1.1)--(0,-1.5); \draw[line width=\edgewidth, dotted] (0,{4*cos(30)+1.1})--(0,{4*cos(30)+1.5}); 
\end{tikzpicture}}; 

\node at (10,0) {
\begin{tikzpicture}
\foreach \n/\a in {1/0, 2/60, 3/120, 4/180, 5/240, 6/300} 
{\coordinate (H1\n) at (\a:\boundaryrad); \path (H1\n) ++(0,{2*cos(30)}) coordinate (H2\n); \path (H2\n) ++(0,{2*cos(30)}) coordinate (H3\n); } 
\foreach \m in {1,2,3} {\draw[line width=\edgewidth] (H\m1)--(H\m2)--(H\m3)--(H\m4)--(H\m5)--(H\m6)--(H\m1);}
\foreach \m/\n in {1/1,1/3, 1/5, 2/1, 2/3, 2/5, 3/1, 3/3, 3/5} {\filldraw [fill=white, line width=\nodewidthw] (H\m\n) circle [radius=\noderad] ;}; 
\foreach \m/\n in {1/2,1/4, 1/6, 2/2, 2/4, 2/6, 3/2, 3/4, 3/6} {\filldraw [fill=black, line width=\nodewidthb] (H\m\n) circle [radius=\noderad] ;}; 

\node at (-1.7,{2*cos(30)}) {\Large$H^+$\,:}; 
\draw[line width=\edgewidth, dotted] (0,-1.1)--(0,-1.5); \draw[line width=\edgewidth, dotted] (0,{4*cos(30)+1.1})--(0,{4*cos(30)+1.5}); 
\end{tikzpicture}}; 

\node at (15,0) {
\begin{tikzpicture}
\foreach \n/\a in {1/0, 2/60, 3/120, 4/180, 5/240, 6/300} 
{\coordinate (H1\n) at (\a:\boundaryrad); \path (H1\n) ++(0,{2*cos(30)}) coordinate (H2\n); \path (H2\n) ++(0,{2*cos(30)}) coordinate (H3\n); } 
\foreach \m in {1,2,3} {\draw[line width=\edgewidth] (H\m1)--(H\m2)--(H\m3)--(H\m4)--(H\m5)--(H\m6)--(H\m1);}
\foreach \m/\n in {1/1,1/3, 1/5, 2/1, 2/3, 2/5, 3/1, 3/3, 3/5} {\filldraw [fill=black, line width=\nodewidthb] (H\m\n) circle [radius=\noderad] ;}; 
\foreach \m/\n in {1/2,1/4, 1/6, 2/2, 2/4, 2/6, 3/2, 3/4, 3/6} {\filldraw [fill=white, line width=\nodewidthw] (H\m\n) circle [radius=\noderad] ;}; 

\node at (-1.7,{2*cos(30)}) {\Large$H^-$\,:}; 
\draw[line width=\edgewidth, dotted] (0,-1.1)--(0,-1.5); \draw[line width=\edgewidth, dotted] (0,{4*cos(30)+1.1})--(0,{4*cos(30)+1.5}); 
\end{tikzpicture}}; 
\end{tikzpicture}}
\end{center}
\caption{The coloring of $S^\pm$ and $H^\pm$}
\label{fig_coloring}
\end{figure}
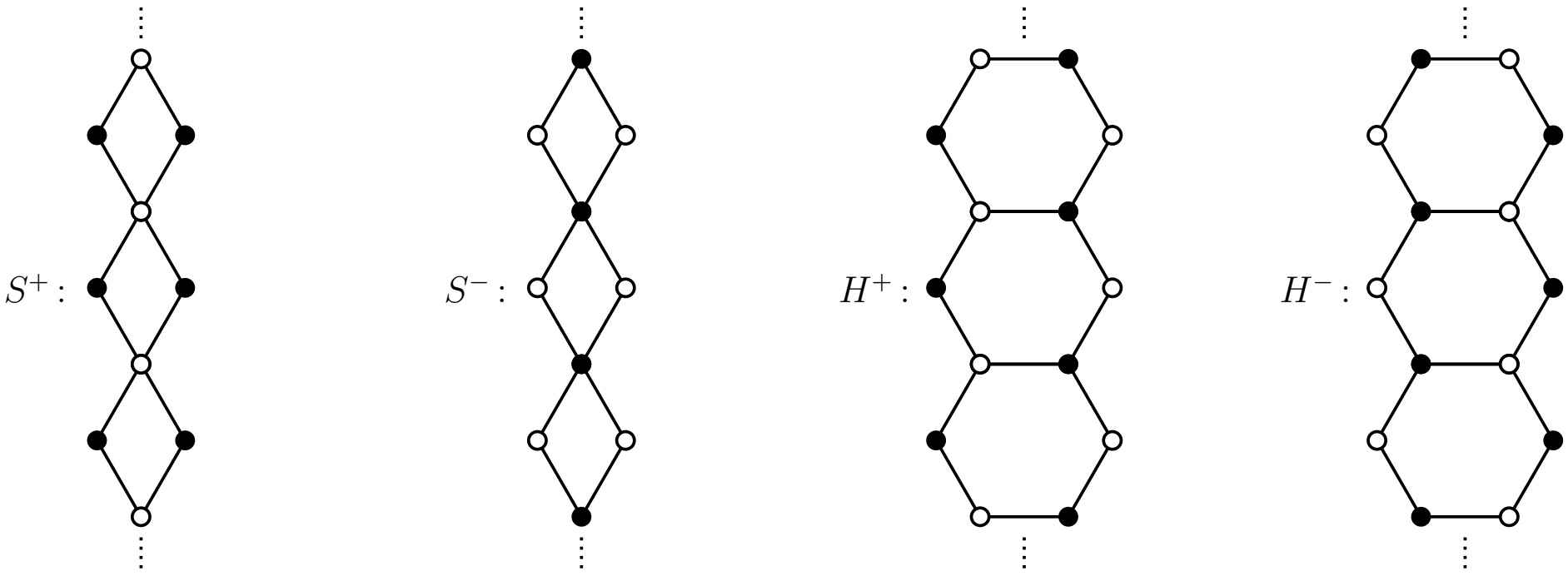

Then, we color the vertices of $S$ and $H$ with either black or white so that adjacent vertices are colored by different colors. 
There are several ways of coloring as in Figure~\ref{fig_coloring}, which are respectively denoted by $S^\pm$, $H^\pm$. 
Let $n\coloneqq p+q$. 
We consider the tuple $(f_1, \dots, f_n)$ defined as 
\begin{equation}
\label{eq_initial_sequence2}
f_k\coloneqq\begin{cases}
-1& (k=1, 2, \dots, q) \\
+1& (k=q+1, q+2, \dots, n). 
\end{cases}
\end{equation}

Then, for $\perm\in\fkS_n$ and the tuple $(f_1, \dots, f_n)$, we define the map $t_\perm : [n]=\{1,2,\dots,n\}\rightarrow \{S^\pm, H^\pm\}$ as 
\begin{equation}\label{eq_polygon_label}
t_\perm(k)= 
\begin{cases}
S^+ & (\text{if $f_{\perm(k)}=+1$ and $f_{\perm(k+1)}=-1$})\\
S^- & (\text{if $f_{\perm(k)}=-1$ and $f_{\perm(k+1)}=+1$})\\
H^+ & (\text{if $f_{\perm(k)}=+1$ and $f_{\perm(k+1)}=+1$})\\
H^- & (\text{if $f_{\perm(k)}=-1$ and $f_{\perm(k+1)}=-1$})
\end{cases}
\end{equation}
for any $k=1,\dots, n$, and we let $f_{\perm(n+1)}=f_{\perm(1)}$. 
We extend the map $t_\perm$ to $\widetilde{t}_\perm:\ZZ\rightarrow  \{S^\pm, H^\pm\}$ by setting 
$\widetilde{t}_\perm(l)=t_\perm(k)$ for any $l\in \ZZ$ with $l \equiv k \pmod n$. 
We label all rhombi in $S^\pm$ with $l \pmod n$ if $\widetilde{t}_\perm(l)=S^+$ or $S^-$, 
and label all hexagons in $H^\pm$ with $l \pmod n$ if $\widetilde{t}_\perm(l)=H^+$ or $H^-$. 

Then, we arrange $S^\pm$ and $H^\pm$ labeled with $l \pmod n$ along the cyclic order determined by $l \pmod n$ so that they tile the plane $\RR^2$. 
By Figure~\ref{fig_coloring} and Table~\ref{tab_poss_tiling}, we can verify that the plane $\RR^2$ can be tiled in such a way that vertices of the same color coincide, and hence we have a bipartite graph on $\RR^2$. 
Note that we let $f_{\perm(0)}=f_{\perm(n)}$ and $f_{\perm(n+1)}=f_{\perm(1)}$.

\begin{table}[H]
\begin{center}
{\renewcommand\arraystretch{1.3}\tabcolsep= 8pt
\begin{tabular}{c|c||c|c}
\hline
{\footnotesize $\big(f_{\perm(k-1)},\, f_{\perm(k)},\, f_{\perm(k+1)}\big)$}&{\footnotesize $\big(\widetilde{t}_\perm(k-1),\, \widetilde{t}_\perm(k)\big)$} &
{\footnotesize $\big(f_{\perm(k-1)},\, f_{\perm(k)},\, f_{\perm(k+1)}\big)$}&{\footnotesize $\big(\widetilde{t}_\perm(k-1),\, \widetilde{t}_\perm(k)\big)$} \\ \hline
$(+1,+1,+1)$ & $(H^+,H^+)$ & $(-1,+1,+1)$ & $(S^-,H^+)$\\
$(-1,-1,-1)$ & $(H^-,H^-)$ & $(-1,-1,+1)$ & $(H^-,S^-)$ \\
$(+1,+1,-1)$ & $(H^+,S^+)$ & $(-1,+1,-1)$ & $(S^-,S^+)$\\
$(+1,-1,+1)$ & $(S^+,S^-)$ & $(+1,-1,-1)$ & $(S^+,H^-)$ \\ \hline
\end{tabular}}
\vspace{0.2cm}
\end{center}
\caption{The combination of colored tiles $S^\pm$, $H^\pm$}
\label{tab_poss_tiling}
\end{table}

By taking a minimum-area parallelogram such that each vertex lies at the center of a rhombus or hexagon labeled by $0$, 
we can cut out a fundamental domain of $\TT$ from the tiling of $\RR^2$. 
This induces a cell decomposition of $\TT$ by rhombi and hexagons, which can be considered as a dimer model on $\TT$. 
The resulting dimer model, which we will denote by $\calD_\perm$, is consistent. 
By \cite{Nag}, the toric ring $R_{\calD_\perm}$ associated to $\calD_\perm$, see \eqref{eq_toric_dimer}, is isomorphic to $\Rpq$, 
in which the perfect matching (PM) polygon $\Pi_{\calD_\perm}$ of $\calD_\perm$, see \eqref{def_PMpolygon}, is equivalent to $\Pi(p,q)$ 
up to $\GL(2,\ZZ)$-actions and translations. 
For simplicity, we always choose a fundamental domain of $\TT$ (and a $\ZZ$-basis of the homology group $\rmH_1(\TT)$) 
and a reference perfect matching so that $\calD_\perm$ satisfies $\Pi_{\calD_\perm}=\Pi(p,q)$. 
In particular, we take the perfect matching corresponding to the divisor $D_3$ as the reference one. 
Also, let $(Q_{\calD_\perm}, J_{\calD_\perm})=(Q_\perm, J_\perm)$ be the quiver with relations associated to $\calD_\perm$. 
We reuse the labels of faces of $\calD_\perm$ as the labels of vertices of the quiver $Q_\perm$. Thus, $(Q_\perm)_0=\{0,1,\dots,n-1\}$. 

\begin{example}
\label{ex_tiling_SH}
Let $p=2$, $q=3$. We consider the tuple $(f_1, f_2, f_3, f_4, f_5)=(-1,-1,-1,+1,+1)$ and $\perm=(25)(34)\in\fkS_5$. 
Then we have $(f_{\perm(1)}, f_{\perm(2)}, f_{\perm(3)}, f_{\perm(4)}, f_{\perm(5)})=(-1,+1,+1,-1,-1)$ and 
\[
\big(t_{\perm}(1), t_{\perm}(2), t_{\perm}(3), t_{\perm}(4), t_{\perm}(5)\big)=(S^-,H^+,S^+,H^-,H^-), 
\]
which induces the sequence $(\widetilde{t}_{\perm}(l))_{l\in\ZZ}$. 
This sequence gives the tiling of $\RR^2$ by rhombi and hexagons whose vertices are colored by either black or white. 
Then, we take a fundamental domain of $\TT$, and obtain the consistent dimer model $\calD^{\perm}$ whose PM polygon is $\Pi(2,3)$ as shown in Figure~\ref{fig_dimer_initial}. 
This dimer model coincides with the one given in Figure~\ref{ex_dimer1_basic} up to homotopy equivalence. 

\begin{figure}[H]
\begin{center}
\scalebox{0.7}{
\begin{tikzpicture}
\newcommand{\edgewidth}{0.035cm} 
\newcommand{\boundaryrad}{1cm} 
\newcommand{\noderad}{0.1cm} 
\newcommand{\nodewidthw}{0.035cm} 
\newcommand{\nodewidthb}{0.025cm} 
\node at (0,0) {\begin{tikzpicture}
\draw[gray, line width=\edgewidth, dashed] (0,{-cos(30)})--(0,{cos(30)})--(5.5,0)--(5.5,{-2*cos(30)})--(0,{-cos(30)}); 

\node at (0,0) {
\begin{tikzpicture}
\foreach \n/\a in {1/0, 2/60, 3/120, 4/180, 5/240, 6/300} 
{\coordinate (H1\n) at (\a:\boundaryrad); \path (H1\n) ++(0,{2*cos(30)}) coordinate (H2\n); \path (H2\n) ++(0,{2*cos(30)}) coordinate (H3\n); \path (H3\n) ++(0,{2*cos(30)}) coordinate (H4\n); } 
\foreach \m in {1,2,3,4} {\draw[line width=\edgewidth] (H\m1)--(H\m2)--(H\m3)--(H\m4)--(H\m5)--(H\m6)--(H\m1);}
\foreach \m/\n in {1/1,1/3, 1/5, 2/1, 2/3, 2/5, 3/1, 3/3, 3/5, 4/1, 4/3, 4/5} {\filldraw [fill=black, line width=\nodewidthb] (H\m\n) circle [radius=\noderad] ;}; 
\foreach \m/\n in {1/2,1/4, 1/6, 2/2, 2/4, 2/6, 3/2, 3/4, 3/6, 4/2, 4/4, 4/6} {\filldraw [fill=white, line width=\nodewidthw] (H\m\n) circle [radius=\noderad] ;}; 
\foreach \x/\y in {0/0, 0/{2*cos(30)}, 0/{4*cos(30)}, 0/{6*cos(30)}} {\node[blue] at (\x,{\y}) {\large$0$};} 
\end{tikzpicture}}; 

\node at (1,0) {
\begin{tikzpicture}
\foreach \n/\a/\d in {1/0/cos(60), 2/90/cos(30), 3/180/cos(60), 4/270/cos(30)} 
{\coordinate (S1\n) at (\a:{\d}); \path (S1\n) ++(0,{2*cos(30)}) coordinate (S2\n); \path (S2\n) ++(0,{2*cos(30)}) coordinate (S3\n);} 
\foreach \m in {1,2,3} {\draw[line width=\edgewidth] (S\m1)--(S\m2)--(S\m3)--(S\m4)--(S\m1);}
\foreach \m/\n in {1/2,1/4, 2/2, 2/4, 3/2,3/4} {\filldraw [fill=black, line width=\nodewidthb] (S\m\n) circle [radius=\noderad] ;}; 
\foreach \m/\n in {1/1,1/3, 2/1, 2/3, 3/1,3/3} {\filldraw [fill=white, line width=\nodewidthw] (S\m\n) circle [radius=\noderad] ;}; 
\foreach \x/\y in {0/0, 0/{2*cos(30)}, 0/{4*cos(30)}} {\node[blue] at (\x,{\y}) {\large$1$};} 
\end{tikzpicture}}; 

\node at (2,0) {
\begin{tikzpicture}
\foreach \n/\a in {1/0, 2/60, 3/120, 4/180, 5/240, 6/300} 
{\coordinate (H1\n) at (\a:\boundaryrad); \path (H1\n) ++(0,{2*cos(30)}) coordinate (H2\n); \path (H2\n) ++(0,{2*cos(30)}) coordinate (H3\n); \path (H3\n) ++(0,{2*cos(30)}) coordinate (H4\n); } 
\foreach \m in {1,2,3,4} {\draw[line width=\edgewidth] (H\m1)--(H\m2)--(H\m3)--(H\m4)--(H\m5)--(H\m6)--(H\m1);}
\foreach \m/\n in {1/2,1/4, 1/6, 2/2, 2/4, 2/6, 3/2, 3/4, 3/6, 4/2, 4/4, 4/6} {\filldraw [fill=black, line width=\nodewidthb] (H\m\n) circle [radius=\noderad] ;}; 
\foreach \m/\n in {1/1,1/3, 1/5, 2/1, 2/3, 2/5, 3/1, 3/3, 3/5, 4/1, 4/3, 4/5} {\filldraw [fill=white, line width=\nodewidthw] (H\m\n) circle [radius=\noderad] ;}; 
\foreach \x/\y in {0/0, 0/{2*cos(30)}, 0/{4*cos(30)}, 0/{6*cos(30)}} {\node[blue] at (\x,{\y}) {\large$2$};} 
\end{tikzpicture}}; 

\node at (3,0) {
\begin{tikzpicture}
\foreach \n/\a/\d in {1/0/cos(60), 2/90/cos(30), 3/180/cos(60), 4/270/cos(30)} 
{\coordinate (S1\n) at (\a:{\d}); \path (S1\n) ++(0,{2*cos(30)}) coordinate (S2\n); \path (S2\n) ++(0,{2*cos(30)}) coordinate (S3\n);} 
\foreach \m in {1,2,3} {\draw[line width=\edgewidth] (S\m1)--(S\m2)--(S\m3)--(S\m4)--(S\m1);}
\foreach \m/\n in {1/1,1/3, 2/1, 2/3, 3/1,3/3} {\filldraw [fill=black, line width=\nodewidthb] (S\m\n) circle [radius=\noderad] ;}; 
\foreach \m/\n in {1/2,1/4, 2/2, 2/4, 3/2,3/4} {\filldraw [fill=white, line width=\nodewidthw] (S\m\n) circle [radius=\noderad] ;}; 
\foreach \x/\y in {0/0, 0/{2*cos(30)}, 0/{4*cos(30)}} {\node[blue] at (\x,{\y}) {\large$3$};} 
\end{tikzpicture}}; 

\node at (4,0) {
\begin{tikzpicture}
\foreach \n/\a in {1/0, 2/60, 3/120, 4/180, 5/240, 6/300} 
{\coordinate (H1\n) at (\a:\boundaryrad); \path (H1\n) ++(0,{2*cos(30)}) coordinate (H2\n); \path (H2\n) ++(0,{2*cos(30)}) coordinate (H3\n); \path (H3\n) ++(0,{2*cos(30)}) coordinate (H4\n); } 
\foreach \m in {1,2,3,4} {\draw[line width=\edgewidth] (H\m1)--(H\m2)--(H\m3)--(H\m4)--(H\m5)--(H\m6)--(H\m1);}
\foreach \m/\n in {1/1,1/3, 1/5, 2/1, 2/3, 2/5, 3/1, 3/3, 3/5, 4/1, 4/3, 4/5} {\filldraw [fill=black, line width=\nodewidthb] (H\m\n) circle [radius=\noderad] ;}; 
\foreach \m/\n in {1/2,1/4, 1/6, 2/2, 2/4, 2/6, 3/2, 3/4, 3/6, 4/2, 4/4, 4/6} {\filldraw [fill=white, line width=\nodewidthw] (H\m\n) circle [radius=\noderad] ;}; 
\foreach \x/\y in {0/0, 0/{2*cos(30)}, 0/{4*cos(30)}, 0/{6*cos(30)}} {\node[blue] at (\x,{\y}) {\large$4$};} 
\end{tikzpicture}}; 

\node at (5.5,0) {
\begin{tikzpicture}
\foreach \n/\a in {1/0, 2/60, 3/120, 4/180, 5/240, 6/300} 
{\coordinate (H1\n) at (\a:\boundaryrad); \path (H1\n) ++(0,{2*cos(30)}) coordinate (H2\n); \path (H2\n) ++(0,{2*cos(30)}) coordinate (H3\n); } 
\foreach \m in {1,2,3} {\draw[line width=\edgewidth] (H\m1)--(H\m2)--(H\m3)--(H\m4)--(H\m5)--(H\m6)--(H\m1);}

\path (H11) ++(0,-{2*cos(30)}) coordinate (H01); \path (H31) ++(0, {2*cos(30)}) coordinate (H41); 
\draw[line width=\edgewidth] (H16)--(H01); \draw[line width=\edgewidth] (H32)--(H41);
\foreach \m/\n in {1/1,1/3, 1/5, 2/1, 2/3, 2/5, 3/1, 3/3, 3/5} {\filldraw [fill=black, line width=\nodewidthb] (H\m\n) circle [radius=\noderad] ;}; 
\filldraw [fill=black, line width=\nodewidthb] (H01) circle [radius=\noderad] ; \filldraw [fill=black, line width=\nodewidthb] (H41) circle [radius=\noderad] ;
\foreach \m/\n in {1/2,1/4, 1/6, 2/2, 2/4, 2/6, 3/2, 3/4, 3/6} {\filldraw [fill=white, line width=\nodewidthw] (H\m\n) circle [radius=\noderad] ;}; 
\foreach \x/\y in {0/0, 0/{2*cos(30)}, 0/{4*cos(30)}} {\node[blue] at (\x,{\y}) {\large$0$};} 
\end{tikzpicture}}; 

\end{tikzpicture}}; 
\end{tikzpicture}}
\end{center}
\caption{The consistent dimer model $\calD_{(25)(34)}$ constructed from $(f_1, f_5, f_4, f_3, f_2)=(-1,+1,+1,-1,-1)$}
\label{fig_dimer_initial}
\end{figure}
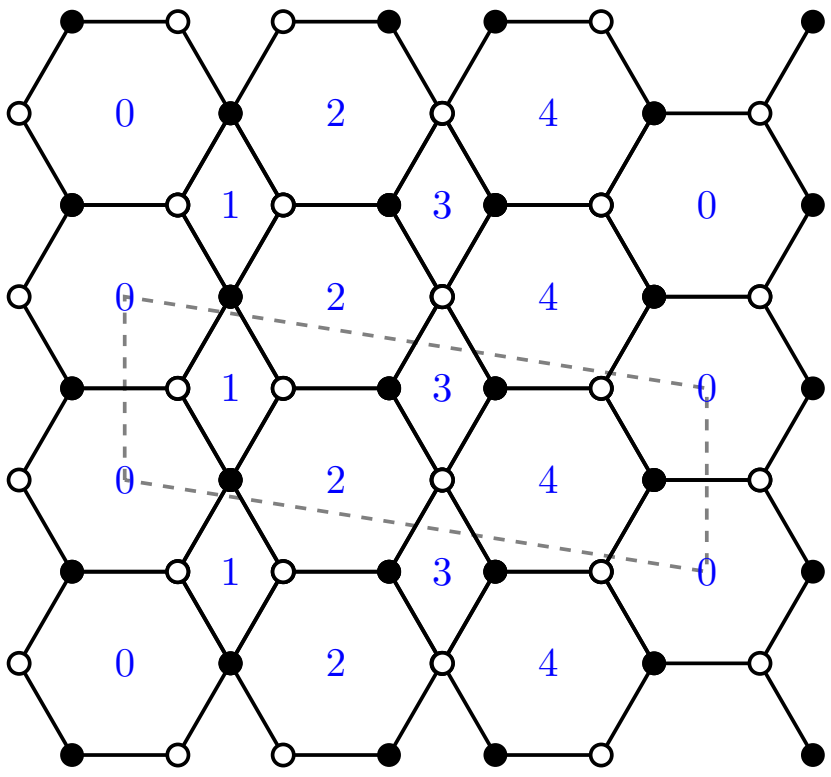
\end{example}

By Theorem~\ref{module_NCCR}, the Jacobian algebra $\calP(Q_{\perm},J_{\perm})$ of $\calD_\perm$ is a toric NCCR of $\Rpq$ for each $\perm\in\fkS_n$. 
In particular, we have a reflexive $\Rpq$-module $M_\perm$ such that $\calP(Q_{\perm},J_{\perm})\cong \End_{\Rpq}(M_\perm)$, 
and it can be written as $M_\perm=\bigoplus_{j=0}^{n-1}T_{0j}$, where $T_{0j}$ is a divisorial ideal of $\Rpq$ defined by the degree functions \eqref{degree_pm} of corner perfect matchings (see Definition~\ref{def_corner_pm}) 
of $\calD_\perm$ and a path from $0\in (Q_\perm)_0$ to $j\in (Q_\perm)_0$ in $Q_\perm$. 
To specify the module $M_\perm$, we observe corner perfect matchings of $\calD_\perm$, which can be characterized by zigzag paths (see Proposition~\ref{char_bound}). 
By Proposition~\ref{zigzag_sidepolygon} and the shape of $\Pi(p,q)$, 
there are zigzag paths $z_1, \dots, z_q$, $w_1, \dots, w_p$ of $\calD_\perm$ such that $[z_1]=\cdots=[z_q]=(0,-1)$ and $[w_1]=\cdots=[w_p]=(0,1)$. 
Let $P_i \ (i=0,1,2,3)$ be the corner perfect matching of $\calD_\perm$ corresponding to the ray of $\sigma_{p,q}$ generated by $v_i$, in which $P_i$ also corresponds to the divisor $D_i$ of $\Spec\Rpq$. 
By Proposition~\ref{char_bound}, any zig of $w_1, \cdots, w_p$ is contained in $P_1$, and any zag of $z_1, \cdots, z_q$ is contained in $P_2$.   
Also, by the construction of $\calD_\perm$, we see that any zigzag path $z$ whose slope is either $(0,-1)$ or $(0,1)$ consists of two edges, and hence both $\Zig(z)$ and $\Zag(z)$ consist of a single edge (see \cite[Lemma~5.2]{Nak_cAn}). 
In particular, for each $j=1, \dots, n-1$, there exists a unique arrow $\alpha_j\in (Q_\perm)_1$ satisfying the following properties: 
\begin{itemize}
\setlength{\parskip}{0pt} 
\setlength{\itemsep}{3pt}
\item $\tl(\alpha_j)=j-1$, $\hd(\alpha_j)=j$, 
\item for the zigzag path $u_j$ consisting of the edges shared by the faces labeled by $j-1$ and $j$ $\pmod n$, 
$\alpha_j$ crosses $u_j$ from right (resp. left) to left (resp. right) if $[u_j]=(0,-1)$ (resp. $[u_j]=(0,1)$). 
Note that $u_j$ is one of the zigzag paths in $\{w_1, \cdots, w_p, z_1, \cdots, z_q\}$, 
and the “left” and “right” sides of the zigzag path $u_j$ are defined with respect to its direction of travel. 
\end{itemize}

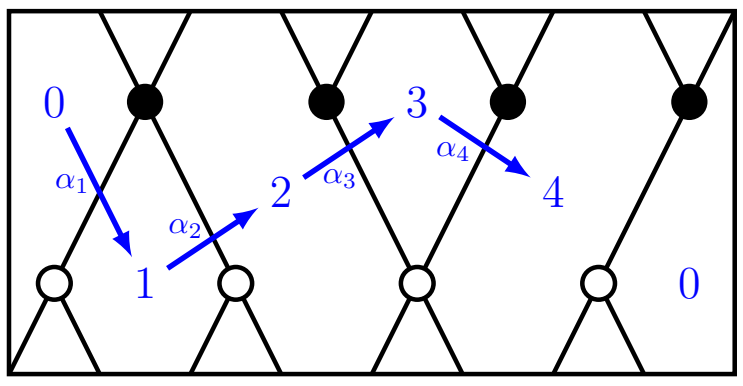
\begin{figure}[H]
\begin{center}
\scalebox{0.6}{
\begin{tikzpicture}[myarrow/.style={black, -latex}]
\newcommand{\noderad}{0.18cm} 
\newcommand{\edgewidth}{0.05cm} 
\newcommand{\nodewidthw}{0.05cm} 
\newcommand{\nodewidthb}{0.04cm} 
\newcommand{\arrowwidth}{0.06cm} 

\foreach \n/\a/\b in {1/1.5/3, 2/3.5/3, 3/5.5/3, 4/7.5/3} {\coordinate (B\n) at (\a,\b);} 
\foreach \n/\a/\b in {1/0.5/1,2/2.5/1, 3/4.5/1, 4/6.5/1} {\coordinate (W\n) at (\a,\b);} 
\draw[line width=\edgewidth]  (0,0) rectangle (8,4);
\foreach \w/\b in {1/1,2/1,3/2,3/3,4/4} {\draw[line width=\edgewidth] (W\w)--(B\b); };
\foreach \w/\s/\t in {1/0/0,1/1/0,2/2/0,2/3/0,3/4/0,3/5/0,4/6/0,4/7/0} {\draw[line width=\edgewidth] (W\w)--(\s,\t); };
\foreach \b/\s/\t in {1/1/4,1/2/4,2/3/4,2/4/4,3/5/4,3/6/4,4/7/4,4/8/4} {\draw[line width=\edgewidth] (B\b)--(\s,\t); };
\foreach \x in {1,2,3,4} {\filldraw [fill=black, line width=\nodewidthb] (B\x) circle [radius=\noderad] ;}; 
\foreach \x in {1,2,3,4} {\filldraw [fill=white, line width=\nodewidthw] (W\x) circle [radius=\noderad] ;}; 

\node[blue] (V0) at (0.5,3) {\LARGE$0$}; \node[blue] (V1) at (1.5,1) {\LARGE$1$}; 
\node[blue] (V2) at (3,2) {\LARGE$2$}; \node[blue] (V3) at (4.5,3) {\LARGE$3$}; \node[blue] (V4) at (6,2) {\LARGE$4$}; \node[blue] (V0+) at (7.5,1) {\LARGE$0$}; 

\draw[shorten >=0.0cm, shorten <=0.0cm, myarrow, blue, line width=\arrowwidth] (V0)--(V1) node[midway,xshift=-0.3cm,yshift=0.1cm] {$\alpha_1$};
\draw[shorten >=0.0cm, shorten <=0.0cm, myarrow, blue, line width=\arrowwidth] (V1)--(V2) node[midway,xshift=-0.3cm,yshift=0.1cm] {$\alpha_2$};
\draw[shorten >=0.0cm, shorten <=0.0cm, myarrow, blue, line width=\arrowwidth] (V2)--(V3) node[midway,xshift=-0.1cm,yshift=-0.35cm] {$\alpha_3$};
\draw[shorten >=0.0cm, shorten <=0.0cm, myarrow, blue, line width=\arrowwidth] (V3)--(V4) node[midway,xshift=-0.35cm,yshift=-0.05cm] {$\alpha_4$};
\end{tikzpicture}}
\end{center}
\caption{The arrows $\alpha_1, \alpha_2, \alpha_3, \alpha_4$ for the dimer model given in Figure~\ref{ex_dimer1_basic}}
\label{fig_quiver_arrows}
\end{figure}

For example, in the dimer model given in Figure~\ref{ex_dimer1_basic}, we have the arrows $\alpha_1, \alpha_2, \alpha_3, \alpha_4$ 
as shown in Figure~\ref{fig_quiver_arrows}. 

By Table~\ref{tab_poss_tiling}, for the arrow $\alpha_j\in (Q_\perm)_1$, we have 
\begin{align}\label{degree_func_cDV}\nonumber
&d_{P_1}(\alpha_j)=
\begin{cases}1&\text{($j-1\in (Q_\perm)_0$ labels either $S^-$ or $H^+$)}\\
0&\text{($j-1\in (Q_\perm)_0$ labels either $S^+$ or $H^-$)},
\end{cases}\\ 
&d_{P_2}(\alpha_j)=
\begin{cases}1&\text{($j-1\in (Q_\perm)_0$ labels either $S^+$ or $H^-$)}\\
0&\text{($j-1\in (Q_\perm)_0$ labels either $S^-$ or $H^+$)}, 
\end{cases}\\ \nonumber
&d_{P_0}(\alpha_j)=d_{P_3}(\alpha_j)=0.
\end{align}
Since the divisorial ideal $T_{0j}$ is determined by a path from $0\in(Q_\perm)_0$ to $j\in(Q_\perm)_0$ up to isomorphism, 
we have 
\[T_{0j}\cong T\big(d_{P_0}(\pth_j)\,D_0+d_{P_1}(\pth_j)\,D_1+d_{P_2}(\pth_j)\,D_2+d_{P_3}(\pth_j)\,D_3\big)\] 
where $\pth_j\coloneqq \alpha_1\cdots\alpha_j \ (j=1, \dots, n-1)$, 
and hence $T_{0j}\cong T(d_{P_1}(\pth_j)\,D_1+d_{P_2}(\pth_j)\,D_2)$ by \eqref{degree_func_cDV}. 
Furthermore, comparing \eqref{eq_polygon_label} and \eqref{degree_func_cDV}, we can write 
$T_{0j}\cong T\big(\sum_{i=1}^j D^{\perm(i)}\big)$, where $D^{\perm(j)}\ (j=1, \dots, n-1)$ is defined as 
\begin{equation}\label{eq_initial_sequence1}
D^{\perm(j)}=\begin{cases}
D_1& \text{if $f_{\perm(j)}=+1$} \\
D_2& \text{if $f_{\perm(j)}=-1$}. 
\end{cases}
\end{equation}
In conclusion, we have 
\begin{equation}\label{eq_mod_Mw}
M_\perm \cong \Rpq\oplus \bigoplus_{j=1}^{n-1}T\Big(\sum_{i=1}^j D^{\perm(i)}\Big), 
\end{equation}
which satisfies $\End_{\Rpq}(M_\perm)\cong \calP(Q_{\perm},J_{\perm})$. 
Note that by \cite[Proposition~4.5]{IW_MM}, $M_\perm$ is a \emph{maximal modifying module} (\emph{MM module}) in the sense of \cite[Definition~1.12]{IW_MM}.

\medskip
\begin{example}\label{ex_MM_from_dimer}
We consider the consistent dimer model $\calD_\perm$ shown in Figure~\ref{ex_dimer1_basic}, 
which is constructed in Example~\ref{ex_tiling_SH} from the permutation $\perm=(25)(34)\in\fkS_5$. 
The corner perfect matchings of $\calD_\perm$ are shown in Example~\ref{ex_PM_corner}. 
Tracking the arrows $\alpha_1, \dots, \alpha_4$ as in Figure~\ref{fig_quiver_arrows}, we see that 
\[
T_{01}\cong T(D_2), \ T_{02}\cong T(D_1+D_2), \ T_{03}\cong T(2D_1+D_2), \ T_{04}\cong T(2D_1+2D_2), 
\]
and hence 
\[
M_\perm\cong R_{2,3}\oplus T(D_2)\oplus T(D_1+D_2)\oplus T(2D_1+D_2)\oplus T(2D_1+2D_2). 
\]
\end{example}

\section{\bf Comparison between tilting bundles on $\calX(p,q)$ and NCCRs of $R_{p,q}$}

We first fix the notation used in this section. 

\begin{setting}\label{set_main_sec}
Let $p, q$ be positive integers, and let $n=p+q$. 
Let $\calX=\calX(p,q)$ be the GL weighted projective line defined as in Subsection~\ref{subsec_backgr}. 
For the vector bundle $E=\calO_\calX(-\vec{x}_1)\oplus \calO_\calX(-\vec{x}_2)$ on $\calX$, 
we consider the total space $\pi\colon \calY\coloneqq\Spec (\Sym E^\vee)\to \calX$. 
The section ring $\rmH^0(\calY, \calO_\calY)$ is isomorphic to the degree zero part of the $\LL$-graded ring $\CC[X_1, X_2, Y_1, Y_2]$ 
with $\deg X_i=\vec{x}_i$ and $\deg Y_i=-\vec{x}_i$ $(i=1,2)$, where $\LL$ is the abelian group defined in \eqref{eq_LL}. 
We see that 
\[
\CC[X_1, X_2, Y_1, Y_2]_0=
\CC[X_1^pY_2^q, X_2^qY_1^p, X_1Y_1, X_2Y_2]\cong \Rpq, 
\]
which can also be described as a toric ring shown in Subsection~\ref{subsec_cDV_toric}. 
\end{setting} 

\subsection{NCCRs of $\Rpq$ arising from tilting bundles on $\calX(p,q)$}

In Example~\ref{motivating_ex}, we used the tilting bundle on $\calX$ given in \cite{GL} to construct an NCCR of $\Rpq$. 
On the other hand, by Theorem~\ref{thm_tilting_triang}, we know that there are other tilting bundles which are completely characterized by triangulations of the annulus $\calA_{p,q}$. 
In the following, we show that we can also construct NCCRs of $R_{p,q}$ from any tilting bundle on $\calX$.

For the tilting bundle $T_\Del$ corresponding to a triangulation $\Del$ of $\calA_{p,q}$, we let 
\[
\LL_\Del\coloneqq\{\vec{x}\in\LL \mid \text{$\calO_\calX(\vec{x})$ is a direct summand of $T_\Del$}\}. 
\]
Then, by \cite[Proposition~5.5]{HIMO}, we have 
\begin{equation}\label{eq_Ext}
\Ext^i_\calX(T_\Del, T_\Del)
=\begin{cases}
\displaystyle\bigoplus_{(\vec{x},\vec{y})\in \LL_\Del\times \LL_\Delta} S_{\vec{y}-\vec{x}} & (i=0) \\
D\big(\displaystyle\bigoplus_{(\vec{x},\vec{y})\in \LL_\Del\times \LL_\Delta} S_{\vec{\om}+\vec{y}-\vec{x}}\big)=0  & (i=1)\\
0& (i>1), 
\end{cases}
\end{equation}
where $S= \CC[X_1, X_2]$ is the $\LL$-graded ring with $\deg X_i=\vec{x}_i \ (i=1,2)$.

\medskip

\begin{theorem}
\label{thm_NCCR_anytilting}
Let the notation be the same as in Setting~\ref{set_main_sec}. 
For any triangulation $\Del$ of $\calA_{p,q}$ given by bridging arcs, we see that $\pi^\ast T_\Del$ is a tilting bundle on $\calY$. 
\end{theorem}

\begin{proof}
The proof is similar to the ones in \cite[Theorem~3.13]{IW_WPL} or \cite[Theorem~8.2]{HaNa_NCCR}. 

First, $\pi^\ast T_\Del$ is a generator of $\sfD^\mathrm{b}(\coh\, \calY)$ (see e.g., \cite[Lemma~2.4]{HaNa_NCCR}). 
We then show that $\Ext^i_\calY(\pi^\ast T_\Del, \pi^\ast T_\Del)=0$ for any $i>0$. By the adjunction and the projection formula,  
\begin{align*}
\Ext^i_\calY(\pi^\ast T_\Del, \pi^\ast T_\Del)&\cong\Ext^i_\calX(T_\Del, \pi_\ast\pi^\ast T_\Del)\cong\Ext^i_\calX(T_\Del, T_\Del\otimes \Sym E^\vee) \\
&=\Ext^i_\calX(T_\Del, T_\Del\otimes \bigoplus_{l\ge 0}\Sym^l E^\vee)=
\Ext^i_\calX\Big(T_\Del, T_\Del\otimes \bigoplus_{l\ge 0}\bigoplus_{\substack{m_1, m_2\in\ZZ_{\ge 0}\\ 
m_1+m_2=l}}\calO_\calX\big(m_1\vec{x_1}+m_2\vec{x_2}\big)\Big)\\
&\cong\bigoplus_{l\ge 0}\bigoplus_{\substack{m_1, m_2\in\ZZ_{\ge 0}\\ m_1+m_2=l}}
\Ext^i_\calX\Big(T_\Del, T_\Del\otimes \calO_\calX\big(m_1\vec{x_1}+m_2\vec{x_2}\big)\Big). 
\end{align*}
By \cite[Proposition~5.5]{HIMO}, for $i>0$, we have 
\[
\Ext^i_\calX\Big(T_\Del, T_\Del\otimes \calO_\calX\big(m_1\vec{x_1}+m_2\vec{x_2}\big)\Big)
=\begin{cases}
D\Big(\displaystyle\bigoplus_{(\vec{x},\vec{y})\in \LL_\Del\times \LL_\Delta} S_{\vec{\om}+\vec{y}-\vec{x}-m_1\vec{x_1}-m_2\vec{x_2}}\Big)  & (i=1)\\
0& (i>1), 
\end{cases}
\]
where $D(-)\coloneqq \Hom_\CC(-, \CC)$. 
Since $\vec{x_1}, \vec{x_2}\in\LL_+$ and $m_1, m_2\geq 0$, we have $\vec{\om}+\vec{y}-\vec{x}-m_1\vec{x_1}-m_2\vec{x_2}\le \vec{\om}+\vec{y}-\vec{x}$ and 
$S_{\vec{\om}+\vec{y}-\vec{x}}=0$ by \eqref{eq_Ext} for any $(\vec{x},\vec{y})\in \LL_\Del\times \LL_\Delta$. 
In conclusion, we have \[\Ext^i_\calX\Big(T_\Del, T_\Del\otimes \calO_\calX\big(m_1\vec{x_1}+m_2\vec{x_2}\big)\Big)=0\] for any $i>0$. 
Thus, $\pi^\ast T_\Del$ is a tilting bundle on $\calY$. 
\end{proof}

\begin{corollary}\label{thm_NCCR_anytilting2}
Let the notation be the same as in Setting~\ref{set_main_sec} and Theorem~\ref{thm_NCCR_anytilting}. 
Then, we see that 
$\End_{\calY}(\pi^\ast T_\Del)$ is an NCCR of $\Rpq$. 
\end{corollary}

\begin{proof}
We first normalize a triangulation $\Delta$ and the associated tilting bundle $T_\Delta$. 
Let $\Delta$ be a triangulation of $\calA_{p,q}$ given by bridging arcs $\gamma_k= \pr(\big[\frac{j_k}{q},\frac{i_k}{p}\big])$ with 
$j_0\leq \cdots\leq j_{n-1}$, $i_0\leq \cdots\leq i_{n-1}$. 
Let $i_k^\prime\coloneqq i_k-i_0$, $j_k^\prime\coloneqq j_k-j_0$ ($k=0, \dots, n-1$), and 
$\Delta^\prime$ be the triangulation of $\calA_{p,q}$ given by bridging arcs $\gamma_k^\prime= \pr(\big[\frac{j_k^\prime}{q},\frac{i_k^\prime}{p}\big])$. 
In particular, we have $i_0^\prime=j_0^\prime=0$. 
Then, the tilting bundles $T_\Delta, T_{\Delta^\prime}$ associated to $\Delta, \Delta^\prime$ satisfy $T_\Delta=\calO_\calX(i_0\vec{x}_1-j_0\vec{x}_2)\otimes T_{\Delta^\prime}$. 
Thus, we have $\End_{\calX}(T_\Del)\cong \End_{\calX}(T_{\Del^\prime})$ and 
$\End_{\calY}(\pi^*T_\Del)\cong \End_{\calY}(\pi^*T_{\Del^\prime})$ 
and hence we may assume that $T_\Delta$ contains $\calO_\calX$ as a direct summand. 
Let $e_0$ be the primitive idempotent of $\End_{\calY}(\pi^\ast T_\Del)$ corresponding to $\calO_\calY=\pi^*\calO_\calX$. 
Then, by Theorem~\ref{thm_NCCR_anytilting} and \cite[Corollary~6.6]{HaNa_NCCR}, 
we have that $\End_{\calY}(\pi^\ast T_\Del)$ is an NCCR of $\Rpq\cong e_0\big(\End_{\calY}(\pi^\ast T_\Del)\big)e_0=\rmH^0(\calY, \calO_\calY)$. 
\end{proof}

In the following, we normalize a tilting bundle $T_\Delta$ as in the proof of Corollary~\ref{thm_NCCR_anytilting2}, 
and hence $T_\Delta$ contains $\calO_\calX$ as a direct summand. 
In particular, we can write $T_\Delta$ as follows: 
\[T_\Delta=\bigoplus_{k=0}^{n-1}\phi(\gamma_k)=\calO_\calX\oplus \bigoplus_{k=1}^{n-1}\calO_\calX(i_k\vec{x_1}-j_k\vec{x_2}).\] 
Let $\Lambda_\Delta=\End_{\calY}(\pi^\ast T_\Del)$ and $M_\Delta\coloneqq \rmH^0(\calY, \pi^\ast T_\Del)\cong(\Lambda_\Delta) e_0$. 
Then, by \cite[Proposition~3.2]{HaNa_NCCR}, we have $\Lambda_\Delta\cong \End_{\Rpq}(M_\Delta)$. 
Thus the NCCR $\Lambda_\Delta$ as in Corollary~\ref{thm_NCCR_anytilting2} is given by the $\Rpq$-module $M_\Delta$. 
In this situation, we have 
\[
M_\Delta=\rmH^0(\calY, \pi^\ast T_\Del)=\rmH^0(\calY, \calO_\calY)\oplus \bigoplus_{k=1}^{n-1}\rmH^0(\calY, \calO_\calY(i_k\vec{x_1}-j_k\vec{x_2}))
\cong\Rpq\oplus \bigoplus_{k=1}^{n-1}M_k, 
\]
where $M_k\coloneqq \rmH^0(\calY, \calO_\calY(i_k\vec{x_1}-j_k\vec{x_2}))$ for $k=1, \dots, n-1$. 
Thus, $M_\Delta$ is a direct sum of rank one $\Rpq$-modules and it contains $\Rpq$ as a direct summand. 
Furthermore, since $\Lambda_\Delta$ is an NCCR, $M_\Delta$ is a maximal Cohen--Macaulay $\Rpq$-module, 
and hence $\Lambda_\Delta$ is a toric NCCR. 
By Theorem~\ref{anytoricNCCR_fromdimer} and the results in Subsection~\ref{dimer_from_Sn}, 
the toric NCCR $\Lambda_\Delta$ can be described as the Jacobian algebra $\calP(Q_{\perm},J_{\perm})$ of the consistent dimer model $\calD_\perm$ for some $\perm\in\fkS_n$. Thus, we have 
\begin{equation}\label{isom_perm_Delta}
\End_{\Rpq}(M_\Delta)\cong\End_{\Rpq}(M_\perm), 
\end{equation} 
where $M_\perm$ is the reflexive module given in \eqref{eq_mod_Mw}. 
Since the rank one reflexive $\Rpq$-module $M_k$ is generated by monomials having the weight $i_k\vec{x_1}-j_k\vec{x_2}\in \LL$, 
we can identify $M_k$ with $T(i_kD_1+j_kD_2)$ by sending $X_1, X_2, Y_1, Y_2$ in the $\LL$-graded algebra $\CC[X_1, X_2, Y_1, Y_2]$ 
to $t_1, t_3, t_0, t_2$ in the $\Cl(\Rpq)$-graded algebra $A=\CC[t_0,t_1,t_2,t_3]$, respectively, 
and it induces an isomorphism
\begin{equation}\label{isom_L_Cl}
\LL=\frac{\ZZ\vec{x}_1\oplus\ZZ\vec{x}_2}{(p\vec{x}_1-q\vec{x}_2)}\xlongrightarrow{\cong}\Cl(\Rpq)=\frac{\ZZ D_1\oplus \ZZ D_2}{( pD_1+qD_2)}
\quad (\vec{x}_1\mapsto D_1, \ \vec{x}_2\mapsto -D_2), 
\end{equation}
and hence $M_\Delta\cong \Rpq\oplus \bigoplus_{k=1}^{n-1}T(i_kD_1+j_kD_2)$. 

\medskip

Then, we discuss how to determine an element $\perm\in\fkS_n$ giving rise to an isomorphism \eqref{isom_perm_Delta} 
for a triangulation $\Delta$ of $\calA_{p,q}$. 
Let $\Delta_1, \dots, \Delta_n$ be elementary triangles appearing in a triangulation $\Delta$ of $\calA_{p,q}$ given by bridging arcs 
$\gamma_0, \dots, \gamma_{n-1}$. 
Here, we fix the indexes so that the bridging arc $\gamma_k\coloneqq \pr(\big[\frac{j_k}{q},\frac{i_k}{p}\big])$ satisfies 
$0=j_0\leq \cdots\leq j_{n-1}\le q$ and $0=i_0\leq \cdots\leq i_{n-1}\le p$, 
and suppose that the elementary triangle $\Delta_{k+1}$ has $\gamma_{k}$ and $\gamma_{k+1}$ as its two sides $(k=0, \dots, n-1)$, 
where we let $\gamma_n\coloneqq\pr(\big[\frac{j_0}{q}+1,\frac{i_0}{p}+1\big])=\pr([1,1])$. 
Note that $\gamma_0$ and $\gamma_n$ are identical in $\calA_{p,q}$. 
Then, we define the \emph{sign} $\sgn(\Delta)=(\sgn(\Delta_1), \dots, \sgn(\Delta_n))$ of $\Delta$ as 
\begin{equation*}
\sgn(\Delta_k)=
\begin{cases}
+1 & (\text{a side of $\Delta_k$ is contained in the upper boundary $\partial$}), \\
-1 & (\text{a side of $\Delta_k$ is contained in the lower boundary $\partial^\prime$}). 
\end{cases}
\end{equation*}
We here consider the tuple $(f_1, \dots, f_n)$ defined in \eqref{eq_initial_sequence2}. 
Since $p=\#\{k \mid \sgn(\Delta_k)=+1\}$ and $q=\#\{k \mid \sgn(\Delta_k)=-1\}$, 
we have some $\perm\in\fkS_n$ such that $\sgn(\Delta)=(f_{\perm(1)}, \dots, f_{\perm(n)})$. 
In this situation, we see that $i_kD_1+j_kD_2=\sum_{i=1}^k D^{\perm(i)}$ in $\Cl(\Rpq)$ for $k=1, \dots, n-1$ by \eqref{eq_initial_sequence1}. 
In particular, we have the following. 

\begin{proposition}
\label{prop_isom_perm_Delta}
Let $\Delta$ be a normalized triangulation of $\calA_{p,q}$ given by bridging arcs. 
We consider the toric NCCR $\Lambda_\Del\cong\End_{\Rpq}(M_\Delta)$ of $R_{p,q}$ given in Corollary~\ref{thm_NCCR_anytilting2}. 
For any permutation $\perm\in\fkS_n$ satisfying $\sgn(\Delta)=(f_{\perm(1)}, \dots, f_{\perm(n)})$, 
we have $M_\Delta\cong M_\perm$, and hence $\Lambda_\Delta \cong \calP(Q_{\perm},J_{\perm})$. 
\end{proposition}

\begin{remark}
By \cite[Theorem~6.2]{HaNa_NCCR}, the algebra $\Lambda_\Delta$ is a $3$-Calabi--Yau algebra with Gorenstein parameter $2$ 
by considering the Adams grading. 
On the other hand, \cite[Proposition~11.1]{Han_clusterDG} shows that the Jacobian algebra $\calP(Q_\perm,J_\perm)$ is 
also a $3$-Calabi--Yau algebra with Gorenstein parameter $2$ when we consider the grading defined by $d_P+d_{P^\prime}$, where $P$ and 
$P^\prime$ are two perfect matchings of the consistent dimer model $\calD_\perm$. 
As the proof of \cite[Theorem~6.2]{HaNa_NCCR} shows, the Adams grading is induced by the vector bundle 
$E=\calO_\calX(-\vec{x}_1)\oplus \calO_\calX(-\vec{x}_2)$. 
Thus, we consider the perfect matchings $P_0$ and $P_2$ associated with 
the divisors $D_0$ and $D_2$, respectively, where these divisors respectively correspond to the weights $-\vec{x}_1$ and $-\vec{x}_2$ in the isomorphism \eqref{isom_L_Cl}. 
If we equip $\calP(Q_\perm, J_\perm)$ with the grading defined by 
the degree function $d_{P_0}+d_{P_2}$, then the isomorphism $\Lambda_\Delta \cong \calP(Q_{\perm},J_{\perm})$ in 
Proposition~\ref{prop_isom_perm_Delta} becomes an isomorphism of graded algebras. 
\end{remark}

\begin{figure}[H]
\begin{center}
\begin{tikzpicture}[sarrow/.style={black, -latex},tarrow/.style={black, latex-}]
\newcommand{\arrowwidth}{0.03cm} 

\node at (0,0) {\scalebox{0.8}{
\begin{tikzpicture}[sarrow/.style={black, -latex},tarrow/.style={black, latex-}]

\foreach \a/\b/\n in {0/0/0, 2/1/-\vec{x}_2, 4/1/\vec{x}_1-\vec{x}_2, 6/0/2\vec{x}_1-\vec{x}_2, 
3/-1/2\vec{x}_1-2\vec{x}_2}{\node (V\a\b) at (\a*1.2,\b*1.2) {$\n$};}; 

\draw[sarrow, line width=\arrowwidth] (V21)--(V41)node[midway,xshift=0cm,yshift=0.25cm] {\tiny $X_1$}; 
\draw[sarrow, line width=\arrowwidth] (V41)--(V60)node[midway,xshift=0cm,yshift=0.25cm] {\tiny $X_1$}; 
\draw[sarrow, line width=\arrowwidth] (V21)--(V00)node[midway,xshift=0cm,yshift=0.25cm] {\tiny $X_2$}; 
\draw[sarrow, line width=\arrowwidth] (V00)--(V3-1)node[midway,xshift=0cm,yshift=0.25cm] {\tiny $X_2$}; 
\draw[sarrow, line width=\arrowwidth] (V3-1)--(V60)node[midway,xshift=0cm,yshift=0.25cm] {\tiny $X_2$}; 
\end{tikzpicture}
} }; 

\node at (7.5,0) {\scalebox{0.8}{
\begin{tikzpicture}[sarrow/.style={black, -latex},tarrow/.style={black, latex-}]

\foreach \a/\b/\n in {0/0/0, 2/1/-\vec{x}_2, 4/1/\vec{x}_1-\vec{x}_2, 6/0/2\vec{x}_1-\vec{x}_2, 
3/-1/2\vec{x}_1-2\vec{x}_2}{\node (V\a\b) at (\a*1.2,\b*1.2) {$\n$};}; 

\begin{scope}[transform canvas={yshift=0.08cm}]
\draw[sarrow, line width=\arrowwidth] (V21)--(V41)node[midway,xshift=0cm,yshift=0.25cm] {\tiny $X_1$}; 
\draw[sarrow, line width=\arrowwidth] (V41)--(V60)node[midway,xshift=0cm,yshift=0.25cm] {\tiny $X_1$}; 
\draw[sarrow, line width=\arrowwidth] (V21)--(V00)node[midway,xshift=0cm,yshift=0.25cm] {\tiny $X_2$}; 
\draw[sarrow, line width=\arrowwidth] (V00)--(V3-1)node[midway,xshift=0cm,yshift=0.25cm] {\tiny $X_2$}; 
\draw[sarrow, line width=\arrowwidth] (V3-1)--(V60)node[midway,xshift=0cm,yshift=0.25cm] {\tiny $X_2$}; 
\end{scope}

\begin{scope}[transform canvas={yshift=-0.08cm}]
\draw[tarrow, line width=\arrowwidth, red] (V21)--(V41)node[midway,xshift=0cm,yshift=-0.25cm] {\tiny $Y_1$}; 
\draw[tarrow, line width=\arrowwidth, red] (V41)--(V60)node[midway,xshift=0cm,yshift=-0.25cm] {\tiny $Y_1$}; 
\draw[tarrow, line width=\arrowwidth, red] (V21)--(V00)node[midway,xshift=0cm,yshift=-0.25cm] {\tiny $Y_2$}; 
\draw[tarrow, line width=\arrowwidth, red] (V00)--(V3-1)node[midway,xshift=0cm,yshift=-0.25cm] {\tiny $Y_2$}; 
\draw[tarrow, line width=\arrowwidth, red] (V3-1)--(V60)node[midway,xshift=0cm,yshift=-0.25cm] {\tiny $Y_2$}; 
\end{scope}

\draw [line width=\arrowwidth,sarrow, red] (V00) to [in=140,out=220,loop] ();
\draw [line width=\arrowwidth,sarrow, red] (V41) to [in=60,out=120,loop] ();
\draw [line width=\arrowwidth,sarrow, red] (V3-1) to [in=240,out=300,loop] ();
\node[red] at (-0.5,0.7) {\tiny $X_1Y_1$}; 
\node[red] at (5.6,1.8) {\tiny $X_2Y_2$}; 
\node[red] at (2.8,-1.8) {\tiny $X_1Y_1$}; 
\end{tikzpicture}
} }; 

\end{tikzpicture}
\caption{The quiver descriptions of $\End_\calX(T_\Delta)$ (left) and $\End_\calY(\pi^* T_\Delta)$ (right). 
Here, we denote only the weights $\vec{x}$ as the vertices of the quiver instead of writing $\calO_\calX(\vec{x})$, $\calO_\calY(\vec{x})$}
\label{fig_EndX}
\end{center}
\end{figure}
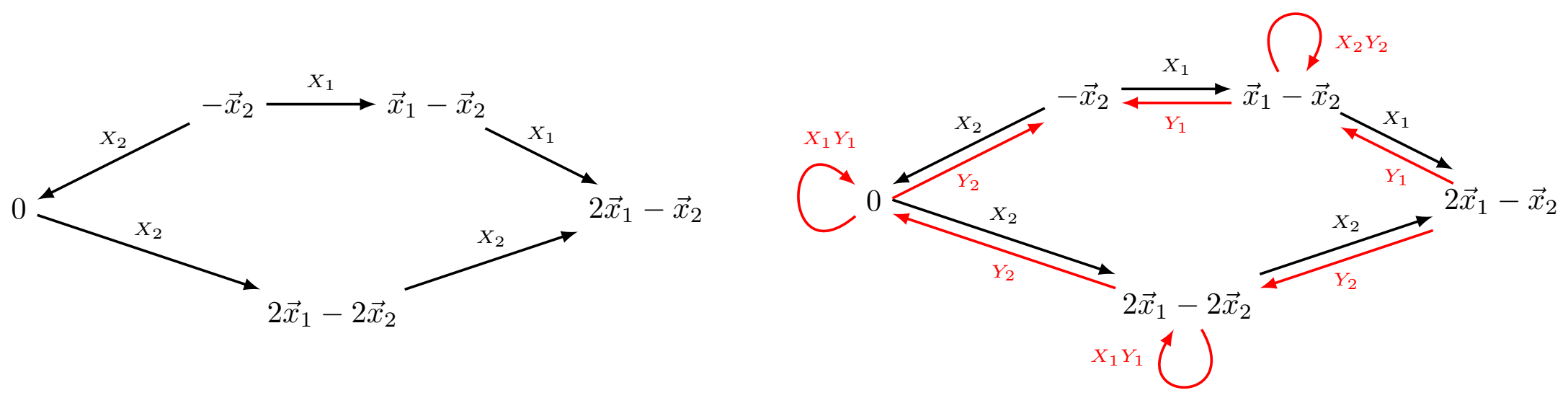

\medskip
\begin{example}\label{ex_sign_delta_perm}
We consider the triangulation $\Delta$ of $\calA_{2,3}$ given in Figure~\ref{fig_annulus_23}, 
which has the sign $\sgn(\Delta)=(-1,+1,+1,-1,-1)$. 
The associated tilting bundle $T_\Delta$ takes the form: 
\[
T_\Delta=\calO_\calX\oplus \calO_\calX(-\vec{x_2})\oplus\calO_\calX(\vec{x_1}-\vec{x_2})\oplus\calO_\calX(2\vec{x_1}-\vec{x_2})\oplus\calO_\calX(2\vec{x_1}-2\vec{x_2}) 
\]
as shown in Example~\ref{ex_tilting_23a}. 
The left hand side of Figure~\ref{fig_EndX} shows the quiver description of $\End_\calX(T_\Delta)$. 
From the tilting bundle $T_\Delta$, we have 
\[
M_\Delta\cong R_{2,3}\oplus T(D_2)\oplus T(D_1+D_2)\oplus T(2D_1+D_2)\oplus T(2D_1+2D_2). 
\]
For example, the permutation $\perm=(25)(34)\in\fkS_5$ satisfies $\sgn(\Delta)=(f_{\perm(1)}, \dots, f_{\perm(5)})$, 
in which case we have the consistent dimer model $\calD_\perm$ as in Figure~\ref{ex_dimer1_basic} (or Figure~\ref{fig_dimer_initial}), 
and the associated module $M_\perm$ (see Example~\ref{ex_MM_from_dimer}) coincides with $M_\Delta$. 
Note that the quiver description of $\End_\calY(\pi^* T_\Delta)$ as shown on the right hand side of Figure~\ref{fig_EndX} 
coincides with the quiver $Q_\perm$ associated to $\calD_\perm$. 
\end{example}

\begin{remark}
As shown in \cite{Tom_rankone}, toric NCCRs of a toric cDV singularity $\Rpq$ can also be constructed using the notion of an upper set. 
Moreover, as explained in \cite[Section~6]{Tom_rankone}, a dimer model can be constructed from the reflexive modules defining an upper set. 
The dimer models arising from this construction are the same as those considered in this paper. 
\end{remark}

\subsection{Compatibility of some mutations}

We then consider the behavior of the $\Rpq$-module giving an NCCR under the mutation of a tilting bundle, 
namely, the bridge flip of a triangulation. 

\begin{proposition}
\label{prop_compati_MMmut}
Let the notation be the same as in Setting~\ref{set_main_sec}. 
Let $T_\Delta$ be the tilting bundle on $\calX$ corresponding to a normalized triangulation $\Delta$ of $\calA_{p,q}$. 
Suppose that $\Delta$ contains a bridge flippable arc $\gamma_k=\pr(\big[\frac{j_k}{q},\frac{i_k}{p}\big])$ for some $k=1, \dots, n-1$, 
in which case we have the tilting bundle $\mu_{k}(T_\Delta)=T_{\mu_{k(\Delta)}}$ on $\calX$ by Proposition~\ref{prop_mutation=flip}, 
where we denote the mutation at $\gamma_k$ by $\mu_k$. 
Let $M_\Delta=\rmH^0(\calY, \pi^\ast T_\Del)$ and $M_{\mu_k(\Delta)}=\rmH^0(\calY, \pi^\ast T_{\mu_k(\Delta)})$. 
For a permutation $\perm\in\fkS_n$ satisfying $\sgn(\Delta)=(f_{\perm(1)}, \dots, f_{\perm(n)})$, 
we have that $M_{\mu_k(\Delta)} \cong M_{\perm s_k}$, 
where $s_k\in\fkS_n$ is the adjacent transposition swapping $k$ and $k + 1$. 
\end{proposition}

\begin{proof}
Since $\gamma_k$ is bridge flippable, $\big(\sgn(\Delta_k), \sgn(\Delta_{k+1})\big)=(f_{\perm(k)}, f_{\perm(k+1)})$ is either $(-1, +1)$ or $(+1, -1)$. 
By definition, the sign of  $\mu_k(\Delta)$ is obtained by swapping the $k$-th and $(k+1)$-th components of $\sgn(\Delta)$. 
Thus, $\sgn\big(\mu_k(\Delta)\big)=(f_{\perm s_k(1)}, \dots, f_{\perm s_k(n)})$ holds. 
\end{proof}

By \cite[Lemma~5.14]{IW_cAn}, the module $M_{\perm s_k}$ can be obtained as the mutation of the MM module $M_\perm$ with respect to 
the direct summand $M_k\cong T\big(\sum_{i=1}^kD^{\perm(i)}\big)$ in the sense of \cite[Definition~1.21]{IW_MM}. 
Thus, Proposition~\ref{prop_compati_MMmut} shows that the mutation of tilting bundles (the bridge flip of triangulations) is compatible with the mutation of MM modules. 
If we cut the annulus $\calA_{p,q}$ open along $\gamma_0$ and identify it with a trapezoid whose upper and lower bases have lengths $p$ and $q$, 
then any two triangulations of the trapezoid are related by a sequence of flips of diagonals. 
Thus, all toric NCCRs of $\Rpq$ obtained from tilting bundles on $\calX$ as in Corollary~\ref{thm_NCCR_anytilting2} are connected by mutations of MM modules. 
Note that this statement also follows from \cite[Theorem~5.15]{IW_cAn}, \cite[Corollary~5.2]{Tom_rankone}.

Also, we have an isomorphism $\End_{\Rpq}(M_{\perm s_k})\cong \calP(Q_{\perm s_k},J_{\perm s_k})$ 
obtained from the consistent dimer model $\calD^{\perm s_k}$ (see Subsection~\ref{dimer_from_Sn}). 
Thus, the mutation of MM modules induces the ``mutation of dimer models". 
Precisely, we can define the quiver with potential associated to a dimer model (see Subsection~\ref{dimer_from_Sn}). 
One way to define a mutation of a dimer model is to define it as the dual of the mutation of a quiver with potential in the sense of \cite{DWZ1} 
at a vertex corresponding to a quadrilateral face (see e.g., \cite[Subsection~7.2]{Boc_toricNCCR}, \cite[Subsection~6.2]{Nak_2rep}), 
which is compatible with the mutation of MM modules (see e.g., \cite[Theorem~4.13]{Nak_reflexive}). 
However, this mutation can be applied only to a vertex not lying on $2$-cycles and not having loops. 
Since any vertex of the quiver $Q_\perm$ associated to a dimer model $\calD_\perm$ lies on $2$-cycles and may have a loop, 
we cannot apply this mutation to $\calD_\perm$. 
On the other hand, we can consider the mutation of the MM module $M_\perm$. 
Let $n\ge 3$. Based on these facts, we define the \emph{mutation of the dimer model} $\calD_\perm$ (resp. the quiver $Q_\perm$) 
at a face $k\in\{1, \dots, n-1\}$ (resp. at a vertex $k$) as $\calD^{\perm s_k}$ (resp. $Q_{\perm s_k})$. 
Note that this mutation is compatible with the mutation given in \cite[Subsection~3.1]{Nag}. 
By the definition of $t_\perm(k)$, if $t_\perm(k)=H^+$ or $H^-$, then we have $\calD_\perm=\calD^{\perm s_k}$. 
By contrast, if $t_\perm(k)=S^+$ or $S^-$, then $\calD_\perm$ is transformed into $\calD^{\perm s_k}$ following the rule as in Table~\ref{table_mutation_dimer}. 

\medskip

\begin{table}[H]
\begin{center}
{\renewcommand\arraystretch{1.3}\tabcolsep= 8pt
\begin{tabular}{c|c}
\hline
{\footnotesize $\big(t_\perm(k-1),\, t_\perm(k),\, t_\perm(k+1)\big)$}&{\footnotesize $\big(t_{\perm s_k}(k-1),\, t_{\perm s_k}(k), \, t_{\perm s_k}(k+1)\big)$} \\ \hline
$(S^\pm,S^\mp,S^\pm)$ & $(H^\pm,S^\pm,H^\mp)$ \\
$(S^\pm,S^\mp,H^\pm)$ & $(H^\pm,S^\pm,S^\mp)$ \\
$(H^\pm,S^\pm,S^\mp)$ & $(S^\pm,S^\mp,H^\pm)$ \\
$(H^\pm,S^\pm,H^\mp)$ & $(S^\pm,S^\mp,S^\pm)$ \\ \hline
\end{tabular}}
\end{center}
\caption{The changes of $t_\perm$ induced by the action of $s_k$}
\label{table_mutation_dimer}
\end{table}

\begin{example}
\label{ex_mutation_dimer}
Let the notation be the same as in Example~\ref{ex_tiling_SH}. 
We consider the mutation of $\calD^{\perm}=\calD_{(25)(34)}$ (see Figure~\ref{fig_dimer_initial}) at face $3$. 
This mutation is given by the action of $s_3=(34)\in\fkS_5$. Since $\perm s_3=(25)\in\fkS_5$, we have 
$(f_{\perm s_3(1)}, f_{\perm s_3(2)}, f_{\perm s_3(3)}, f_{\perm s_3(4)}, f_{\perm s_3(5)})=(-1,+1,-1,+1,-1)$ and 
\[
\big(t_{\perm s_3}(1), t_{\perm s_3}(2), t_{\perm s_3}(3), t_{\perm s_3}(4), t_{\perm s_3}(5)\big)=(S^-,S^+,S^-,S^+,H^-). 
\]
Thus, we have the dimer model $\calD^{\perm s_3}=\calD_{(25)}$ as shown in Figure~\ref{fig_dimer_mutation}. 

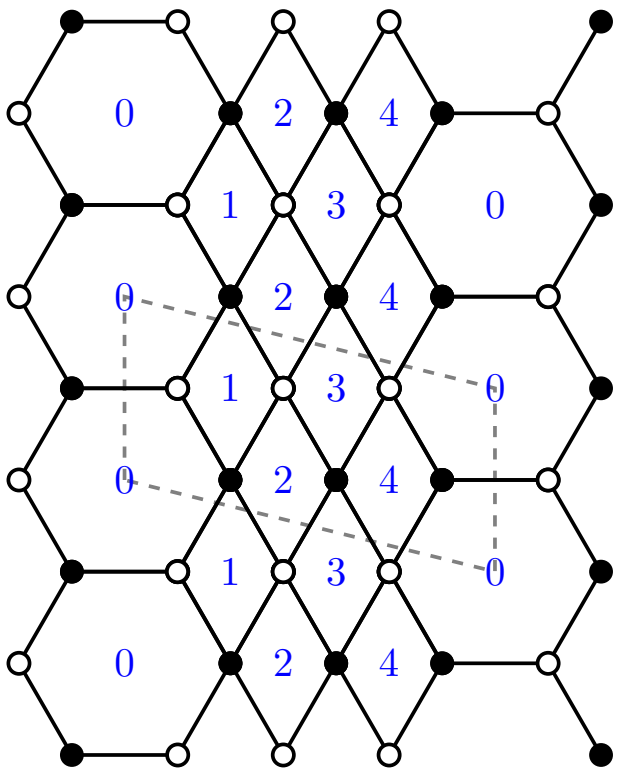
\begin{figure}[H]
\begin{center}
\scalebox{0.7}{
\begin{tikzpicture}
\newcommand{\edgewidth}{0.035cm} 
\newcommand{\boundaryrad}{1cm} 
\newcommand{\noderad}{0.1cm} 
\newcommand{\nodewidthw}{0.035cm} 
\newcommand{\nodewidthb}{0.025cm} 
\node at (0,0) {\begin{tikzpicture}
\draw[gray, line width=\edgewidth, dashed] (0,{-cos(30)})--(0,{cos(30)})--(3.5,0)--(3.5,{-2*cos(30)})--(0,{-cos(30)}); 

\node at (0,0) {
\begin{tikzpicture}
\foreach \n/\a in {1/0, 2/60, 3/120, 4/180, 5/240, 6/300} 
{\coordinate (H1\n) at (\a:\boundaryrad); \path (H1\n) ++(0,{2*cos(30)}) coordinate (H2\n); \path (H2\n) ++(0,{2*cos(30)}) coordinate (H3\n); \path (H3\n) ++(0,{2*cos(30)}) coordinate (H4\n); } 
\foreach \m in {1,2,3,4} {\draw[line width=\edgewidth] (H\m1)--(H\m2)--(H\m3)--(H\m4)--(H\m5)--(H\m6)--(H\m1);}
\foreach \m/\n in {1/1,1/3, 1/5, 2/1, 2/3, 2/5, 3/1, 3/3, 3/5, 4/1, 4/3, 4/5} {\filldraw [fill=black, line width=\nodewidthb] (H\m\n) circle [radius=\noderad] ;}; 
\foreach \m/\n in {1/2,1/4, 1/6, 2/2, 2/4, 2/6, 3/2, 3/4, 3/6, 4/2, 4/4, 4/6} {\filldraw [fill=white, line width=\nodewidthw] (H\m\n) circle [radius=\noderad] ;}; 
\foreach \x/\y in {0/0, 0/{2*cos(30)}, 0/{4*cos(30)}, 0/{6*cos(30)}} {\node[blue] at (\x,{\y}) {\large$0$};} 
\end{tikzpicture}}; 

\node at (1,0) {
\begin{tikzpicture}
\foreach \n/\a/\d in {1/0/cos(60), 2/90/cos(30), 3/180/cos(60), 4/270/cos(30)} 
{\coordinate (S1\n) at (\a:{\d}); \path (S1\n) ++(0,{2*cos(30)}) coordinate (S2\n); \path (S2\n) ++(0,{2*cos(30)}) coordinate (S3\n);} 
\foreach \m in {1,2,3} {\draw[line width=\edgewidth] (S\m1)--(S\m2)--(S\m3)--(S\m4)--(S\m1);}
\foreach \m/\n in {1/2,1/4, 2/2, 2/4, 3/2,3/4} {\filldraw [fill=black, line width=\nodewidthb] (S\m\n) circle [radius=\noderad] ;}; 
\foreach \m/\n in {1/1,1/3, 2/1, 2/3, 3/1,3/3} {\filldraw [fill=white, line width=\nodewidthw] (S\m\n) circle [radius=\noderad] ;}; 
\foreach \x/\y in {0/0, 0/{2*cos(30)}, 0/{4*cos(30)}} {\node[blue] at (\x,{\y}) {\large$1$};} 
\end{tikzpicture}}; 

\node at (1.5,0) {
\begin{tikzpicture}
\foreach \n/\a/\d in {1/0/cos(60), 2/90/cos(30), 3/180/cos(60), 4/270/cos(30)} 
{\coordinate (S1\n) at (\a:{\d}); \path (S1\n) ++(0,{2*cos(30)}) coordinate (S2\n); \path (S2\n) ++(0,{2*cos(30)}) coordinate (S3\n); \path (S3\n) ++(0,{2*cos(30)}) coordinate (S4\n);} 
\foreach \m in {1,2,3,4} {\draw[line width=\edgewidth] (S\m1)--(S\m2)--(S\m3)--(S\m4)--(S\m1);}
\foreach \m/\n in {1/1,1/3, 2/1, 2/3, 3/1,3/3, 4/1, 4/3} {\filldraw [fill=black, line width=\nodewidthb] (S\m\n) circle [radius=\noderad] ;}; 
\foreach \m/\n in {1/2,1/4, 2/2, 2/4, 3/2,3/4, 4/2, 4/4} {\filldraw [fill=white, line width=\nodewidthw] (S\m\n) circle [radius=\noderad] ;}; 
\foreach \x/\y in {0/0, 0/{2*cos(30)}, 0/{4*cos(30)}, 0/{6*cos(30)}} {\node[blue] at (\x,{\y}) {\large$2$};} 
\end{tikzpicture}}; 

\node at (2,0) {
\begin{tikzpicture}
\foreach \n/\a/\d in {1/0/cos(60), 2/90/cos(30), 3/180/cos(60), 4/270/cos(30)} 
{\coordinate (S1\n) at (\a:{\d}); \path (S1\n) ++(0,{2*cos(30)}) coordinate (S2\n); \path (S2\n) ++(0,{2*cos(30)}) coordinate (S3\n);} 
\foreach \m in {1,2,3} {\draw[line width=\edgewidth] (S\m1)--(S\m2)--(S\m3)--(S\m4)--(S\m1);}
\foreach \m/\n in {1/2,1/4, 2/2, 2/4, 3/2,3/4} {\filldraw [fill=black, line width=\nodewidthb] (S\m\n) circle [radius=\noderad] ;}; 
\foreach \m/\n in {1/1,1/3, 2/1, 2/3, 3/1,3/3} {\filldraw [fill=white, line width=\nodewidthw] (S\m\n) circle [radius=\noderad] ;}; 
\foreach \x/\y in {0/0, 0/{2*cos(30)}, 0/{4*cos(30)}} {\node[blue] at (\x,{\y}) {\large$3$};} 
\end{tikzpicture}}; 

\node at (2.5,0) {
\begin{tikzpicture}
\foreach \n/\a/\d in {1/0/cos(60), 2/90/cos(30), 3/180/cos(60), 4/270/cos(30)} 
{\coordinate (S1\n) at (\a:{\d}); \path (S1\n) ++(0,{2*cos(30)}) coordinate (S2\n); \path (S2\n) ++(0,{2*cos(30)}) coordinate (S3\n); \path (S3\n) ++(0,{2*cos(30)}) coordinate (S4\n);} 
\foreach \m in {1,2,3,4} {\draw[line width=\edgewidth] (S\m1)--(S\m2)--(S\m3)--(S\m4)--(S\m1);}
\foreach \m/\n in {1/1,1/3, 2/1, 2/3, 3/1,3/3, 4/1, 4/3} {\filldraw [fill=black, line width=\nodewidthb] (S\m\n) circle [radius=\noderad] ;}; 
\foreach \m/\n in {1/2,1/4, 2/2, 2/4, 3/2,3/4, 4/2, 4/4} {\filldraw [fill=white, line width=\nodewidthw] (S\m\n) circle [radius=\noderad] ;}; 
\foreach \x/\y in {0/0, 0/{2*cos(30)}, 0/{4*cos(30)}, 0/{6*cos(30)}} {\node[blue] at (\x,{\y}) {\large$4$};} 
\end{tikzpicture}}; 

\node at (3.5,0) {
\begin{tikzpicture}
\foreach \n/\a in {1/0, 2/60, 3/120, 4/180, 5/240, 6/300} 
{\coordinate (H1\n) at (\a:\boundaryrad); \path (H1\n) ++(0,{2*cos(30)}) coordinate (H2\n); \path (H2\n) ++(0,{2*cos(30)}) coordinate (H3\n); } 
\foreach \m in {1,2,3} {\draw[line width=\edgewidth] (H\m1)--(H\m2)--(H\m3)--(H\m4)--(H\m5)--(H\m6)--(H\m1);}

\path (H11) ++(0,-{2*cos(30)}) coordinate (H01); \path (H31) ++(0, {2*cos(30)}) coordinate (H41); 
\draw[line width=\edgewidth] (H16)--(H01); \draw[line width=\edgewidth] (H32)--(H41);
\foreach \m/\n in {1/1,1/3, 1/5, 2/1, 2/3, 2/5, 3/1, 3/3, 3/5} {\filldraw [fill=black, line width=\nodewidthb] (H\m\n) circle [radius=\noderad] ;}; 
\filldraw [fill=black, line width=\nodewidthb] (H01) circle [radius=\noderad] ; \filldraw [fill=black, line width=\nodewidthb] (H41) circle [radius=\noderad] ;
\foreach \m/\n in {1/2,1/4, 1/6, 2/2, 2/4, 2/6, 3/2, 3/4, 3/6} {\filldraw [fill=white, line width=\nodewidthw] (H\m\n) circle [radius=\noderad] ;}; 
\foreach \x/\y in {0/0, 0/{2*cos(30)}, 0/{4*cos(30)}} {\node[blue] at (\x,{\y}) {\large$0$};} 
\end{tikzpicture}}; 

\end{tikzpicture}}; 
\end{tikzpicture}}
\end{center}
\caption{The dimer model $\calD_{(25)}$, which is the mutation of $\calD_{(25)(34)}$ at face $3$}
\label{fig_dimer_mutation}
\end{figure}
\end{example}

\subsection{Triangulations giving projective crepant resolutions}\label{subsec_crepant}

A consistent dimer model $\calD_\perm$ also gives projective crepant resolutions of $\Spec\Rpq$, as moduli spaces of 
representations of the quiver associated to $\calD_\perm$ (see Theorem~\ref{thm_crepant_dimer}). 
More precisely, let $\calD_\perm$ be a consistent dimer model for some $\perm\in\fkS_n$ 
and $(Q_{\perm}, J_{\perm})$ be the associated quiver with relations. 
For a generic stability parameter $\theta\in\Theta(Q_{\perm})_\RR$, 
the moduli space $\calM_\theta(Q_\perm)\coloneqq \calM_\theta(Q_\perm, J_\perm, \barone)$ is a projective crepant resolution of $\Spec \Rpq$. 
Since $\calM_\theta(Q_\perm)$ is a smooth toric variety, it can be described by using a smooth toric fan. 
Namely, there is a smooth toric fan $\Sigma_\theta$ induced from a subdivision of the cone $\sigma_{p,q}$ \eqref{eq_cone_Rpq} 
such that the toric variety $X_{\Sigma_\theta}$ associated to $\Sigma_\theta$ is isomorphic to $\calM_\theta(Q_\perm)$ (see e.g., \cite[Chapter~11]{CLS}). 
In addition, we have an equivalence 
\[
\rmD^\rmb(\coh\,\calM_\theta(Q_\perm))\cong \rmD^\rmb(\mc\,\calP(Q_\perm, J_\perm)^{\mathrm{op}}) \cong\rmD^\rmb(\mc\End_{\Rpq}(M_\perm^*)),  
\]
see \eqref{derived_eq_tilting}. 

Since we have the trapezoid $\Pi(p,q)$ as the section of $\sigma_{p,q}$ by the hyperplane at height one, 
a subdivision of $\sigma_{p,q}$ induces a triangulation of $\Pi(p,q)$. 
We denote by $\Pi_\theta$ the triangulation of $\Pi=\Pi(p,q)$ induced from the smooth toric fan $\Sigma_\theta$. 
In the following, we will compare a triangulation $\Pi_\theta$ with a triangulation $\Delta$ of $\calA_{p,q}$ satisfying $\End_{\Rpq}(M_\Delta)\cong\End_{\Rpq}(M_\perm)$. 

\medskip

Let $Q_0=\{0,1,\dots, n-1\}$ be the set of vertices of $Q_\perm$. 
The space $\Theta(Q_\perm)_\RR\cong\RR^{n-1}$ has a wall-and-chamber structure. 
The chambers in $\Theta(Q_\perm)_\RR$ can be identified with the Weyl chambers of the root system of type $A_{n-1}$ 
(see \cite[Lemma 6.8]{Wem_MMP} and \cite[Corollary~6.13]{Nak_cAn}). 
Also, for any parameter $\theta$ contained in the same chamber $C\subset\Theta(Q_\perm)_\RR$, 
we have the same triangulation $\Pi_\theta$, and hence we denote it by $\Pi_C$. 
Then, we define the sign of $\Pi_C$ for each chamber $C\subset\Theta(Q_\perm)_\RR$. 
We draw the line $L$ from $(0, \frac{1}{2})$ to $(\frac{p+q}{2}, \frac{1}{2})$ passing through $\Pi$. 
Let $\{\Pi_{C,k}\}_{k=1}^n$ be the set of elementary triangles appearing in $\Pi_C$, 
where we fix the index $k$ so that the line $L$ passes through $\Pi_{C,k}$ first, then it passes through $\Pi_{C,k+1}$ for any $k=1, \dots, n-1$. 
Then, we define the \emph{sign} of $\Pi_{C,k}$ as 
\[
\sgn(\Pi_{C,k})=
\begin{cases}
+1 & (\text{a side of $\Pi_{C,k}$ is contained in the upper base of $\Pi(p,q)$}),\\
-1 & (\text{a side of $\Pi_{C,k}$ is contained in the lower base of $\Pi(p,q)$}), 
\end{cases}
\]
and let $\sgn(\Pi_{C})\coloneqq \big(\sgn(\Pi_{C,1}), \dots, \sgn(\Pi_{C,n})\big)$.

We consider a particular parameter $\theta^+=(\theta_i^+)_{i\in Q_0}\in\Theta(Q_\perm)_\RR$ satisfying 
$\theta_0^+<0$ and $\theta_i^+>0$ for any $0\neq i\in Q_0$. 
The parameter $\theta^+$ is called \emph{$0$-generated}, and is contained in the chamber $C^+\subset\Theta(Q_\perm)_\RR$ corresponding 
to the fundamental chamber of the root system of type $A_{n-1}$. 
Let $C^-\coloneqq -C^+$, which is the chamber in $\Theta(Q_\perm)_\RR$ reachable from $C^+$ by the action of the longest element $w_0\in\fkS_n$ (cf. \ \cite[1.8]{Hum_reflection}). 
We also consider the parameter $\theta^-\coloneqq -\theta^+\in C^-$. 

\begin{theorem}
\label{thm_compare_triang}
Let $\Delta$ be a normalized triangulation of $\calA_{p,q}$, and $\perm\in\fkS_n$ be a permutation satisfying $\sgn(\Delta)=(f_{\perm(1)}, \dots, f_{\perm(n)})$, 
in which we have the toric NCCR $\End_{\Rpq}(M_\Delta)\cong\End_{\Rpq}(M_\perm)$ of $\Rpq$ by Proposition~\ref{prop_isom_perm_Delta}. 
For parameters $\theta^\pm\in C^\pm\subset\Theta(Q_\perm)_\RR$ as above, we consider the moduli spaces $\calM_{\theta^\pm}(Q_\perm)$ and the associated smooth toric fans $\Sigma_{\theta^\pm}$. 
For the triangulations $\Pi_{C^\pm}$ of $\Pi=\Pi(p,q)$ induced from $\Sigma_{\theta^\pm}$, we have 
\[
\sgn(\Delta)=\sgn(\Pi_{C^-}), \quad \sgn(\Delta)^{\rm op}=\sgn(\Pi_{C^+})
\]
where we let $\sgn(\Delta)^{\rm op}\coloneqq(\sgn(\Delta_n), \dots, \sgn(\Delta_1))$. 
\end{theorem}

\begin{proof}
Let $\calD_\perm$ be the consistent dimer model obtained from $\perm\in\fkS_n$ as in Subsection~\ref{dimer_from_Sn}. 
By construction, there are zigzag paths $z_1, \dots, z_n$ of $\calD_\perm$ such that the slope $[z_k]$ is either $(0,1)$ or $(0,-1)$ $(k=1, \dots, n)$. 
Also, we have $p=\#\{k \mid [z_k]=(0,1)\}$ and $q=\#\{k \mid [z_k]=(0,-1)\}$. 
We define the sign of these zigzag paths as $\sgn(z_k)=\pm 1$ if $[z_k]=(0,\pm 1)$. 
Here, for $k=1, \dots, n$, we suppose that the zigzag path $z_k$ consists of the edges shared by the faces labeled by $k-1$ and $k$ $\pmod n$. 
The following figure shows that if $k\in Q_0$ labels $S^\pm$ (resp. $H^\pm$), then $[z_k]=(0,\pm 1)$ (resp. $[z_k]=(0,\pm 1)$). 
\begin{center}
\scalebox{0.7}{
\begin{tikzpicture}
\newcommand{\edgewidth}{0.035cm} 
\newcommand{\boundaryrad}{1cm} 
\newcommand{\noderad}{0.1cm} 
\newcommand{\nodewidthw}{0.035cm} 
\newcommand{\nodewidthb}{0.025cm} 
\newcommand{\zigzagwidth}{0.1cm} 
\newcommand{\zigzagcolor}{red} 

\node at (0,0) {
\begin{tikzpicture}
\foreach \n/\a/\d in {1/0/cos(60), 2/90/cos(30), 3/180/cos(60), 4/270/cos(30)} 
{\coordinate (S1\n) at (\a:{\d}); \path (S1\n) ++(0,{2*cos(30)}) coordinate (S2\n); \path (S2\n) ++(0,{2*cos(30)}) coordinate (S3\n);} 
\foreach \m in {1,2,3} {\draw[line width=\edgewidth] (S\m1)--(S\m2)--(S\m3)--(S\m4)--(S\m1);}
\foreach \m/\n in {1/2,1/4, 2/2, 2/4, 3/2,3/4} {\filldraw [fill=white, line width=\nodewidthw] (S\m\n) circle [radius=\noderad] ;}; 
\foreach \m/\n in {1/1,1/3, 2/1, 2/3, 3/1,3/3} {\filldraw [fill=black, line width=\nodewidthb] (S\m\n) circle [radius=\noderad] ;}; 
\node at (0,0) {$k$}; \node at (0,{2*cos(30)}) {$k$}; \node at (0,{4*cos(30)}) {$k$}; 
\draw[->, line width=\zigzagwidth, rounded corners, color=\zigzagcolor] (S14)--(S13)--(S24)--(S23)--(S34)--(S33)--(S32); 
\node[red] at (-0.85,{4*cos(30)}) {\Large $z_k$}; 

\node at (-1.2,{2*cos(30)}) {\Large$S^+$\,:}; 
\draw[line width=\edgewidth, dotted] (0,-1.1)--(0,-1.5); \draw[line width=\edgewidth, dotted] (0,{4*cos(30)+1.1})--(0,{4*cos(30)+1.5}); 
\end{tikzpicture}}; 

\node at (5,0) {
\begin{tikzpicture}
\foreach \n/\a/\d in {1/0/cos(60), 2/90/cos(30), 3/180/cos(60), 4/270/cos(30)} 
{\coordinate (S1\n) at (\a:{\d}); \path (S1\n) ++(0,{2*cos(30)}) coordinate (S2\n); \path (S2\n) ++(0,{2*cos(30)}) coordinate (S3\n);} 
\foreach \m in {1,2,3} {\draw[line width=\edgewidth] (S\m1)--(S\m2)--(S\m3)--(S\m4)--(S\m1);}
\foreach \m/\n in {1/2,1/4, 2/2, 2/4, 3/2,3/4} {\filldraw [fill=black, line width=\nodewidthb] (S\m\n) circle [radius=\noderad] ;}; 
\foreach \m/\n in {1/1,1/3, 2/1, 2/3, 3/1,3/3} {\filldraw [fill=white, line width=\nodewidthw] (S\m\n) circle [radius=\noderad] ;}; 
\node at (0,0) {$k$}; \node at (0,{2*cos(30)}) {$k$}; \node at (0,{4*cos(30)}) {$k$}; 
\draw[<-, line width=\zigzagwidth, rounded corners, color=\zigzagcolor] (S14)--(S13)--(S24)--(S23)--(S34)--(S33)--(S32); 
\node[red] at (-0.85,0) {\Large $z_k$}; 

\node at (-1.2,{2*cos(30)}) {\Large$S^-$\,:}; 
\draw[line width=\edgewidth, dotted] (0,-1.1)--(0,-1.5); \draw[line width=\edgewidth, dotted] (0,{4*cos(30)+1.1})--(0,{4*cos(30)+1.5}); 
\end{tikzpicture}}; 

\node at (10,0) {
\begin{tikzpicture}
\foreach \n/\a in {1/0, 2/60, 3/120, 4/180, 5/240, 6/300} 
{\coordinate (H1\n) at (\a:\boundaryrad); \path (H1\n) ++(0,{2*cos(30)}) coordinate (H2\n); \path (H2\n) ++(0,{2*cos(30)}) coordinate (H3\n); } 
\foreach \m in {1,2,3} {\draw[line width=\edgewidth] (H\m1)--(H\m2)--(H\m3)--(H\m4)--(H\m5)--(H\m6)--(H\m1);}
\foreach \m/\n in {1/1,1/3, 1/5, 2/1, 2/3, 2/5, 3/1, 3/3, 3/5} {\filldraw [fill=white, line width=\nodewidthw] (H\m\n) circle [radius=\noderad] ;}; 
\foreach \m/\n in {1/2,1/4, 1/6, 2/2, 2/4, 2/6, 3/2, 3/4, 3/6} {\filldraw [fill=black, line width=\nodewidthb] (H\m\n) circle [radius=\noderad] ;}; 
\node at (0,0) {$k$}; \node at (0,{2*cos(30)}) {$k$}; \node at (0,{4*cos(30)}) {$k$}; 
\draw[->, line width=\zigzagwidth, rounded corners, color=\zigzagcolor] (H15)--(H14)--(H25)--(H24)--(H35)--(H34)--(H33); 
\node[red] at (-1.35,{4*cos(30)}) {\Large $z_k$}; 

\node at (-1.7,{2*cos(30)}) {\Large$H^+$\,:}; 
\draw[line width=\edgewidth, dotted] (0,-1.1)--(0,-1.5); \draw[line width=\edgewidth, dotted] (0,{4*cos(30)+1.1})--(0,{4*cos(30)+1.5}); 
\end{tikzpicture}}; 

\node at (15,0) {
\begin{tikzpicture}
\foreach \n/\a in {1/0, 2/60, 3/120, 4/180, 5/240, 6/300} 
{\coordinate (H1\n) at (\a:\boundaryrad); \path (H1\n) ++(0,{2*cos(30)}) coordinate (H2\n); \path (H2\n) ++(0,{2*cos(30)}) coordinate (H3\n); } 
\foreach \m in {1,2,3} {\draw[line width=\edgewidth] (H\m1)--(H\m2)--(H\m3)--(H\m4)--(H\m5)--(H\m6)--(H\m1);}
\foreach \m/\n in {1/1,1/3, 1/5, 2/1, 2/3, 2/5, 3/1, 3/3, 3/5} {\filldraw [fill=black, line width=\nodewidthb] (H\m\n) circle [radius=\noderad] ;}; 
\foreach \m/\n in {1/2,1/4, 1/6, 2/2, 2/4, 2/6, 3/2, 3/4, 3/6} {\filldraw [fill=white, line width=\nodewidthw] (H\m\n) circle [radius=\noderad] ;}; 
\node at (0,0) {$k$}; \node at (0,{2*cos(30)}) {$k$}; \node at (0,{4*cos(30)}) {$k$}; 
\draw[<-, line width=\zigzagwidth, rounded corners, color=\zigzagcolor] (H15)--(H14)--(H25)--(H24)--(H35)--(H34)--(H33); 
\node[red] at (-1.35,0) {\Large $z_k$}; 

\node at (-1.7,{2*cos(30)}) {\Large$H^-$\,:}; 
\draw[line width=\edgewidth, dotted] (0,-1.1)--(0,-1.5); \draw[line width=\edgewidth, dotted] (0,{4*cos(30)+1.1})--(0,{4*cos(30)+1.5}); 
\end{tikzpicture}}; 
\end{tikzpicture}}
\end{center}
This observation shows that 
\[
(\sgn(z_1), \dots , \sgn(z_n))=(f_{\perm(1)}, \dots, f_{\perm(n)})=\sgn(\Delta). 
\]
By \cite[Corollary~6.13]{Nak_cAn}, there exists a one-to-one correspondence between 
the set of chambers in $\Theta(Q_\perm)_\RR$ and the set of permutations of zigzag paths $z_1, \dots, z_n$. 
By \cite[Theorem~6.11]{Nak_cAn}, the chamber corresponding to the sequence $(z_1, \dots, z_n)$ is $C^-$, 
which means $(\sgn(z_1), \dots , \sgn(z_n))=\sgn(\Pi_{C-})$. Thus, we have $\sgn(\Delta)=\sgn(\Pi_{C^-})$. 
Also, the chamber corresponding to the sequence $(z_n, \dots, z_1)$ is $C^+$; 
thus we have $\sgn(\Delta)^{\rm op}=\sgn(\Pi_{C^+})$. 
\end{proof}

\medskip
\begin{example}
We consider the triangulation of $\calA_{2,3}$ given in Figure~\ref{fig_annulus_23}, 
which has the sign $\sgn(\Delta)=(-1,+1,+1,-1,-1)$. 
As we saw in Example~\ref{ex_sign_delta_perm}, if we take the permutation $\perm=(25)(34)\in\fkS_5$, then 
we have the toric NCCR $\End_{R_{2,3}}(M_\Delta)\cong\End_{R_{2,3}}(M_\perm)$ of $R_{2,3}$. 
This NCCR can be described as the Jacobian algebra $\calP(Q_\perm, J_\perm)$ associated to the dimer model $\calD_\perm$ 
shown in Figure~\ref{ex_dimer1_basic} (or Figure~\ref{fig_dimer_initial}). 
Then we consider the space of stability parameters: 
\[
\Theta(Q_\perm)_\RR=\{\theta=(\theta_i)\in \RR^5 \mid \theta_0+\theta_1+\theta_2+\theta_3+\theta_4=0\}, 
\]
and typical chambers 
\[
C^+=\{\theta\in\Theta(Q_\perm)_\RR \mid \theta_i>0 \ (i=1, 2, 3, 4) \}
\]
and $C^-=-C^+$. Taking parameters $\theta^+\in C^+$ and $\theta^-\in C^-$, we have the moduli spaces $\calM_{\theta^+}(Q_\perm)$ and $\calM_{\theta^-}(Q_\perm)$, respectively. 
These moduli spaces are projective crepant resolutions of $\Spec R_{2,3}$, and they can be described as smooth varieties. 
Let $\Pi_{C^\pm}$ be the triangulations of $\Pi=\Pi(2,3)$ induced from 
the toric fans $\Sigma_{\theta^\pm}$ giving rise to the moduli spaces $\calM_{\theta^\pm}(Q_\perm)$. 
Then, by Theorem~\ref{thm_compare_triang}, we have 
\[
\sgn(\Pi_{C^+})=(-1,-1,+1, +1,-1), \quad \sgn(\Pi_{C^-})=(-1,+1,+1,-1,-1), 
\]
which means they take the following forms as in Figure~\ref{fig_sgn_triangulation}.

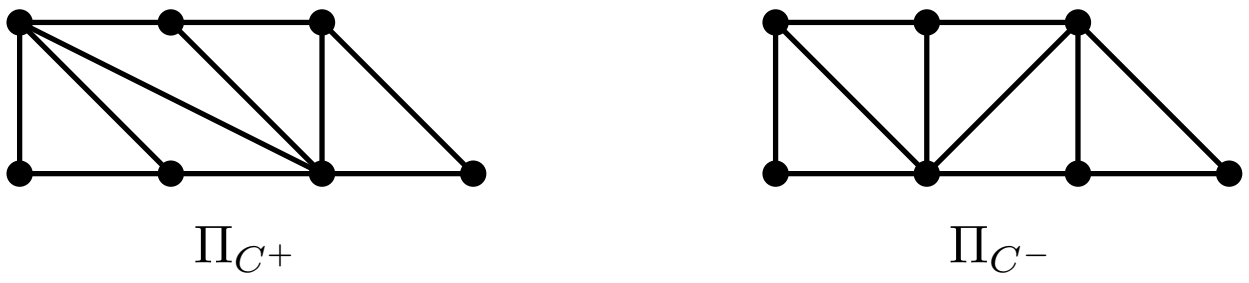
\begin{figure}[H]
\begin{center}
\scalebox{1}{
\begin{tikzpicture}
\newcommand{\edgewidth}{0.035cm} 
\newcommand{\noderad}{0.08} 

\node at (0,0){
\begin{tikzpicture}
\foreach \n/\a/\b in {00/0/0,10/1/0,01/0/1,11/1/1,20/2/0,21/2/1,30/3/0} {
\coordinate (V\n) at (\a,\b); };
\draw [line width=\edgewidth] (V00)--(V30)--(V21)--(V01)--(V00) ; 
\foreach \s/\t in {10/01,20/01,20/11,20/21} {\draw [line width=\edgewidth] (V\s)--(V\t) ;}; 
\foreach \n in {00,10,01,11,20,21,30}{
\draw [fill=black] (V\n) circle [radius=\noderad] ; };
\end{tikzpicture}}; 

\node at (5,0){
\begin{tikzpicture}
\foreach \n/\a/\b in {00/0/0,10/1/0,01/0/1,11/1/1,20/2/0,21/2/1,30/3/0} {
\coordinate (V\n) at (\a,\b); };
\draw [line width=\edgewidth] (V00)--(V30)--(V21)--(V01)--(V00) ; 
\foreach \s/\t in {10/01,10/11,10/21,20/21} {\draw [line width=\edgewidth] (V\s)--(V\t) ;}; 
\foreach \n in {00,10,01,11,20,21,30}{
\draw [fill=black] (V\n) circle [radius=\noderad] ; };
\end{tikzpicture}}; 

\node at (0, -1) {$\Pi_{C^+}$}; \node at (5, -1) {$\Pi_{C^-}$}; 
\end{tikzpicture}}
\end{center}
\caption{The triangulations $\Pi_{C^\pm}$ of $\Pi=\Pi(2,3)$}
\label{fig_sgn_triangulation}
\end{figure}
\end{example}
\medskip

\begin{remark}
We have considered the moduli spaces and triangulations of $\Pi$ associated with the chambers $C^\pm$. 
Those associated with other chambers can be determined either by applying GIT tracking to $\End_{\Rpq}(M_\perm)$ as in \cite[Section~5]{Wem_MMP} 
or by using the combinatorics of zigzag paths in $\calD_\perm$ as in \cite[Theorems~1.1 and 1.3]{Nak_cAn}. 
\end{remark}
\medskip

\appendix
\section{\bf NCCRs arising from consistent dimer models}
\label{appendix_dimer}

In this appendix, we review some materials concerning dimer models, which were originally introduced in theoretical physics (e.g., \cite{FHK,fra_etal_gauge,HV}). 
In particular, we see how to construct an NCCR of a three-dimensional Gorenstein toric singularity from a consistent dimer model.

\subsection{Toric rings associated to dimer models and their NCCRs}
\label{subsec_app_toric}

We keep the notation used in Subsection~\ref{dimer_from_Sn}.

\begin{definition}
\label{def_pm}
A \emph{perfect matching} (or \emph{dimer configuration}) of a dimer model $\calD$ is a subset $P$ of $\calD_1$ such that 
for any node $n\in\calD_0$ there is a unique edge in $P$ containing $n$ as an endpoint. 
For a perfect matching $P$ of $\calD$, we call the subset of $Q_1$ obtained as its dual a \emph{perfect matching} of $Q_\calD$, 
which is denoted by the same letter $P$ by abuse of notation. 
\end{definition}

Note that a dimer model does not necessarily have a perfect matching. 
If a dimer model is consistent, then it has a perfect matching and every edge is contained in at least one perfect matching (see e.g., \cite[Proposition~8.1]{IU_special}). 

Let $Q_\calD=(Q_0,Q_1)$ be the quiver dual to a dimer model $\calD$. 
For a perfect matching $P$ of $Q_\calD$, we define the degree $d_{P}$ on each arrow $a\in Q_1$ as 
\begin{equation}
\label{degree_pm}
d_{P}(a)=\begin{cases}
1 \quad\text{if $a\in P$}, \\ 
0 \quad\text{otherwise.}
\end{cases}
\end{equation}
Extending this degree function $d_P$ to a path $\pth=a_1\cdots a_r$, we define $d_P(\pth)=\sum_{i=1}^rd_P(a_i)$. 
This gives a grading on the Jacobian algebra $\calP(Q_\calD, J_\calD)$. 

\begin{example}
\label{ex_PM_corner}
We consider the consistent dimer model $\calD$ in Figure~\ref{ex_dimer1_basic}. 
The following figures show some perfect matchings of $\calD$, where the edges colored red are the ones contained in a perfect matching. 

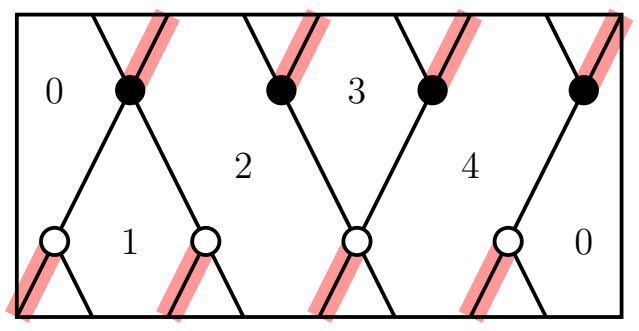
\begin{center}
\scalebox{0.5}{
\begin{tikzpicture}
\newcommand{\noderad}{0.18cm} 
\newcommand{\edgewidth}{0.05cm} 
\newcommand{\nodewidthw}{0.05cm} 
\newcommand{\nodewidthb}{0.04cm} 
\newcommand{\pmwidth}{0.35cm} 
\newcommand{\pmcolor}{red!40} 

\node at (0, -2.7) {\Huge $P_0$}; \node at (11, -2.7) {\Huge $P_1$}; 
\node at (0, -8.7) {\Huge $P_2$}; \node at (11, -8.7) {\Huge $P_3$}; 

\foreach \n/\a/\b in {1/1.5/3, 2/3.5/3, 3/5.5/3, 4/7.5/3} {\coordinate (B\n) at (\a,\b);} 
\foreach \n/\a/\b in {1/0.5/1,2/2.5/1, 3/4.5/1, 4/6.5/1} {\coordinate (W\n) at (\a,\b);} 

\node at (0,0){
\begin{tikzpicture}
\draw[line width=\pmwidth, \pmcolor] (W1)--(0,0); \draw[line width=\pmwidth, \pmcolor] (W2)--(2,0); 
\draw[line width=\pmwidth, \pmcolor] (W3)--(4,0); \draw[line width=\pmwidth, \pmcolor] (W4)--(6,0); 
\draw[line width=\pmwidth, \pmcolor] (2,4)--(B1); \draw[line width=\pmwidth, \pmcolor] (4,4)--(B2); 
\draw[line width=\pmwidth, \pmcolor] (6,4)--(B3); \draw[line width=\pmwidth, \pmcolor] (8,4)--(B4); 
\basicdimerA
\node (V0) at (0.5,3) {\LARGE$0$}; \node (V1) at (1.5,1) {\LARGE$1$}; 
\node (V2) at (3,2) {\LARGE$2$}; \node (V3) at (4.5,3) {\LARGE$3$}; \node (V4) at (6,2) {\LARGE$4$}; \node (V0+) at (7.5,1) {\LARGE$0$}; 
\end{tikzpicture}};

\node at (11,0)
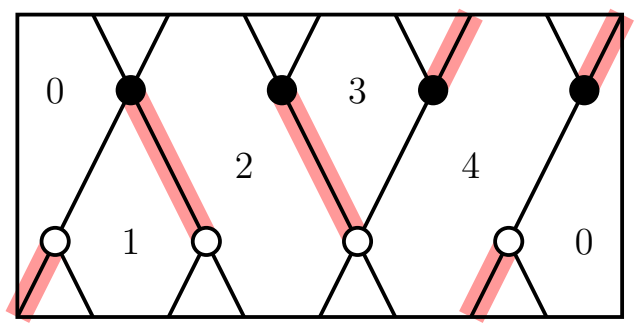
{
\begin{tikzpicture}
\foreach \w/\b in {2/1,3/2} {\draw[line width=\pmwidth, \pmcolor] (W\w)--(B\b); }; 
\draw[line width=\pmwidth, \pmcolor] (W1)--(0,0); \draw[line width=\pmwidth, \pmcolor] (B4)--(8,4); 
\draw[line width=\pmwidth, \pmcolor] (W4)--(6,0); \draw[line width=\pmwidth, \pmcolor] (B3)--(6,4); 
\basicdimerA
\node (V0) at (0.5,3) {\LARGE$0$}; \node (V1) at (1.5,1) {\LARGE$1$}; 
\node (V2) at (3,2) {\LARGE$2$}; \node (V3) at (4.5,3) {\LARGE$3$}; \node (V4) at (6,2) {\LARGE$4$}; \node (V0+) at (7.5,1) {\LARGE$0$}; 
\end{tikzpicture}};

\node at (0,-6)
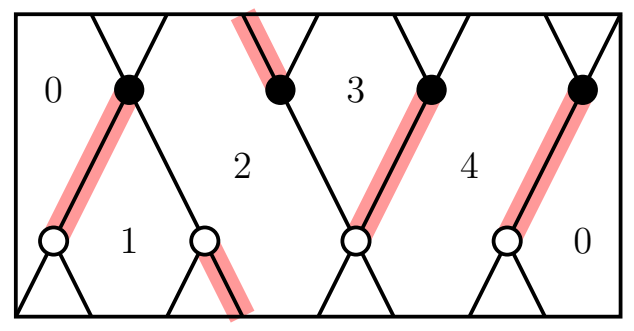
{
\begin{tikzpicture}
\foreach \w/\b in {1/1,3/3,4/4} {\draw[line width=\pmwidth, \pmcolor] (W\w)--(B\b); }; 
\draw[line width=\pmwidth, \pmcolor] (W2)--(3,0); \draw[line width=\pmwidth, \pmcolor] (3,4)--(B2); 
\basicdimerA
\node (V0) at (0.5,3) {\LARGE$0$}; \node (V1) at (1.5,1) {\LARGE$1$}; 
\node (V2) at (3,2) {\LARGE$2$}; \node (V3) at (4.5,3) {\LARGE$3$}; \node (V4) at (6,2) {\LARGE$4$}; \node (V0+) at (7.5,1) {\LARGE$0$}; 
\end{tikzpicture}};

\node at (11,-6)
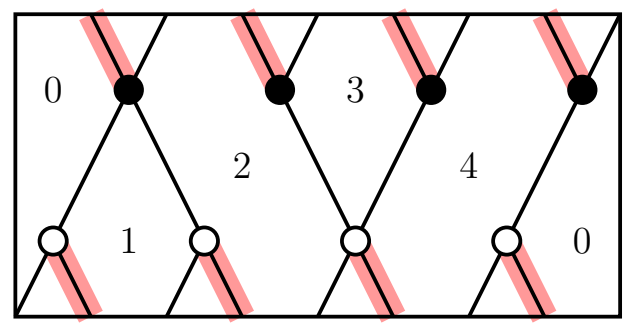
{
\begin{tikzpicture}
\draw[line width=\pmwidth, \pmcolor] (W1)--(1,0); \draw[line width=\pmwidth, \pmcolor] (W2)--(3,0); 
\draw[line width=\pmwidth, \pmcolor] (W3)--(5,0); \draw[line width=\pmwidth, \pmcolor] (W4)--(7,0); 
\draw[line width=\pmwidth, \pmcolor] (1,4)--(B1); \draw[line width=\pmwidth, \pmcolor] (3,4)--(B2); 
\draw[line width=\pmwidth, \pmcolor] (5,4)--(B3); \draw[line width=\pmwidth, \pmcolor] (7,4)--(B4); 
\basicdimerA
\node (V0) at (0.5,3) {\LARGE$0$}; \node (V1) at (1.5,1) {\LARGE$1$}; 
\node (V2) at (3,2) {\LARGE$2$}; \node (V3) at (4.5,3) {\LARGE$3$}; \node (V4) at (6,2) {\LARGE$4$}; \node (V0+) at (7.5,1) {\LARGE$0$}; 
\end{tikzpicture}};

\end{tikzpicture}}
\end{center}
\end{example}

We next define the perfect matching polygon following \cite[Section~5]{IU_special}. 
We fix a perfect matching $P_\sfo$, and will call $P_\sfo$ the \emph{reference perfect matching}. 
We consider the universal cover of $\calD$ via $\RR^2\to \TT$, 
and consider the connected components of $\RR^2$ divided by $P\cup P_\sfo$ for any perfect matching $P$. 
Then, we consider the \emph{height function} $\sfh_{P, P_\sfo}$, which is a locally constant function on $\RR^2{\setminus}(P\cup P_\sfo)$, 
defined as follows. 
We first choose a connected component of $\RR^2{\setminus}(P\cup P_\sfo)$, and define the value of $\sfh_{P, P_\sfo}$ as $0$. 
Then, this function increases by $1$ when we cross 
\begin{itemize}
\item[-] an edge $e\in\sfP$ with the white node on the right, or 
\item[-] an edge $e\in\sfP_\sfo$ with the black node on the right, 
\end{itemize}
and decreases by $1$ 
when we cross
\begin{itemize}
\item[-] an edge $e\in\sfP$ with the black node on the right, or 
\item[-] an edge $e\in\sfP_\sfo$ with the white node on the right. 
\end{itemize}
This function is determined up to a choice of a connected component of value $0$. 

Then, we take a point $\pt\in\RR^2{\setminus}(P\cup P_\sfo)$, and define the \emph{height change} 
\[h(P, P_\sfo)=(h_x(P, P_\sfo),h_y(P, P_\sfo))\in\ZZ^2\]
of $P$ with respect to $P_\sfo$ as the differences of the height function: 
\begin{align*}
&h_x(P, P_\sfo)=\sfh_{P, P_\sfo}(\pt+(1,0))-\sfh_{P, P_\sfo}(\pt), \\
&h_y(P, P_\sfo)=\sfh_{P, P_\sfo}(\pt+(0,1))-\sfh_{P, P_\sfo}(\pt), 
\end{align*}
which does not depend on the choice of $\pt\in\RR^2{\setminus}(P\cup P_\sfo)$. 
We then consider the height change $h(P, P^\prime)$ for any pair of perfect matchings $P, P^\prime$, 
but since we have 
\begin{equation}
\label{relation_height}
h(P, P^\prime)=h(P, P_\sfo)-h(P^\prime, P_\sfo), 
\end{equation}
it is enough to consider height changes with respect to the reference perfect matching $P_\sfo$. 
Then, we consider the lattice polygon $\Pi_\calD$ defined as the convex hull of lattice points obtained as height changes: 
\begin{equation}\label{def_PMpolygon}
\Pi_\calD\coloneqq \text{\rm conv}\{h(P, P_\sfo)\in\ZZ^2 \mid P \text{ is a perfect matching of $\calD$}\}\subset\RR^2.
\end{equation}
The polygon $\Pi_\calD$ is said to be the \emph{perfect matching $($PM$)$ polygon} (or \emph{characteristic polygon}) of $\calD$. 

The description of height changes depends on the choice of the coordinate system fixed in $\TT$, 
that is, the choice of a fundamental domain. 
A change of a coordinate system induces a $\GL(2,\ZZ)$-action on the PM polygon. 
Also, we remark that the description of the polygon $\Pi_\calD$ depends on the choice of a reference perfect matching, 
but it is determined up to translations.

\medskip 

We then construct a three-dimensional Gorenstein toric ring from a consistent dimer model. 
For the PM polygon $\Pi=\Pi_\calD$, we then consider the cone $\sigma_\Pi=\mathrm{Cone}\{\Pi\times \{1\}\}\subset \RR^3$, 
which is the cone whose section on the hyperplane at height one is $\Pi$. 
Using the cone $\sigma_\Pi$, we define the \emph{toric ring $($toric singularity$)$ $R_\calD$ associated to $\calD$} as 
\begin{equation}\label{eq_toric_dimer}
R_\calD\coloneqq \CC[\sigma_\Pi^\vee\cap\ZZ^3]=\CC[t_1^{a_1}t_2^{a_2} t_3^{a_3}\mid (a_1,a_2,a_3)\in\sigma_\Pi^\vee\cap\ZZ^3], 
\end{equation}
where $\sigma_\Pi^\vee$ is the dual cone of $\sigma_\Pi$. By construction, $R_\calD$ is Gorenstein in dimension three. 
Note that $\GL(2,\ZZ)$ transformations and parallel translations of $\Pi_\calD$ do not change the associated toric ring up to isomorphism; 
thus, the toric ring $R_\calD$ does not depend on choices of a fundamental domain of $\TT$ and the reference perfect matching $P_\sfo$. 
A consistent dimer model $\calD$ gives rise to an NCCR of $R_\calD$ in the following sense. 

\begin{theorem}[{\cite{Bro_dimer,IU_special}}]\label{thm_dimer_NCCR}
The Jacobian algebra $\calP(Q_\calD, J_\calD)$ of a consistent dimer model $\calD$ is an NCCR of the center $\rmZ(\calP(Q_\calD, J_\calD))$, and this center is isomorphic to the three-dimensional Gorenstein toric ring $R_\calD$. 
\end{theorem}

It is also known that any three-dimensional Gorenstein toric ring $R$ can be obtained from a consistent dimer model, 
that is, there exists a consistent dimer model $\calD$ such that $R\cong R_\calD$ (see e.g., \cite{Gul,IU_special}). 
Note that such a consistent dimer model is not unique in general. 
Thus, we can see that any three-dimensional Gorenstein toric ring admits an NCCR arising from a consistent dimer model. 

Since the Jacobian algebra $\calP(Q_\calD, J_\calD)$ is an NCCR of $R_\calD$, there exists a non-zero reflexive $R_\calD$-module $M$ 
such that $\calP(Q_\calD, J_\calD)\cong \End_{R_\calD}(M)$. 
We next review how to construct the module $M$ from a consistent dimer model (see Theorem~\ref{module_NCCR}). 
For this purpose, we introduce some classes of perfect matchings. 

\begin{definition}\label{def_corner_pm}
Fix a perfect matching $P_\sfo$ of a dimer model $\calD$ as the reference one. We say that a perfect matching $P$ is 
\begin{itemize}
\item a \emph{corner} perfect matching if $h(P, P_\sfo)$ lies on a vertex of $\Pi_\calD$, 
\item a \emph{boundary} perfect matching if $h(P, P_\sfo)$ lies on the boundary of $\Pi_\calD$
(in particular, corner perfect matchings are boundary perfect matchings), 
\item an \emph{internal} perfect matching if $h(P, P_\sfo)$ lies on an interior lattice point of $\Pi_\calD$. 
\end{itemize}
\end{definition}

Remark that corner, boundary, and internal perfect matchings do not depend on a choice of the reference perfect matching, 
since we have $h(P_i, P_j)=h(P_i, P_k)-h(P_j, P_k)$ for perfect matchings $P_i, P_j, P_k$. 
If a dimer model is consistent, then it is known that there is a unique corner perfect matching corresponding to each vertex of $\Pi_\calD$ (see e.g., \cite[Corollary~4.27]{Bro_dimer}, \cite[Proposition~9.2]{IU_special}). 
We give a cyclic order to corner perfect matchings along the corresponding vertices of $\Pi_\calD$ in the counterclockwise direction, and 
we say that two corner perfect matchings are \emph{adjacent} if they are adjacent with respect to this cyclic order. 

Let $P_1, \dots, P_n$ be the corner perfect matchings of a consistent dimer model $\calD$ ordered in the counterclockwise direction. 
The vertices of the PM polygon $\Pi_\calD$ correspond to the rays of the cone $\sigma_\Pi$; 
thus, we can consider the prime divisor $D_i$ on $\Spec R_\calD$ corresponding to the corner perfect matching $P_i$ ($i=1, \dots, n$). 
We denote by $T(D)$ the divisorial ideal of $R_\calD$ (a rank one reflexive $R_\calD$-module) corresponding to a Weil divisor $D$. 
For $i, j\in Q_0$, let $\pth_{ij}$ be a path from $i$ to $j$ in $Q_\calD$. 
We define the divisorial ideal $T_{\pth_{ij}}$ of $R_\calD$ associated to $\pth_{ij}$ as 
\[
T_{\pth_{ij}}\coloneqq T(d_{P_1}(\pth_{ij})\,D_1+\cdots+d_{P_n}(\pth_{ij})\, D_n), 
\]
where $d_{P_i}$ is the degree function defined in \eqref{degree_pm}. 
It is known that $T_{\pth_{ij}}$ only depends on the starting point $i$ and the ending point $j$ up to isomorphism, and hence we simply denote it by $T_{ij}$. 

\begin{theorem}[{\cite[Theorem~6.6]{Boc_toricNCCR}}] 
\label{module_NCCR}
Suppose that $\calP(Q_\calD, J_\calD)$ is the Jacobian algebra associated to a consistent dimer model $\calD$. 
Fix a vertex $i\in Q_0$. Then we have that 
\[
\calP(Q_\calD, J_\calD)\cong\End_{R_\calD}\big(\bigoplus_{j\in Q_0}T_{ij}\big). 
\]
In particular, $\calP(Q_\calD, J_\calD)$ is a toric NCCR of $R_\calD$. 
\end{theorem}

Furthermore, we have the following. 

\begin{theorem}[{\cite[Theorem~7.7]{Boc_CY_WQP}}]\label{anytoricNCCR_fromdimer}
Any toric NCCR of a three-dimensional Gorenstein toric ring can be obtained from a consistent dimer model as its Jacobian algebra. 
\end{theorem}

\subsection{Zigzag paths and corner perfect matchings}
\label{subsec_app_zigzag}

From the results in the previous subsection, we should understand the corner perfect matchings of $\calD$ to obtain modules giving NCCRs of $R_\calD$. 
We then explain that corner perfect matchings can be determined by zigzag paths. 

\begin{definition}
\label{def_zigzag}
A path on a dimer model is said to be a \emph{zigzag path} if it makes a maximum turn to the right on a black node 
and a maximum turn to the left on a white node. 
We say that an edge comprising a zigzag path $z$ is a \emph{zig} (resp. \emph{zag}) of $z$ if it is directed from white to black (resp. black to white) along $z$. 
We denote the set of zigs (resp. zags) appearing in a zigzag path $z$ by $\Zig(z)$ (resp. $\Zag(z)$). 
\end{definition}

\begin{figure}[H]
\begin{center}
\scalebox{0.5}{
\begin{tikzpicture}
\newcommand{\noderad}{0.18cm} 
\newcommand{\edgewidth}{0.05cm} 
\newcommand{\nodewidthw}{0.05cm} 
\newcommand{\nodewidthb}{0.04cm} 
\newcommand{\zigzagwidth}{0.15cm} 
\newcommand{\zigzagcolor}{red} 

\node at (0,0){
\begin{tikzpicture}
\basicdimerA
\draw[->, line width=\zigzagwidth, rounded corners, color=\zigzagcolor] (2,0)--(W2)--(B1)--(2,4); 
\draw[->, line width=\zigzagwidth, rounded corners, color=\zigzagcolor] (4,0)--(W3)--(B2)--(4,4); 
\node (V0) at (0.5,3) {\LARGE$0$}; \node (V1) at (1.5,1) {\LARGE$1$}; 
\node (V2) at (3,2) {\LARGE$2$}; \node (V3) at (4.5,3) {\LARGE$3$}; \node (V4) at (6,2) {\LARGE$4$}; \node (V0+) at (7.5,1) {\LARGE$0$}; 
\end{tikzpicture}};

\node at (11,0){
\begin{tikzpicture}
\basicdimerA
\draw[->, line width=\zigzagwidth, rounded corners, color=\zigzagcolor] (0,0)--(W1)--(B1)--(W2)--(3,0); 
\draw[->, line width=\zigzagwidth, rounded corners, color=\zigzagcolor] (3,4)--(B2)--(W3)--(B3)--(6,4); 
\draw[->, line width=\zigzagwidth, rounded corners, color=\zigzagcolor] (6,0)--(8,4); 
\node (V0) at (0.5,3) {\LARGE$0$}; \node (V1) at (1.5,1) {\LARGE$1$}; 
\node (V2) at (3,2) {\LARGE$2$}; \node (V3) at (4.5,3) {\LARGE$3$}; \node (V4) at (6,2) {\LARGE$4$}; \node (V0+) at (7.5,1) {\LARGE$0$}; 
\end{tikzpicture}};

\node at (0,-5.5){
\begin{tikzpicture}
\basicdimerA
\draw[->, line width=\zigzagwidth, rounded corners, color=\zigzagcolor] (1,4)--(B1)--(W1)--(1,0); 
\draw[->, line width=\zigzagwidth, rounded corners, color=\zigzagcolor] (5,4)--(B3)--(W3)--(5,0); 
\draw[->, line width=\zigzagwidth, rounded corners, color=\zigzagcolor] (7,4)--(B4)--(W4)--(7,0); 
\node (V0) at (0.5,3) {\LARGE$0$}; \node (V1) at (1.5,1) {\LARGE$1$}; 
\node (V2) at (3,2) {\LARGE$2$}; \node (V3) at (4.5,3) {\LARGE$3$}; \node (V4) at (6,2) {\LARGE$4$}; \node (V0+) at (7.5,1) {\LARGE$0$}; 
\end{tikzpicture}};

\node at (10.82,-5.5){
\begin{tikzpicture}
\basicdimerA
\draw[->, line width=\zigzagwidth, rounded corners, color=\zigzagcolor] (8,4)--(B4)--(7,4); 
\draw[->, line width=\zigzagwidth, rounded corners, color=\zigzagcolor] (6,4)--(B3)--(5,4); 
\draw[->, line width=\zigzagwidth, rounded corners, color=\zigzagcolor] (4,4)--(B2)--(3,4); 
\draw[->, line width=\zigzagwidth, rounded corners, color=\zigzagcolor] (2,4)--(B1)--(1,4); 
\draw[->, line width=\zigzagwidth, rounded corners, color=\zigzagcolor] (7,0)--(W4)--(6,0); 
\draw[->, line width=\zigzagwidth, rounded corners, color=\zigzagcolor] (5,0)--(W3)--(4,0); 
\draw[->, line width=\zigzagwidth, rounded corners, color=\zigzagcolor] (3,0)--(W2)--(2,0); 
\draw[->, line width=\zigzagwidth, rounded corners, color=\zigzagcolor] (1,0)--(W1)--(0,0); 
\node (V0) at (0.5,3) {\LARGE$0$}; \node (V1) at (1.5,1) {\LARGE$1$}; 
\node (V2) at (3,2) {\LARGE$2$}; \node (V3) at (4.5,3) {\LARGE$3$}; \node (V4) at (6,2) {\LARGE$4$}; \node (V0+) at (7.5,1) {\LARGE$0$}; 
\end{tikzpicture}};

\end{tikzpicture}}
\end{center}
\caption{Zigzag paths on the dimer model given in Figure~\ref{ex_dimer1_basic}}
\label{ex_dimer1_zigzag}
\end{figure}
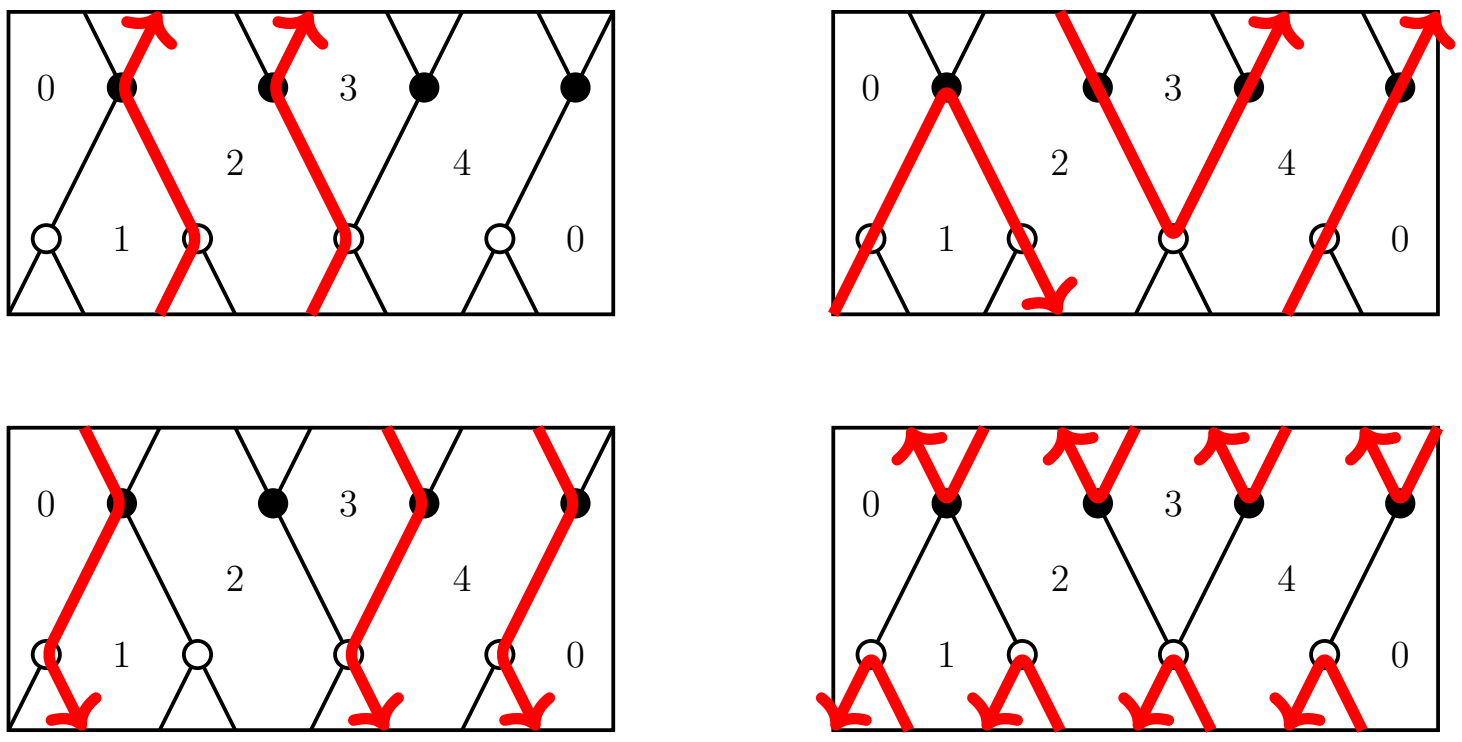

Figure~\ref{ex_dimer1_zigzag} shows all zigzag paths on the dimer model given in Figure~\ref{ex_dimer1_basic}. 

In the following, we fix a fundamental domain of $\TT$ and consider two cycles comprising the fundamental domain as generators of 
the homology group $\rmH_1(\TT)\cong \ZZ^2$. 
Since a zigzag path $z$ on $\calD$ can be considered as a $1$-cycle on $\TT$, we have the homology class $[z]\in\rmH_1(\TT)$, 
which we call the \emph{slope} of $z$. 
If a dimer model $\calD$ is consistent, then any edge on $\calD$ is contained in exactly two zigzag paths and any slope is a primitive element 
(see the conditions listed in \cite[Definition~3.5]{IU_consistent}). 
Considering a non-trivial slope $[z]=(a,b)\in\ZZ^2$ as the element of the unit circle (i.e., $\frac{(a,b)}{\sqrt{a^2+b^2}}\in S^1$), we give the cyclic order to the slopes in the counterclockwise direction. 
Two zigzag paths are said to be \emph{adjacent} if their slopes are adjacent with respect to this cyclic order. 

We then explain about the relationship among zigzag paths and perfect matchings. 
For perfect matchings $P, P^\prime$ of a dimer model $\calD$, 
we define the \emph{symmetric difference} $P\ominus P^\prime$ as $P\ominus P^\prime\coloneqq (P\cup P^\prime){\setminus} (P\cap P^\prime)$. 
We give the orientation to $P\ominus P^\prime$ so that an edge $e\in P\ominus P^\prime$ is directed 
from a white (resp. black) node to a black (resp. white) node if $e\in P$ (resp. $e\in P^\prime$), 
in which case we denote $P\ominus P^\prime$ by $P-P^\prime$. 
Then we have the following. 

\begin{proposition}[{see \cite[Theorem~3.3, Corollary~3.8]{Gul}, \cite[Proposition~9.2 (Step1), Corollary~9.3]{IU_special}}]
\label{zigzag_sidepolygon}
Let $\calD$ be a consistent dimer model. 
There exists a one-to-one correspondence between the set of zigzag paths of $\calD$ and 
the set of primitive side segments of the PM polygon $\Pi_\calD$. 

On the other hand, zigzag paths of $\calD$ having the same slope arise as the difference of two corner perfect matchings that are adjacent. 
Precisely, if $z_1,\dots,z_r$ are all zigzag paths having the same slope, then there are corner perfect matchings $P,P^\prime$ of $\calD$
such that they are adjacent and $P- P^\prime$ consists of $z_1,\dots,z_r$, 
in which case all zigs $($resp. all zags$)$ of $z_1,\dots,z_r$ are contained in $P$ $($resp. $P^\prime$$)$. 
\end{proposition}

Let $P, P^\prime$ be adjacent corner perfect matchings of a consistent dimer model $\calD$. 
By Proposition~\ref{zigzag_sidepolygon}, zigzag paths $z_1,\dots, z_r$ having the same slope (i.e., $[z_1]=\cdots=[z_r]$) 
arise as $P-P^\prime$ with $P\cap z_i=\Zig(z_i)$ and $P^\prime\cap z_i=\Zag(z_i)$ for any $i=1,\dots,r$, in which case we denote $P-P^\prime=\{z_1,\dots, z_r\}$. 
The slope $[z_i]$ is the outer normal vector of the side of $\Pi_\calD$ whose endpoints are the vertices of $\Pi_\calD$ 
corresponding to $P, P^\prime$. We denote such a side by $E(P, P^\prime)$. 
Then, we observe the description of boundary perfect matchings using the corner ones. 

\begin{proposition}[{e.g., \cite[Proposition~4.35]{Bro_dimer}, \cite[Corollary~3.8]{Gul}}]
\label{char_bound}
Let $P, P^\prime$ be adjacent corner perfect matchings of a consistent dimer model $\calD$ such that $P-P^\prime=\{z_1,\dots, z_r\}$ with $P\cap z_i=\Zig(z_i)$ and $P^\prime\cap z_i=\Zag(z_i)$ for any $i=1,\dots,r$. 
Let $E=E(P, P^\prime)$. 
Let $q$ be a lattice point on $E$ and $m$ be the number of primitive side segments of $E$ between $q$ and the lattice point corresponding to $P$. 
Then, any perfect matching of the following form corresponds to $q$, and hence it is a boundary perfect matching: 
\begin{align*}
P_I\coloneqq\Big(P{\setminus}\bigcup_{i\in I}\Zig(z_i)\Big)\cup\bigcup_{i\in I}\Zag(z_i)
&=\Big(P^\prime{\setminus}\bigcup_{i\in I^\rmc}\Zag(z_i)\Big)\cup\bigcup_{i\in I^\rmc}\Zig(z_i)\\
&=\bigcup_{i\in I^\rmc}\Zig(z_i)\cup\bigcup_{i\in I}\Zag(z_i)\cup\big(P\cap P^\prime\big)
\end{align*}
where $I$ is a subset of $[r]\coloneqq\{1, \dots, r\}$ with $m=|I|$ and $I^\rmc=[r]{\setminus}I$. 
Note that $P_\varnothing=P$ and $P_{[r]}=P^\prime$. 

Moreover, any boundary perfect matching takes this form for some $I\subset [r]$. 
Thus, the number of boundary perfect matchings corresponding to the lattice point $q$ is $\dbinom{r}{m}$ in particular. 
\end{proposition}

\subsection{Projective crepant resolutions arising from dimer models}
\label{subsec_app_crepantresol}

We saw that a consistent dimer model gives a toric NCCR of a three-dimensional Gorenstein toric ring (Theorems~\ref{thm_dimer_NCCR} and \ref{module_NCCR}). 
In this subsection, we also see that such a dimer model gives a ``geometric" crepant resolution. 

First, for the quiver $Q_\calD=(Q_0,Q_1)$ with relations $J_\calD$ associated to a dimer model $\calD$, 
we can consider representations of $Q_\calD$ (see e.g., \cite{ASS,DW_QR}). 
A \emph{representation} of $(Q_\calD, J_\calD)$ consists of a set of $\CC$-vector spaces $\{M_v \mid v\in Q_0\}$ together with 
$\CC$-linear maps $\varphi_a:M_{\tl(a)}\rightarrow M_{\hd(a)}$ satisfying the relations $J_\calD$. 
Note that for a path $\pth=a_1\cdots a_r$, we consider the map $\varphi_\pth$ as the composite $\varphi_{a_r}\circ\cdots\circ\varphi_{a_1}$ of $\CC$-linear maps. 
We assume that a representation $M=((M_v)_{v\in Q_0}, (\varphi_a)_{a\in Q_1})$ of $(Q_\calD, J_\calD)$ is finite dimensional, 
that is, $\dim_\CC M_v$ is finite for all $v\in Q_0$. 
We call ${\dd}\coloneqq(\dim_\CC M_v)_{v\in Q_0}$ the \emph{dimension vector} of $M$. 
Let $M, M^\prime$ be representations of $(Q_\calD, J_\calD)$. 
A morphism from $M$ to $M^\prime$ is a family of $\CC$-linear maps $f=\{f_v: M_v\rightarrow M_v^\prime\}_{v\in Q_0}$ satisfying
$f_{\hd(a)}\circ \varphi_a=\varphi_a^\prime\circ f_{\tl(a)}$ for any $a\in Q_1$. 
We say that $M$ and $M^\prime$ are \emph{isomorphic} if there exists a morphism $f=(f_v)\colon M\to M^\prime$ 
such that $f_v$ is an isomorphism of vector spaces for all $v\in Q_0$. 
A representation $N$ of $(Q_\calD, J_\calD)$ is said to be a \emph{subrepresentation} of $M$ if there is an injective morphism $N\rightarrow M$.

Next, we consider the space 
\[\Theta(Q_\calD)\coloneqq\Big\{\theta=(\theta_v)_{v\in Q_0}\in\ZZ^{Q_0} \mid \sum_{v\in Q_0}\theta_v=0\Big\}\]
and let $\Theta(Q_\calD)_\RR\coloneqq\Theta(Q_\calD)\otimes_\ZZ\RR$. 
An element $\theta\in\Theta(Q_\calD)_\RR$ is said to be a \emph{stability parameter} of $(Q_\calD, J_\calD)$. 
For a stability parameter $\theta\in\Theta(Q_\calD)_\RR$, we introduce $\theta$-stable representations as follows. 

\begin{definition}[{see \cite{King_moduli}}]\label{def_stability}
Let $\theta\in\Theta(Q_\calD)_\RR$ be a stability parameter, and $M$ be a representation of $(Q_\calD, J_\calD)$ of dimension vector $\barone=(1, \dots, 1)$. 
We say that $M$ is \emph{$\theta$-semistable} if $\theta(N)\ge0$ for any subrepresentation $N$ of $M$, and 
$M$ is \emph{$\theta$-stable} if $\theta(N)>0$ for any non-zero proper subrepresentation $N$ of $M$. 
Here, we define $\theta(N)\coloneqq\sum_{v\in Q_0}\theta_v(\dim_\CC N_v)$, and hence $\theta(M)=0$ in particular. 

Also, we say that $\theta$ is \emph{generic} if every $\theta$-semistable representation is $\theta$-stable. 
\end{definition}

For a generic parameter $\theta\in\Theta(Q_\calD)_\RR$, we can construct the fine moduli space $\calM_\theta(Q_\calD, J_\calD, \barone)$ 
parametrizing isomorphism classes of $\theta$-stable representations of dimension vector $\barone$ as the GIT quotient by \cite[Proposition~5.3]{King_moduli}. 
This moduli space gives rise to a projective crepant resolution as follows. 

\begin{theorem}[{see \cite[Theorems~6.3 and 6.4]{IU_moduli}, \cite[Corollary~1.2]{IU_anycrepant}}] 
\label{thm_crepant_dimer}
Let $\calD$ be a consistent dimer model, $Q_\calD$ be the associated quiver, 
and $R_\calD$ be the three-dimensional Gorenstein toric ring associated to $\calD$ (see \eqref{eq_toric_dimer}). 
For a generic parameter $\theta\in\Theta(Q_\calD)_\RR$, the moduli space $\calM_\theta(Q_\calD, J_\calD, \barone)$ is a smooth toric Calabi-Yau threefold 
and a projective crepant resolution of $\Spec R_\calD$. 

Moreover, any projective crepant resolution of $\Spec R_\calD$ can be obtained as the moduli space $\calM_\theta(Q_\calD, J_\calD, \barone)$ for some generic parameter $\theta\in\Theta(Q_\calD)_\RR$. 
\end{theorem}

Let $\calM_\theta=\calM_\theta(Q_\calD, J_\calD, \barone)$.  
The subset $G$ of isomorphism classes of representations of $(Q_\calD, J_\calD)$ defined as
\[
G\coloneqq \Big\{\big[((M_v)_{v\in Q_0}, (\varphi_a)_{a\in Q_1})\big] \mid \varphi_a\in \CC^\times \,\, \text{for any $a\in Q_1$} \Big\} 
\]
has the structure of an algebraic torus with a multiplication: 
\begin{equation}
\label{eq_torus_multi}
\big[((M_v)_{v\in Q_0}, (\varphi_a)_{a\in Q_1})\big]\cdot \big[((M_v)_{v\in Q_0}, (\varphi^\prime_a)_{a\in Q_1})\big]
=\big[((M_v)_{v\in Q_0}, (\varphi_a\varphi^\prime_a)_{a\in Q_1})\big]. 
\end{equation}

If $\theta$ is generic, then $G$ is the open dense torus contained in the toric variety $\calM_\theta$ 
and $G$ acts on $\calM_\theta$ by the multiplication \eqref{eq_torus_multi} (see \cite{IU_moduli} for more details). 

Since $\calM_\theta$ is a fine moduli space for a generic parameter $\theta\in\Theta(Q_\calD)_\RR$, 
we have a universal family 
\[
T_\theta\coloneqq \bigoplus_{v\in Q_0}\calL_v 
\]
called a \emph{tautological bundle} of $\calM_\theta$, where $\calL_v$ is a line bundle on $\calM_\theta$. 
This bundle gives rise to a morphism $\phi\colon \calP(Q_\calD, J_\calD)\rightarrow\End_{\calM_\theta}(T_\theta)$ of algebras. 
For each point $y\in\calM_\theta$, the fiber of the bundle map $T_\theta\rightarrow\calM_\theta$ at $y$ is 
the $\theta$-stable representation $M_y\coloneqq((M_v)_{v\in Q_0}, (\varphi_a)_{a\in Q_1})$ of $(Q_\calD,\calJ_\calD)$ of dimension vector $\barone$, 
where $\varphi_a: M_{\tl(a)}\rightarrow M_{\hd(a)}$ is obtained by restricting the map $\phi(a):\calL_{\tl(a)}\rightarrow \calL_{\hd(a)}$ 
to the fiber at $y$. 
Note that for arrows $a\colon i\to j$ and $b\colon j\to k$, the path denoted by $ab$ in Subsection~\ref{dimer_from_Sn} is the product $b\cdot a$ in the path algebra; 
thus $\phi(b\cdot a)=\phi(b)\circ\phi(a)$. 
In our situation, $T_\theta$ is a tilting bundle on $\calM_\theta$ and the morphism $\phi$ is an isomorphism $\calP(Q_\calD, J_\calD)\cong\End_{\calM_\theta}(T_\theta)$ of algebras (see \cite[Theorem~1.4]{IU_special}). 
Thus, we have a derived equivalence 
\begin{equation}\label{derived_eq_tilting}
\mathbf{R}\hspace{-1pt}\Hom(T_\theta, -)\colon \rmD^\rmb(\coh\,\calM_\theta)\xrightarrow{\simeq} \rmD^\rmb(\mc\,\End_{\calM_\theta}(T_\theta^\vee))\cong \rmD^\rmb(\mc\,\calP(Q_\calD, J_\calD)^{\mathrm{op}})
\end{equation}
see e.g., \cite{Bondal_SEC,Rickard_morita}.

\subsection*{Acknowledgments} 
The author would like to thank Norihiro Hanihara and Ryu Tomonaga for stimulating discussions. 

The author is supported by JSPS Grant-in-Aid for Scientific Research (C) JP24K06698 
and World Premier International Research Center Initiative (WPI initiative) MEXT Japan.

\subsection*{AI disclosure } 
The mathematical ideas were developed by the author without the use of AI.
ChatGPT 6.2 Astra was used to assist with language editing, literature searches, and proofreading.



\end{document}